\documentclass[a4paper, 11pt, american]{amsart}
\usepackage{times,latexsym,amssymb}
\usepackage{amsmath,amsthm,bm}
\usepackage{xcolor}
\usepackage{bm}
\usepackage[colorlinks,pdfpagelabels,pdfstartview = FitH,bookmarksopen
= true,bookmarksnumbered = true,linkcolor = blue,plainpages =
false,hypertexnames = false,citecolor = red,pagebackref=false]{hyperref}
 \usepackage[margin=1.4in]{geometry}
\usepackage{amsbsy}
\usepackage{amstext}
\usepackage{amssymb}
\usepackage{esint}
\usepackage{stmaryrd}
\usepackage{graphicx}
\usepackage{booktabs,array,pgfplots}
\pgfplotsset{compat=1.18}
\usetikzlibrary{patterns}
\definecolor{regimeSF}{HTML}{E2EDF7}
\definecolor{regimeSS}{HTML}{F8EAD4}
\definecolor{regimeDF}{HTML}{E0F0E9}
\definecolor{regimeDS}{HTML}{ECE5F4}
\definecolor{criticalCase}{HTML}{B22D36}
\definecolor{regimeInk}{HTML}{243345}
\definecolor{discontinuityInk}{HTML}{8C8278}
\definecolor{hcRegular}{HTML}{DCEFE4}
\definecolor{hcHarnack}{HTML}{DCEAF8}
\definecolor{hcFailure}{HTML}{F5E5DA}
\definecolor{hcOutside}{HTML}{F1F1F1}
\definecolor{hcCritical}{HTML}{AF2434}

\usepackage{floatflt}
\usepackage{ulem}

\allowdisplaybreaks
\newtheorem{theorem}{Theorem}
\newtheorem{lemma}[theorem]{Lemma}
\newtheorem{definition}[theorem]{Definition}
\newtheorem{proposition}[theorem]{Proposition}
\newtheorem{corollary}[theorem]{Corollary}
\newtheorem{remark}[theorem]{Remark}
\numberwithin{theorem}{section}
\numberwithin{equation}{section}

\def\N{\mathbb{N}}
\def\R{\mathbb{R}}

\newcommand{\osc}{\operatornamewithlimits{osc}}

\renewcommand{\d}{\mathrm{d}}
\newcommand{\dx}{\mathrm{d}x}

\newcommand{\dt}{\mathrm{d}t}

\renewcommand{\epsilon}{\varepsilon}

\DeclareMathOperator{\Div}{div}

\DeclareMathOperator{\dist}{dist}
\DeclareMathOperator{\loc}{loc}
\renewcommand{\epsilon}{\varepsilon}
\newcommand{\eps}{\varepsilon}
\renewcommand{\rho}{\varrho}

\def\eqn#1$$#2$${\begin{equation}\label#1#2\end{equation}}

\newcommand{\A}{\mathbf A}
\newcommand{\data}{\{N,p,q,C_o,C_1\}}

\def\Xint#1{\mathchoice
    {\XXint\displaystyle\textstyle{#1}}%
    {\XXint\textstyle\scriptstyle{#1}}%
    {\XXint\scriptstyle\scriptscriptstyle{#1}}%
    {\XXint\scriptscriptstyle\scriptscriptstyle{#1}}%
    \!\int}
\def\XXint#1#2#3{\setbox0=\hbox{$#1{#2#3}{\int}$}
    \vcenter{\hbox{$#2#3$}}\kern-0.5\wd0}

\def\dashint{\Xint{\raise4pt\hbox to7pt{\hrulefill}}}

\def\XXiint#1#2#3{\setbox0=\hbox{$#1{#2#3}{\iint}$}
    \vcenter{\hbox{$#2#3$}}\kern-0.5\wd0}


\author[F.M. Cassanello]{Filippo Maria Cassanello}
\address{Filippo Maria Cassanello\\
Dipartimento di Matematica e Informatica, Università degli Studi di Cagliari\\
Via Ospedale 72, 09124 Cagliari, Italy}
\email{filippom.cassanello@unica.it}

\author[E. Henriques]{Eurica Henriques}
\address{Eurica Henriques\\
Centro de Matem\'atica CMAT, Polo CMAT-UTAD, Departamento de Matem\'atica, Universidade de Tr\'as os Montes e Alto Douro, Quinta dos Prados, 5000-801 Vila Real, Portugal}
\email{eurica@utad.pt}

\author[L.~Kurki Sch\"atzler]{Leah Kurki Sch\"atzler}
\address{Leah Kurki Sch\"atzler\\
Department of Mathematical Sciences, University of Lisbon\\
Campo Grande, 1749 016 Lisboa, Portugal}
\email{laschatzler@ciencias.ulisboa.pt}

\author[N. Liao]{Naian Liao}
\address{Naian Liao,
School of Mathematical Sciences, University of Electronic Science and Technology of China,
Xiyuan Ave. 2006, 611731 Chengdu, P.R. China}
\email{naian.liao@uestc.edu.cn}

\begin{document}

\title[Critical regularity for doubly nonlinear equations]
{Critical regularity for doubly nonlinear equations}
\date{\today}

\begin{abstract}
We determine the sharp range of local Hölder regularity for locally bounded weak solutions to doubly nonlinear parabolic equations whose prototype is
$\partial_t(|u|^{q-1}u)-\Delta_pu=0$. We settle two critical cases in the degenerate fast diffusion and singular slow diffusion regimes and construct bounded discontinuous solutions in the complementary ranges of these regimes. The central mechanism is a quantitative local mass-retention estimate obtained through logarithmic cutoffs. As a by-product of this estimate we establish new results on the conservation of mass for the doubly nonlinear Cauchy problem.

Surprisingly, the ``Harnack-implies-Hölder'' paradigm does not hold here: discontinuity can occur in the slow-diffusion regime where intrinsic Harnack estimates hold. The intrinsic geometry of doubly nonlinear equations exposes distinctions among boundedness, Harnack and Hölder estimates that the classical theory’s invariance and fixed geometry tend to conceal.
\end{abstract}

\maketitle

\tableofcontents

\section{Introduction and main results}
We complete the study initiated in
\cite{BDL} on the interior $C^\alpha$-regularity of signed solutions to the singular and degenerate parabolic equations: 
\begin{equation}\label{eq:main}
 \partial_t\beta(u)-\Div\A(x,t,u,Du)=0
 \qquad\text{in }E_T:=E\times(0,T].
\end{equation}
Here, $\beta(u):=|u|^{q-1}u$, $q>0$, $E$ is an open subset of $\R^N$, $N\ge2$,  and  
$\A: E_T\times \R^{N+1}\to \R^N$ is a Carath\'eodory vector field satisfying
\begin{equation}\label{eq:structure}
\A(x,t,s,\xi)\cdot\xi\ge C_o|\xi|^p,\quad |\A(x,t,s,\xi)|\le C_1|\xi|^{p-1}
\end{equation}
for almost every $(x,t)\in E_T$ and every $(s,\xi)\in\R\times\R^N$, where
$0<C_o\le C_1$ and $p>1$. 
The homogeneous case $q=p-1$ is treated in \cite{BDL}, whereas
the degenerate slow diffusion case:
\begin{equation*}
    p>2,\quad q<p-1
\end{equation*}
is established in \cite{BDLS},
and the singular fast diffusion case:
\begin{equation*}
    1<p<2,\quad p-1<q
\end{equation*} 
in \cite{LS}. 
Recently, the two remaining cases, i.e. the singular slow and the degenerate fast diffusion ranges
\begin{equation*}%\label{eq:mixed}
 1<p<2,\quad q<p-1
 \qquad\text{and}\qquad
 p>2,\quad q>p-1
\end{equation*}
are studied in \cite{CHSSY, GJ, Skrypnik} under, respectively, the strict conditions
\begin{equation}\label{eq:strict}
 N(p-2)+p>0\qquad\text{and}\qquad N(p-1-q)+qp>0.
\end{equation}
The purpose of the present work is to settle the two endpoint cases in \eqref{eq:strict} and to give bounded discontinuous solutions on the other side of these thresholds, thereby completing the interior $C^\alpha$-regularity theory for the doubly nonlinear parabolic equations.

\begin{theorem}[Critical Hölder regularity]\label{thm:main}
Let $u$ be a bounded local weak solution to
\eqref{eq:main}--\eqref{eq:structure}. Suppose that either
\begin{equation*}%\label{eq:range-low}
 N(p-2)+p=0,\qquad 0<q<p-1,
\end{equation*}
or
\begin{equation*}%\label{eq:range-high}
N(p-1-q)+qp=0, \qquad p>2.
\end{equation*}
Then $u$ is locally Hölder\ continuous in $E_T$.
More precisely, let $\mathcal{K}\Subset E_T$, $\mathsf{M}:=\|u\|_{L^\infty(E_T)}$, $\Gamma:=\partial E_T-\overline{E}\times\{T\}$,
and set
\begin{equation*}
\dist_{\mathrm{par}}(\mathcal{K};\,\Gamma):=\inf_{\substack{(x,t)\in \mathcal{K}\\(y,s)\in\Gamma}}
		\left\{|x-y|+\mathsf{M}^{\frac{p-q-1}p}|t-s|^{\frac1p}\right\}.
\end{equation*}
There exist $\boldsymbol\gamma>1$ and $\alpha\in(0,1)$, depending only on $\data$,
such that
\begin{equation}\label{eq:holder}
	\big|u(x_1,t_1)-u(x_2,t_2)\big|
	\le
	\boldsymbol \gamma \mathsf{M}   %\|u\|_{\infty,E_T}
	\left(\frac{|x_1-x_2|+\mathsf{M}^{\frac{p-q-1}p}|t_1-t_2|^{\frac1p}}{\dist_{\mathrm{par}}(\mathcal{K};\,\Gamma)}\right)^{\alpha},
\end{equation}
for any $(x_1,t_1),\,(x_2,t_2)\in \mathcal{K}$.
\end{theorem}

Next, we show that the obtained ranges for $C^\alpha$-regularity are optimal.
\begin{theorem}[Discontinuous solutions]\label{thm:counter}
In either of the ranges
\begin{equation}\label{eq:bad-low}
 1<p<\frac{2N}{N+1},\qquad 0<q<p-1,
\end{equation}
or
\begin{equation}\label{eq:bad-high}
 2<p<N,\qquad q>\frac{N(p-1)}{(N-p)_+},
\end{equation}
there exist a measurable function $a:\,\R^N\times\R\to \R_+$, with
$a_o\le a(x,t)\le a_1$ for some $a_o,\,a_1\in\R_+$, and a local weak solution to
\begin{equation}\label{eq:scalar}
 \partial_t u^q-\Div\big(a(x,t)|Du|^{p-2}Du\big)=0
 \quad\text{in }\R^N\times\R
\end{equation}
such that $0\le u\le1$ and
\begin{equation}\label{eq:essential-osc}
 \osc_{B_R\times(-S,0)}u=1\qquad\text{for every }R,\,S>0.
\end{equation}
The constants $a_o$ and $a_1$ may depend on $\{N,p,q\}$.

For  $a\equiv1$, explicit examples are obtained on the curves
\begin{align}
 q&=\frac{(p-1)(N+p/(p-2))}{N-p},&&2<p<N,\label{eq:proto-high-curve}\\
 q&=\frac{(p-1)(N-p/(2-p))}{N-p},&&1<p<\frac{2N}{N+1}.\label{eq:proto-low-curve}
\end{align}
All these examples belong to
$C_{\loc}(\R;L^{q+1}_{\loc}(\R^N))\cap
L^p_{\loc}(\R;W^{1,p}_{\loc}(\R^N))$.
\end{theorem}

\subsection{Diffusion regimes and critical curves}%\label{ss:regimes}
We use terminology that makes two features of the equation explicit.
The first concerns the spatial operator: the $p$-Laplacian degenerates at small
gradients if $p>2$, whereas the operator becomes singular at small
gradients if $1<p<2$. This distinction matters when solutions are far away from zero; the natural time scale is 
\[
\tau=\text{(oscillation of solutions)}^{2-p} r^p.
\]
where  $r$ represents the spatial scale.
We describe them by the adjectives
\textit{degenerate} and \textit{singular}, respectively.

The second feature concerns the response of the full equation to a change
in amplitude. Observe that the natural time scale is
\[
 \tau=\text{(amplitude of solutions)}^{q+1-p}r^p.
\]
This time scale increases as the amplitude
decreases when $q<p-1$, which explains the term \textit{slow diffusion}.
When $q>p-1$, it decreases as the amplitude decreases, corresponding to
\textit{fast diffusion}. Thus, this distinction depends on the balance
between the two nonlinearities, rather than on the {\it time law}/{\it enthalpy} $\beta(u)$ alone.
Understanding this distinction will have implications on the methods adopted and the consequences they produce.

The four combinations are listed in Table~\ref{tab:regimes}. The names
specify both the behavior at small gradients and the dependence of the
intrinsic time scale on amplitude. In particular, singular behavior at
small gradients can coexist with slow diffusion, while degeneracy at
small gradients can coexist with fast diffusion. These last two
combinations are the {\it mixed regimes} considered here. We use the term
\textit{homogeneous regime} for $q=p-1$, when the intrinsic time scale is
independent of amplitude.  

\begin{table}[htbp]
\caption{Diffusion regimes for $p>1$, $q>0$.}
\label{tab:regimes}
\centering
\small
\renewcommand{\arraystretch}{1.3}
\begin{tabular}{@{}p{.32\textwidth}p{.28\textwidth}@{}}
\toprule
Terminology & Parameter range  \\
\midrule
Degenerate slow diffusion & $p>2$, $0<q<p-1$  \\
Degenerate fast diffusion & $p>2$, $q>p-1$  \\
Singular fast diffusion & $1<p<2$, $q>p-1$  \\
Singular slow diffusion & $1<p<2$, $0<q<p-1$  \\
\midrule
Homogeneous regime & $p>1$, $q=p-1$ \\
\bottomrule
\end{tabular}
\end{table}

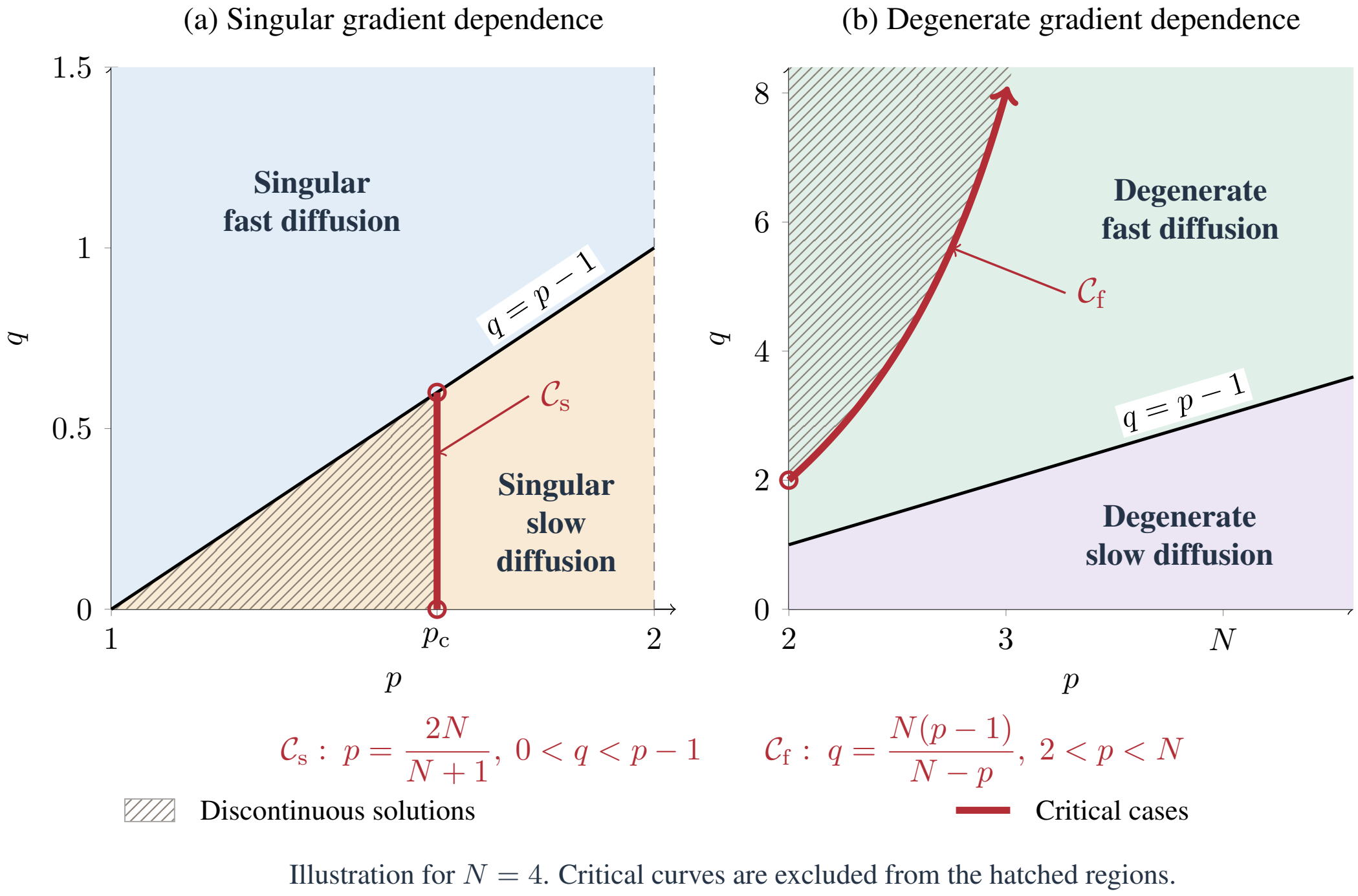
\begin{figure}[htbp]
\centering

\resizebox{\textwidth}{!}{%
\begin{tikzpicture}[font=\small]
\begin{axis}[name=singular,width=6.25cm,height=6.0cm,scale only axis,
 xmin=1,xmax=2.04,ymin=0,ymax=1.5,axis lines=left,axis line style={->},
 xlabel={$p$},ylabel={$q$},xtick={1,1.6,2},xticklabels={$1$,$p_{\mathrm c}$,$2$},
 ytick={0,0.5,1,1.5},tick label style={font=\small},
 title={(a) Singular gradient dependence},title style={font=\small},clip=false]
\path[draw=none,fill=regimeSF] (axis cs:1,0)--(axis cs:2,1)--(axis cs:2,1.5)--(axis cs:1,1.5)--cycle;
\path[draw=none,fill=regimeSS] (axis cs:1,0)--(axis cs:2,0)--(axis cs:2,1)--cycle;
\path[draw=none,pattern=north east lines,pattern color=discontinuityInk] (axis cs:1.00000000,0.00000000)--(axis cs:1.60000000,0.00000000)--(axis cs:1.60000000,0.60000000)--cycle;

\draw[gray,dashed] (axis cs:2,0)--(axis cs:2,1.5);
\addplot[black,line width=1pt,domain=1:2] {x-1};
\path (axis cs:1.65,.65)--(axis cs:1.98,.98)
 node[pos=.5,above=2pt,sloped,fill=white,inner sep=1pt] {$q=p-1$};
\node[align=center,font=\small\bfseries,text=regimeInk]
 at (axis cs:1.37,1.13) {Singular\\fast diffusion};
\node[align=center,font=\small\bfseries,text=regimeInk]
 at (axis cs:1.82,.24) {Singular\\slow\\diffusion};

\draw[criticalCase,line width=2.2pt] (axis cs:1.6,0)--(axis cs:1.6,0.6);
\addplot[only marks,mark=o,mark size=2.5pt,
 mark options={draw=criticalCase,fill=white,line width=1.1pt}]
 coordinates {(1.6,0) (1.6,0.6)};

\node[text=criticalCase,font=\normalsize] (cslabel) at (axis cs:1.82,.59) {$\mathcal C_{\mathrm s}$};
\draw[criticalCase,->,line width=.7pt] (cslabel.west)--(axis cs:1.6,.43);
\end{axis}
\begin{axis}[at={(singular.south east)},anchor=south west,xshift=1.25cm,
 width=6.25cm,height=6.0cm,scale only axis,
 xmin=2,xmax=4.6,ymin=0,ymax=8.4,axis lines=left,axis line style={->},
 xlabel={$p$},ylabel={$q$},xtick={2,3,4},xticklabels={$2$,$3$,$N$},
 ytick={0,2,4,6,8},tick label style={font=\small},
 title={(b) Degenerate gradient dependence},title style={font=\small},clip=false]
\path[draw=none,fill=regimeDF] (axis cs:2,1)--(axis cs:4.6,3.6)--(axis cs:4.6,8.4)--(axis cs:2,8.4)--cycle;
\path[draw=none,fill=regimeDS] (axis cs:2,0)--(axis cs:4.6,0)--(axis cs:4.6,3.6)--(axis cs:2,1)--cycle;
\path[draw=none,pattern=north east lines,pattern color=discontinuityInk] (axis cs:2.00000000,8.40000000)--(axis cs:2.00000000,2.00000000)--(axis cs:2.00573477,2.01725377)--(axis cs:2.01146953,2.03460707)--(axis cs:2.01720430,2.05206074)--(axis cs:2.02293907,2.06961566)--(axis cs:2.02867384,2.08727273)--(axis cs:2.03440860,2.10503282)--(axis cs:2.04014337,2.12289685)--(axis cs:2.04587814,2.14086574)--(axis cs:2.05161290,2.15894040)--(axis cs:2.05734767,2.17712177)--(axis cs:2.06308244,2.19541081)--(axis cs:2.06881720,2.21380846)--(axis cs:2.07455197,2.23231571)--(axis cs:2.08028674,2.25093353)--(axis cs:2.08602151,2.26966292)--(axis cs:2.09175627,2.28850488)--(axis cs:2.09749104,2.30746044)--(axis cs:2.10322581,2.32653061)--(axis cs:2.10896057,2.34571645)--(axis cs:2.11469534,2.36501901)--(axis cs:2.12043011,2.38443936)--(axis cs:2.12616487,2.40397858)--(axis cs:2.13189964,2.42363776)--(axis cs:2.13763441,2.44341801)--(axis cs:2.14336918,2.46332046)--(axis cs:2.14910394,2.48334624)--(axis cs:2.15483871,2.50349650)--(axis cs:2.16057348,2.52377241)--(axis cs:2.16630824,2.54417514)--(axis cs:2.17204301,2.56470588)--(axis cs:2.17777778,2.58536585)--(axis cs:2.18351254,2.60615627)--(axis cs:2.18924731,2.62707838)--(axis cs:2.19498208,2.64813344)--(axis cs:2.20071685,2.66932271)--(axis cs:2.20645161,2.69064748)--(axis cs:2.21218638,2.71210906)--(axis cs:2.21792115,2.73370877)--(axis cs:2.22365591,2.75544794)--(axis cs:2.22939068,2.77732794)--(axis cs:2.23512545,2.79935012)--(axis cs:2.24086022,2.82151589)--(axis cs:2.24659498,2.84382666)--(axis cs:2.25232975,2.86628384)--(axis cs:2.25806452,2.88888889)--(axis cs:2.26379928,2.91164327)--(axis cs:2.26953405,2.93454847)--(axis cs:2.27526882,2.95760599)--(axis cs:2.28100358,2.98081735)--(axis cs:2.28673835,3.00418410)--(axis cs:2.29247312,3.02770781)--(axis cs:2.29820789,3.05139006)--(axis cs:2.30394265,3.07523246)--(axis cs:2.30967742,3.09923664)--(axis cs:2.31541219,3.12340426)--(axis cs:2.32114695,3.14773698)--(axis cs:2.32688172,3.17223650)--(axis cs:2.33261649,3.19690456)--(axis cs:2.33835125,3.22174288)--(axis cs:2.34408602,3.24675325)--(axis cs:2.34982079,3.27193745)--(axis cs:2.35555556,3.29729730)--(axis cs:2.36129032,3.32283465)--(axis cs:2.36702509,3.34855136)--(axis cs:2.37275986,3.37444934)--(axis cs:2.37849462,3.40053050)--(axis cs:2.38422939,3.42679681)--(axis cs:2.38996416,3.45325022)--(axis cs:2.39569892,3.47989276)--(axis cs:2.40143369,3.50672646)--(axis cs:2.40716846,3.53375338)--(axis cs:2.41290323,3.56097561)--(axis cs:2.41863799,3.58839529)--(axis cs:2.42437276,3.61601456)--(axis cs:2.43010753,3.64383562)--(axis cs:2.43584229,3.67186068)--(axis cs:2.44157706,3.70009200)--(axis cs:2.44731183,3.72853186)--(axis cs:2.45304659,3.75718258)--(axis cs:2.45878136,3.78604651)--(axis cs:2.46451613,3.81512605)--(axis cs:2.47025090,3.84442362)--(axis cs:2.47598566,3.87394167)--(axis cs:2.48172043,3.90368272)--(axis cs:2.48745520,3.93364929)--(axis cs:2.49318996,3.96384396)--(axis cs:2.49892473,3.99426934)--(axis cs:2.50465950,4.02492809)--(axis cs:2.51039427,4.05582291)--(axis cs:2.51612903,4.08695652)--(axis cs:2.52186380,4.11833172)--(axis cs:2.52759857,4.14995131)--(axis cs:2.53333333,4.18181818)--(axis cs:2.53906810,4.21393523)--(axis cs:2.54480287,4.24630542)--(axis cs:2.55053763,4.27893175)--(axis cs:2.55627240,4.31181728)--(axis cs:2.56200717,4.34496510)--(axis cs:2.56774194,4.37837838)--(axis cs:2.57347670,4.41206030)--(axis cs:2.57921147,4.44601413)--(axis cs:2.58494624,4.48024316)--(axis cs:2.59068100,4.51475076)--(axis cs:2.59641577,4.54954035)--(axis cs:2.60215054,4.58461538)--(axis cs:2.60788530,4.61997940)--(axis cs:2.61362007,4.65563599)--(axis cs:2.61935484,4.69158879)--(axis cs:2.62508961,4.72784150)--(axis cs:2.63082437,4.76439791)--(axis cs:2.63655914,4.80126183)--(axis cs:2.64229391,4.83843717)--(axis cs:2.64802867,4.87592789)--(axis cs:2.65376344,4.91373802)--(axis cs:2.65949821,4.95187166)--(axis cs:2.66523297,4.99033298)--(axis cs:2.67096774,5.02912621)--(axis cs:2.67670251,5.06825569)--(axis cs:2.68243728,5.10772579)--(axis cs:2.68817204,5.14754098)--(axis cs:2.69390681,5.18770582)--(axis cs:2.69964158,5.22822492)--(axis cs:2.70537634,5.26910299)--(axis cs:2.71111111,5.31034483)--(axis cs:2.71684588,5.35195531)--(axis cs:2.72258065,5.39393939)--(axis cs:2.72831541,5.43630214)--(axis cs:2.73405018,5.47904870)--(axis cs:2.73978495,5.52218430)--(axis cs:2.74551971,5.56571429)--(axis cs:2.75125448,5.60964409)--(axis cs:2.75698925,5.65397924)--(axis cs:2.76272401,5.69872538)--(axis cs:2.76845878,5.74388824)--(axis cs:2.77419355,5.78947368)--(axis cs:2.77992832,5.83548766)--(axis cs:2.78566308,5.88193625)--(axis cs:2.79139785,5.92882562)--(axis cs:2.79713262,5.97616210)--(axis cs:2.80286738,6.02395210)--(axis cs:2.80860215,6.07220217)--(axis cs:2.81433692,6.12091898)--(axis cs:2.82007168,6.17010936)--(axis cs:2.82580645,6.21978022)--(axis cs:2.83154122,6.26993865)--(axis cs:2.83727599,6.32059186)--(axis cs:2.84301075,6.37174721)--(axis cs:2.84874552,6.42341220)--(axis cs:2.85448029,6.47559449)--(axis cs:2.86021505,6.52830189)--(axis cs:2.86594982,6.58154235)--(axis cs:2.87168459,6.63532402)--(axis cs:2.87741935,6.68965517)--(axis cs:2.88315412,6.74454429)--(axis cs:2.88888889,6.80000000)--(axis cs:2.89462366,6.85603113)--(axis cs:2.90035842,6.91264668)--(axis cs:2.90609319,6.96985583)--(axis cs:2.91182796,7.02766798)--(axis cs:2.91756272,7.08609272)--(axis cs:2.92329749,7.14513981)--(axis cs:2.92903226,7.20481928)--(axis cs:2.93476703,7.26514132)--(axis cs:2.94050179,7.32611637)--(axis cs:2.94623656,7.38775510)--(axis cs:2.95197133,7.45006840)--(axis cs:2.95770609,7.51306740)--(axis cs:2.96344086,7.57676349)--(axis cs:2.96917563,7.64116829)--(axis cs:2.97491039,7.70629371)--(axis cs:2.98064516,7.77215190)--(axis cs:2.98637993,7.83875530)--(axis cs:2.99211470,7.90611664)--(axis cs:2.99784946,7.97424893)--(axis cs:3.00358423,8.04316547)--(axis cs:3.00931900,8.11287988)--(axis cs:3.01505376,8.18340611)--(axis cs:3.02078853,8.25475842)--(axis cs:3.02652330,8.32695140)--(axis cs:3.03225806,8.40000000)--(axis cs:3.03225806,8.40000000)--cycle;

\addplot[black,line width=1pt,domain=2:4.6] {x-1};
\path (axis cs:3.2,2.2)--(axis cs:4.5,3.5)
 node[pos=.5,above=2pt,sloped,fill=white,inner sep=1pt] {$q=p-1$};
\node[align=center,font=\small\bfseries,text=regimeInk]
 at (axis cs:3.85,6.2) {Degenerate\\fast diffusion};
\node[align=center,font=\small\bfseries,text=regimeInk]
 at (axis cs:3.80,1.15) {Degenerate\\slow diffusion};
\addplot[criticalCase,line width=2.2pt,->] coordinates {(2.00000000,2.00000000) (2.00560147,2.01685160) (2.01120294,2.03379813) (2.01680441,2.05084039) (2.02240588,2.06797920) (2.02800735,2.08521537) (2.03360882,2.10254973) (2.03921028,2.11998314) (2.04481175,2.13751644) (2.05041322,2.15515049) (2.05601469,2.17288616) (2.06161616,2.19072434) (2.06721763,2.20866591) (2.07281910,2.22671177) (2.07842057,2.24486285) (2.08402204,2.26312006) (2.08962351,2.28148433) (2.09522498,2.29995661) (2.10082645,2.31853786) (2.10642792,2.33722904) (2.11202938,2.35603113) (2.11763085,2.37494512) (2.12323232,2.39397201) (2.12883379,2.41311282) (2.13443526,2.43236858) (2.14003673,2.45174031) (2.14563820,2.47122908) (2.15123967,2.49083594) (2.15684114,2.51056198) (2.16244261,2.53040828) (2.16804408,2.55037594) (2.17364555,2.57046609) (2.17924702,2.59067985) (2.18484848,2.61101836) (2.19044995,2.63148280) (2.19605142,2.65207432) (2.20165289,2.67279412) (2.20725436,2.69364339) (2.21285583,2.71462337) (2.21845730,2.73573527) (2.22405877,2.75698035) (2.22966024,2.77835987) (2.23526171,2.79987512) (2.24086318,2.82152738) (2.24646465,2.84331797) (2.25206612,2.86524823) (2.25766758,2.88731949) (2.26326905,2.90953313) (2.26887052,2.93189052) (2.27447199,2.95439306) (2.28007346,2.97704218) (2.28567493,2.99983931) (2.29127640,3.02278590) (2.29687787,3.04588343) (2.30247934,3.06913340) (2.30808081,3.09253731) (2.31368228,3.11609671) (2.31928375,3.13981315) (2.32488522,3.16368819) (2.33048669,3.18772345) (2.33608815,3.21192053) (2.34168962,3.23628108) (2.34729109,3.26080676) (2.35289256,3.28549925) (2.35849403,3.31036026) (2.36409550,3.33539152) (2.36969697,3.36059480) (2.37529844,3.38597185) (2.38089991,3.41152450) (2.38650138,3.43725457) (2.39210285,3.46316391) (2.39770432,3.48925440) (2.40330579,3.51552795) (2.40890725,3.54198650) (2.41450872,3.56863199) (2.42011019,3.59546643) (2.42571166,3.62249183) (2.43131313,3.64971024) (2.43691460,3.67712372) (2.44251607,3.70473439) (2.44811754,3.73254438) (2.45371901,3.76055585) (2.45932048,3.78877101) (2.46492195,3.81719208) (2.47052342,3.84582133) (2.47612489,3.87466104) (2.48172635,3.90371356) (2.48732782,3.93298124) (2.49292929,3.96246649) (2.49853076,3.99217173) (2.50413223,4.02209945) (2.50973370,4.05225214) (2.51533517,4.08263236) (2.52093664,4.11324269) (2.52653811,4.14408575) (2.53213958,4.17516422) (2.53774105,4.20648078) (2.54334252,4.23803820) (2.54894399,4.26983926) (2.55454545,4.30188679) (2.56014692,4.33418367) (2.56574839,4.36673283) (2.57134986,4.39953722) (2.57695133,4.43259986) (2.58255280,4.46592381) (2.58815427,4.49951220) (2.59375574,4.53336816) (2.59935721,4.56749492) (2.60495868,4.60189573) (2.61056015,4.63657392) (2.61616162,4.67153285) (2.62176309,4.70677593) (2.62736455,4.74230666) (2.63296602,4.77812857) (2.63856749,4.81424524) (2.64416896,4.85066035) (2.64977043,4.88737758) (2.65537190,4.92440074) (2.66097337,4.96173364) (2.66657484,4.99938021) (2.67217631,5.03734440) (2.67777778,5.07563025) (2.68337925,5.11424187) (2.68898072,5.15318344) (2.69458219,5.19245920) (2.70018365,5.23207347) (2.70578512,5.27203065) (2.71138659,5.31233521) (2.71698806,5.35299170) (2.72258953,5.39400474) (2.72819100,5.43537906) (2.73379247,5.47711944) (2.73939394,5.51923077) (2.74499541,5.56171801) (2.75059688,5.60458621) (2.75619835,5.64784053) (2.76179982,5.69148621) (2.76740129,5.73552857) (2.77300275,5.77997306) (2.77860422,5.82482520) (2.78420569,5.87009063) (2.78980716,5.91577510) (2.79540863,5.96188443) (2.80101010,6.00842460) (2.80661157,6.05540166) (2.81221304,6.10282180) (2.81781451,6.15069132) (2.82341598,6.19901662) (2.82901745,6.24780427) (2.83461892,6.29706091) (2.84022039,6.34679335) (2.84582185,6.39700851) (2.85142332,6.44771346) (2.85702479,6.49891540) (2.86262626,6.55062167) (2.86822773,6.60283976) (2.87382920,6.65557730) (2.87943067,6.70884209) (2.88503214,6.76264207) (2.89063361,6.81698535) (2.89623508,6.87188020) (2.90183655,6.92733506) (2.90743802,6.98335855) (2.91303949,7.03995945) (2.91864096,7.09714674) (2.92424242,7.15492958) (2.92984389,7.21331732) (2.93544536,7.27231950) (2.94104683,7.33194589) (2.94664830,7.39220643) (2.95224977,7.45311131) (2.95785124,7.51467090) (2.96345271,7.57689582) (2.96905418,7.63979692) (2.97465565,7.70338528) (2.98025712,7.76767222) (2.98585859,7.83266932) (2.99146006,7.89838842) (2.99706152,7.96484160) (3.00266299,8.03204125) (3.00826446,8.10000000)};

\addplot[only marks,mark=o,mark size=2.5pt,
 mark options={draw=criticalCase,fill=white,line width=1.1pt}]
 coordinates {(2,2)};

\node[text=criticalCase,font=\normalsize] (cflabel) at (axis cs:3.40,4.9) {$\mathcal C_{\mathrm f}$};
\draw[criticalCase,->,line width=.7pt] (cflabel.west)--(axis cs:2.75,5.6);
\end{axis}
\node[anchor=north,align=center,font=\small,text=criticalCase] at (6.88,-1.03)
 {$\displaystyle \mathcal C_{\mathrm s}:\ p=\frac{2N}{N+1},\ 0<q<p-1
 \qquad \mathcal C_{\mathrm f}:\ q=\frac{N(p-1)}{N-p},\ 2<p<N$};

\begin{scope}[shift={(0,-2.35)}]
\draw[pattern=north east lines,pattern color=discontinuityInk,draw=gray!70]
 (0.15,0) rectangle (0.70,.25);
\node[anchor=west,font=\footnotesize] at (.85,.125)
 {Discontinuous solutions};
\draw[criticalCase,line width=2.2pt] (9.35,.125)--(9.95,.125);
\node[anchor=west,font=\footnotesize] at (10.10,.125) {Critical cases};
\end{scope}
\node[anchor=north,align=center,font=\footnotesize,text=regimeInk]
 at (6.88,-2.69) {Illustration for $N=4$. Critical curves are excluded from the hatched regions.};
\end{tikzpicture}%
}

\caption{ 
Hatching marks the existence of bounded discontinuous solutions. The critical segment
$\mathcal C_{\mathrm s}$ and curve $\mathcal C_{\mathrm f}$ are shown in
red and belong to the H\"older ranges.  }
\label{fig:pq}
\end{figure}

Figure~\ref{fig:pq} locates the four regimes in the $(p,q)$-plane
and highlights the two critical curves treated in Theorem~\ref{thm:main}:
\[
\begin{aligned}
 \mathcal C_{\mathrm s}&=\bigg\{(p,q):p=\frac{2N}{N+1},\ 0<q<p-1\bigg\},\\[3pt]
 \mathcal C_{\mathrm f}&=\bigg\{(p,q):2<p<N,\ q=\frac{N(p-1)}{N-p}\bigg\}.
\end{aligned}
\]
Here, we denote $p_{\mathrm c}:=\frac{2N}{N+1}$ in the figure. The first is a vertical segment inside the singular slow diffusion
regime. The second is a curve inside the degenerate fast diffusion
regime, with $q\to\infty$ as $p\uparrow N$.

\begin{figure}[htbp]
\centering

\resizebox{\textwidth}{!}{%
\begin{tikzpicture}[font=\small]
\begin{axis}[name=overview,width=13.35cm,height=9.5cm,scale only axis,
 xmin=1,xmax=5.2,ymin=0,ymax=20,axis lines=left,axis line style={->},
 xlabel={$p$},ylabel={$q$},xtick={1,1.6,2,3,4,5},
 xticklabels={$1$,$p_{\mathrm c}$,$2$,$3$,$N$,$5$},
 ytick={0,2,4,8,12,16,20},tick label style={font=\small},
 title={All regimes on one $(p,q)$-plane: $N=4$},title style={font=\normalsize},clip=false]

\path[draw=none,fill=regimeSF] (axis cs:1,0)--(axis cs:2,1)--(axis cs:2,20)--(axis cs:1,20)--cycle;
\path[draw=none,fill=regimeSS] (axis cs:1,0)--(axis cs:2,0)--(axis cs:2,1)--cycle;
\path[draw=none,fill=regimeDF] (axis cs:2,1)--(axis cs:5.2,4.2)--(axis cs:5.2,20)--(axis cs:2,20)--cycle;
\path[draw=none,fill=regimeDS] (axis cs:2,0)--(axis cs:5.2,0)--(axis cs:5.2,4.2)--(axis cs:2,1)--cycle;
\path[draw=none,pattern=north east lines,pattern color=discontinuityInk] (axis cs:1.00000000,0.00000000)--(axis cs:1.60000000,0.00000000)--(axis cs:1.60000000,0.60000000)--cycle;
\path[draw=none,pattern=north east lines,pattern color=discontinuityInk] (axis cs:2.00000000,20.00000000)--(axis cs:2.00000000,2.00000000)--(axis cs:2.00833333,2.02510460)--(axis cs:2.01666667,2.05042017)--(axis cs:2.02500000,2.07594937)--(axis cs:2.03333333,2.10169492)--(axis cs:2.04166667,2.12765957)--(axis cs:2.05000000,2.15384615)--(axis cs:2.05833333,2.18025751)--(axis cs:2.06666667,2.20689655)--(axis cs:2.07500000,2.23376623)--(axis cs:2.08333333,2.26086957)--(axis cs:2.09166667,2.28820961)--(axis cs:2.10000000,2.31578947)--(axis cs:2.10833333,2.34361233)--(axis cs:2.11666667,2.37168142)--(axis cs:2.12500000,2.40000000)--(axis cs:2.13333333,2.42857143)--(axis cs:2.14166667,2.45739910)--(axis cs:2.15000000,2.48648649)--(axis cs:2.15833333,2.51583710)--(axis cs:2.16666667,2.54545455)--(axis cs:2.17500000,2.57534247)--(axis cs:2.18333333,2.60550459)--(axis cs:2.19166667,2.63594470)--(axis cs:2.20000000,2.66666667)--(axis cs:2.20833333,2.69767442)--(axis cs:2.21666667,2.72897196)--(axis cs:2.22500000,2.76056338)--(axis cs:2.23333333,2.79245283)--(axis cs:2.24166667,2.82464455)--(axis cs:2.25000000,2.85714286)--(axis cs:2.25833333,2.88995215)--(axis cs:2.26666667,2.92307692)--(axis cs:2.27500000,2.95652174)--(axis cs:2.28333333,2.99029126)--(axis cs:2.29166667,3.02439024)--(axis cs:2.30000000,3.05882353)--(axis cs:2.30833333,3.09359606)--(axis cs:2.31666667,3.12871287)--(axis cs:2.32500000,3.16417910)--(axis cs:2.33333333,3.20000000)--(axis cs:2.34166667,3.23618090)--(axis cs:2.35000000,3.27272727)--(axis cs:2.35833333,3.30964467)--(axis cs:2.36666667,3.34693878)--(axis cs:2.37500000,3.38461538)--(axis cs:2.38333333,3.42268041)--(axis cs:2.39166667,3.46113990)--(axis cs:2.40000000,3.50000000)--(axis cs:2.40833333,3.53926702)--(axis cs:2.41666667,3.57894737)--(axis cs:2.42500000,3.61904762)--(axis cs:2.43333333,3.65957447)--(axis cs:2.44166667,3.70053476)--(axis cs:2.45000000,3.74193548)--(axis cs:2.45833333,3.78378378)--(axis cs:2.46666667,3.82608696)--(axis cs:2.47500000,3.86885246)--(axis cs:2.48333333,3.91208791)--(axis cs:2.49166667,3.95580110)--(axis cs:2.50000000,4.00000000)--(axis cs:2.50833333,4.04469274)--(axis cs:2.51666667,4.08988764)--(axis cs:2.52500000,4.13559322)--(axis cs:2.53333333,4.18181818)--(axis cs:2.54166667,4.22857143)--(axis cs:2.55000000,4.27586207)--(axis cs:2.55833333,4.32369942)--(axis cs:2.56666667,4.37209302)--(axis cs:2.57500000,4.42105263)--(axis cs:2.58333333,4.47058824)--(axis cs:2.59166667,4.52071006)--(axis cs:2.60000000,4.57142857)--(axis cs:2.60833333,4.62275449)--(axis cs:2.61666667,4.67469880)--(axis cs:2.62500000,4.72727273)--(axis cs:2.63333333,4.78048780)--(axis cs:2.64166667,4.83435583)--(axis cs:2.65000000,4.88888889)--(axis cs:2.65833333,4.94409938)--(axis cs:2.66666667,5.00000000)--(axis cs:2.67500000,5.05660377)--(axis cs:2.68333333,5.11392405)--(axis cs:2.69166667,5.17197452)--(axis cs:2.70000000,5.23076923)--(axis cs:2.70833333,5.29032258)--(axis cs:2.71666667,5.35064935)--(axis cs:2.72500000,5.41176471)--(axis cs:2.73333333,5.47368421)--(axis cs:2.74166667,5.53642384)--(axis cs:2.75000000,5.60000000)--(axis cs:2.75833333,5.66442953)--(axis cs:2.76666667,5.72972973)--(axis cs:2.77500000,5.79591837)--(axis cs:2.78333333,5.86301370)--(axis cs:2.79166667,5.93103448)--(axis cs:2.80000000,6.00000000)--(axis cs:2.80833333,6.06993007)--(axis cs:2.81666667,6.14084507)--(axis cs:2.82500000,6.21276596)--(axis cs:2.83333333,6.28571429)--(axis cs:2.84166667,6.35971223)--(axis cs:2.85000000,6.43478261)--(axis cs:2.85833333,6.51094891)--(axis cs:2.86666667,6.58823529)--(axis cs:2.87500000,6.66666667)--(axis cs:2.88333333,6.74626866)--(axis cs:2.89166667,6.82706767)--(axis cs:2.90000000,6.90909091)--(axis cs:2.90833333,6.99236641)--(axis cs:2.91666667,7.07692308)--(axis cs:2.92500000,7.16279070)--(axis cs:2.93333333,7.25000000)--(axis cs:2.94166667,7.33858268)--(axis cs:2.95000000,7.42857143)--(axis cs:2.95833333,7.52000000)--(axis cs:2.96666667,7.61290323)--(axis cs:2.97500000,7.70731707)--(axis cs:2.98333333,7.80327869)--(axis cs:2.99166667,7.90082645)--(axis cs:3.00000000,8.00000000)--(axis cs:3.00833333,8.10084034)--(axis cs:3.01666667,8.20338983)--(axis cs:3.02500000,8.30769231)--(axis cs:3.03333333,8.41379310)--(axis cs:3.04166667,8.52173913)--(axis cs:3.05000000,8.63157895)--(axis cs:3.05833333,8.74336283)--(axis cs:3.06666667,8.85714286)--(axis cs:3.07500000,8.97297297)--(axis cs:3.08333333,9.09090909)--(axis cs:3.09166667,9.21100917)--(axis cs:3.10000000,9.33333333)--(axis cs:3.10833333,9.45794393)--(axis cs:3.11666667,9.58490566)--(axis cs:3.12500000,9.71428571)--(axis cs:3.13333333,9.84615385)--(axis cs:3.14166667,9.98058252)--(axis cs:3.15000000,10.11764706)--(axis cs:3.15833333,10.25742574)--(axis cs:3.16666667,10.40000000)--(axis cs:3.17500000,10.54545455)--(axis cs:3.18333333,10.69387755)--(axis cs:3.19166667,10.84536082)--(axis cs:3.20000000,11.00000000)--(axis cs:3.20833333,11.15789474)--(axis cs:3.21666667,11.31914894)--(axis cs:3.22500000,11.48387097)--(axis cs:3.23333333,11.65217391)--(axis cs:3.24166667,11.82417582)--(axis cs:3.25000000,12.00000000)--(axis cs:3.25833333,12.17977528)--(axis cs:3.26666667,12.36363636)--(axis cs:3.27500000,12.55172414)--(axis cs:3.28333333,12.74418605)--(axis cs:3.29166667,12.94117647)--(axis cs:3.30000000,13.14285714)--(axis cs:3.30833333,13.34939759)--(axis cs:3.31666667,13.56097561)--(axis cs:3.32500000,13.77777778)--(axis cs:3.33333333,14.00000000)--(axis cs:3.34166667,14.22784810)--(axis cs:3.35000000,14.46153846)--(axis cs:3.35833333,14.70129870)--(axis cs:3.36666667,14.94736842)--(axis cs:3.37500000,15.20000000)--(axis cs:3.38333333,15.45945946)--(axis cs:3.39166667,15.72602740)--(axis cs:3.40000000,16.00000000)--(axis cs:3.40833333,16.28169014)--(axis cs:3.41666667,16.57142857)--(axis cs:3.42500000,16.86956522)--(axis cs:3.43333333,17.17647059)--(axis cs:3.44166667,17.49253731)--(axis cs:3.45000000,17.81818182)--(axis cs:3.45833333,18.15384615)--(axis cs:3.46666667,18.50000000)--(axis cs:3.47500000,18.85714286)--(axis cs:3.48333333,19.22580645)--(axis cs:3.49166667,19.60655738)--(axis cs:3.50000000,20.00000000)--(axis cs:3.50000000,20.00000000)--cycle;

\draw[gray,dashed,line width=.6pt] (axis cs:2,0)--(axis cs:2,20);
\draw[gray!65,densely dotted,line width=.55pt] (axis cs:4,0)--(axis cs:4,20);
\addplot[black,line width=1pt,domain=1:5.2] {x-1};
\path (axis cs:3.4,2.4)--(axis cs:5.0,4.0)
 node[pos=.52,above=2pt,sloped,fill=white,inner sep=1.4pt] {$q=p-1$};
\node[align=center,font=\small\bfseries,text=regimeInk]
 at (axis cs:1.48,10.8) {Singular\\fast diffusion};
\node[align=center,font=\small\bfseries,text=regimeInk]
 at (axis cs:4.55,10.8) {Degenerate\\fast diffusion};
\node[align=center,font=\small\bfseries,text=regimeInk]
 at (axis cs:4.32,1.30) {Degenerate slow diffusion};

\draw[criticalCase,line width=2.2pt] (axis cs:1.6,0)--(axis cs:1.6,0.6);
\addplot[only marks,mark=o,mark size=1.35pt,
 mark options={draw=criticalCase,fill=white,line width=1.1pt}]
 coordinates {(1.6,0) (1.6,0.6)};
\addplot[criticalCase,line width=2.2pt,->] coordinates {(2.00000000,2.00000000) (2.00829817,2.02499823) (2.01659634,2.05020564) (2.02489451,2.07562487) (2.03319269,2.10125858) (2.04149086,2.12710952) (2.04978903,2.15318044) (2.05808720,2.17947418) (2.06638537,2.20599360) (2.07468354,2.23274162) (2.08298172,2.25972120) (2.09127989,2.28693538) (2.09957806,2.31438721) (2.10787623,2.34207983) (2.11617440,2.37001643) (2.12447257,2.39820022) (2.13277075,2.42663453) (2.14106892,2.45532269) (2.14936709,2.48426813) (2.15766526,2.51347431) (2.16596343,2.54294479) (2.17426160,2.57268315) (2.18255977,2.60269308) (2.19085795,2.63297831) (2.19915612,2.66354264) (2.20745429,2.69438996) (2.21575246,2.72552420) (2.22405063,2.75694939) (2.23234880,2.78866964) (2.24064698,2.82068910) (2.24894515,2.85301205) (2.25724332,2.88564281) (2.26554149,2.91858579) (2.27383966,2.95184551) (2.28213783,2.98542656) (2.29043601,3.01933361) (2.29873418,3.05357143) (2.30703235,3.08814489) (2.31533052,3.12305894) (2.32362869,3.15831865) (2.33192686,3.19392917) (2.34022504,3.22989577) (2.34852321,3.26622381) (2.35682138,3.30291877) (2.36511955,3.33998624) (2.37341772,3.37743191) (2.38171589,3.41526160) (2.39001406,3.45348126) (2.39831224,3.49209694) (2.40661041,3.53111484) (2.41490858,3.57054126) (2.42320675,3.61038266) (2.43150492,3.65064562) (2.43980309,3.69133688) (2.44810127,3.73246330) (2.45639944,3.77403189) (2.46469761,3.81604984) (2.47299578,3.85852445) (2.48129395,3.90146323) (2.48959212,3.94487382) (2.49789030,3.98876404) (2.50618847,4.03314189) (2.51448664,4.07801553) (2.52278481,4.12339332) (2.53108298,4.16928380) (2.53938115,4.21569571) (2.54767932,4.26263800) (2.55597750,4.31011980) (2.56427567,4.35815047) (2.57257384,4.40673958) (2.58087201,4.45589693) (2.58917018,4.50563254) (2.59746835,4.55595668) (2.60576653,4.60687985) (2.61406470,4.65841283) (2.62236287,4.71056662) (2.63066104,4.76335251) (2.63895921,4.81678206) (2.64725738,4.87086712) (2.65555556,4.92561983) (2.66385373,4.98105263) (2.67215190,5.03717827) (2.68045007,5.09400981) (2.68874824,5.15156066) (2.69704641,5.20984456) (2.70534459,5.26887561) (2.71364276,5.32866827) (2.72194093,5.38923737) (2.73023910,5.45059814) (2.73853727,5.51276619) (2.74683544,5.57575758) (2.75513361,5.63958875) (2.76343179,5.70427662) (2.77172996,5.76983854) (2.78002813,5.83629237) (2.78832630,5.90365641) (2.79662447,5.97194951) (2.80492264,6.04119101) (2.81322082,6.11140081) (2.82151899,6.18259936) (2.82981716,6.25480769) (2.83811533,6.32804745) (2.84641350,6.40234089) (2.85471167,6.47771092) (2.86300985,6.55418110) (2.87130802,6.63177570) (2.87960619,6.71051971) (2.88790436,6.79043885) (2.89620253,6.87155963) (2.90450070,6.95390936) (2.91279887,7.03751617) (2.92109705,7.12240907) (2.92939522,7.20861797) (2.93769339,7.29617371) (2.94599156,7.38510809) (2.95428973,7.47545393) (2.96258790,7.56724512) (2.97088608,7.66051661) (2.97918425,7.75530449) (2.98748242,7.85164606) (2.99578059,7.94957983) (3.00407876,8.04914560) (3.01237693,8.15038451) (3.02067511,8.25333908) (3.02897328,8.35805330) (3.03727145,8.46457268) (3.04556962,8.57294430) (3.05386779,8.68321689) (3.06216596,8.79544091) (3.07046414,8.90966863) (3.07876231,9.02595420) (3.08706048,9.14435372) (3.09535865,9.26492537) (3.10365682,9.38772948) (3.11195499,9.51282863) (3.12025316,9.64028777) (3.12855134,9.77017431) (3.13684951,9.90255825) (3.14514768,10.03751234) (3.15344585,10.17511214) (3.16174402,10.31543624) (3.17004219,10.45856634) (3.17834037,10.60458747) (3.18663854,10.75358810) (3.19493671,10.90566038) (3.20323488,11.06090026) (3.21153305,11.21940778) (3.21983122,11.38128718) (3.22812940,11.54664723) (3.23642757,11.71560140) (3.24472574,11.88826816) (3.25302391,12.06477123) (3.26132208,12.24523991) (3.26962025,12.42980936) (3.27791842,12.61862096) (3.28621660,12.81182266) (3.29451477,13.00956938) (3.30281294,13.21202340) (3.31111111,13.41935484) (3.31940928,13.63174210) (3.32770745,13.84937238) (3.33600563,14.07244228) (3.34430380,14.30115830) (3.35260197,14.53573756) (3.36090014,14.77640845) (3.36919831,15.02341137) (3.37749648,15.27699955) (3.38579466,15.53743989) (3.39409283,15.80501393) (3.40239100,16.08001883) (3.41068917,16.36276850) (3.41898734,16.65359477) (3.42728551,16.95284872) (3.43558368,17.26090207) (3.44388186,17.57814871) (3.45218003,17.90500642) (3.46047820,18.24191867) (3.46877637,18.58935663) (3.47707454,18.94782141) (3.48537271,19.31784641) (3.49367089,19.70000000)};

\addplot[only marks,mark=o,mark size=2.3pt,
 mark options={draw=criticalCase,fill=white,line width=1.1pt}]
 coordinates {(2,2)};

\node[text=criticalCase,font=\normalsize,fill=white,inner sep=1pt] (cslabel)
 at (axis cs:1.27,2.3) {$\mathcal C_{\mathrm s}$};
\draw[criticalCase,->,line width=.75pt] (cslabel.south east)--(axis cs:1.6,.30);
\node[text=criticalCase,font=\normalsize,fill=white,inner sep=1pt] (cflabel)
 at (axis cs:3.73,14.5) {$\mathcal C_{\mathrm f}$};
\draw[criticalCase,->,line width=.75pt] (cflabel.west)--(axis cs:3.39,15.67213115);
\node[align=center,text=regimeInk,font=\footnotesize\bfseries] (sslabel)
 at (axis cs:1.70,-2.0) {Singular slow diffusion};
\draw[regimeInk,->,line width=.65pt] (sslabel.north)--(axis cs:1.83,.32);
\end{axis}
\node[anchor=north,align=center,font=\small,text=criticalCase] at (6.68,-1.60)
 {$\displaystyle \mathcal C_{\mathrm s}:\ p=\frac{2N}{N+1},\ 0<q<p-1
 \qquad \mathcal C_{\mathrm f}:\ q=\frac{N(p-1)}{N-p},\ 2<p<N$};

\begin{scope}[shift={(0,-2.9)}]
\draw[pattern=north east lines,pattern color=discontinuityInk,draw=gray!70]
 (0.15,0) rectangle (0.70,.25);
\node[anchor=west,font=\footnotesize] at (.85,.125)
 {Discontinuous solutions};
\draw[criticalCase,line width=2.2pt] (9.35,.125)--(9.95,.125);
\node[anchor=west,font=\footnotesize] at (10.10,.125) {Critical cases};
\end{scope}
\node[anchor=north,align=center,font=\footnotesize,text=regimeInk]
 at (6.68,-3.2399999999999998) {Illustration for $N=4$. critical curves are excluded from the hatched regions.};
\end{tikzpicture}%
}

\caption{A single view of all four regimes on common linear $p$ and $q$
axes, illustrated for $N=4$.  The dashed vertical line is $p=2$;
the dotted line is $p=N$. The critical curve tends to infinity as
$p\uparrow N$; its arrow indicates continuation beyond the displayed window.
}
\label{fig:pq-all}
\end{figure}
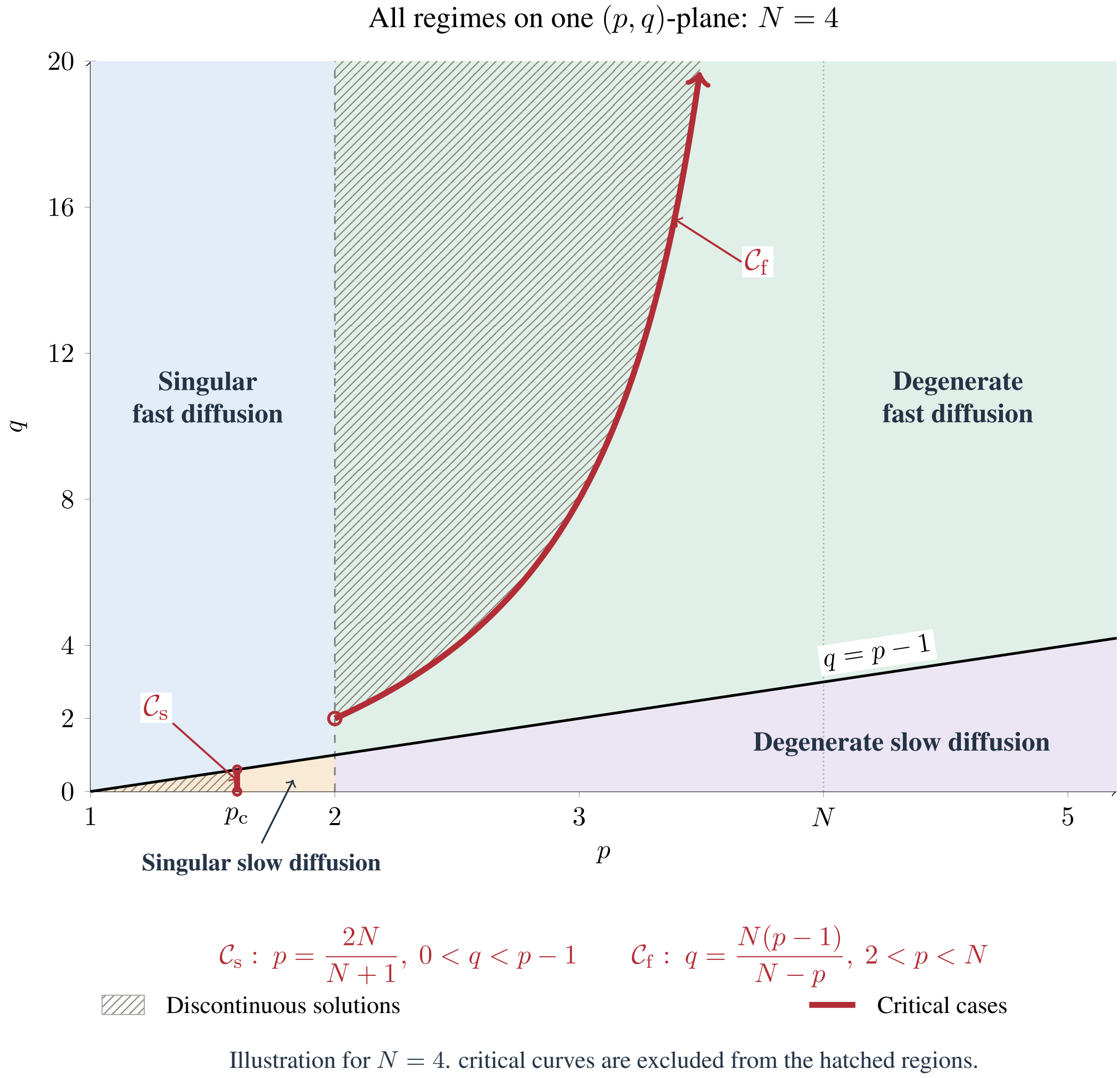

The hatching regions in Figures~\ref{fig:pq} and
\ref{fig:pq-all} represent the parameter sets in which
Theorem~\ref{thm:counter} constructs bounded discontinuous solutions:
\[
\begin{aligned}
 \mathcal D_{\mathrm s}&=\bigg\{(p,q):1<p<\frac{2N}{N+1},\ 0<q<p-1\bigg\},\\[3pt]
 \mathcal D_{\mathrm f}&=\bigg\{(p,q):2<p<N,\ q>\frac{N(p-1)}{N-p}\bigg\}.
\end{aligned}
\]
 The critical curves belong to the H\"older\ ranges of Theorem~\ref{thm:main}.
  Figure~\ref{fig:pq-all} zooms out and shows the same information
on a single plane; the short lower critical
segment is more readily seen in Figure~\ref{fig:pq}.

\subsection{Novelty and significance} 
Doubly nonlinear diffusion equations account for various physical phenomena; see \cite[Chapter~2]{BDGLS-vaz} for detailed discussion.
The mathematical interest of \eqref{eq:main} lies in the interaction
between its two nonlinearities. The equation contains the parabolic
$p$-Laplacian when $q=1$ as well as the porous medium/fast diffusion equations
when $p=2$. The regularity theory
for these particular equations has provided both the motivation and the
principal tools for the doubly nonlinear problem. In particular, the
intrinsic scaling method developed for degenerate and singular parabolic
equations  constitutes the cornerstone of the whole theory; see \cite{ChenDiBenedetto,DB-86, DB-Fried, DiBenedetto,DGV, Urb-08}.

The issue of H\"older regularity for doubly nonlinear equations has been
investigated for several decades, in different formulations and with
different notions of solution. Early contributions in the 1990s include the works of Chen-Zhou \cite{Chen-Zhou},
Ivanov \cite{Ivanov-2,Ivanov}, Porzio-Vespri \cite{Por-Ves}, Vespri \cite{Vespri} and Zhou \cite{Zhou-1}. Further developments can be found in \cite{CH, FSV, GSV, Henriques-13, Henriques-20, Henriques-22, Henriques, Urbano-1, Urbano-2, Misawa, VV}.
We remind the reader that, when comparing these results, the range of parameters is only
one consideration: assumptions on the sign of the solution and the
energy space in its definition also have to be taken into account.
A change of dependent variable between two prototype equations does not
by itself identify the corresponding classes of weak solutions.

The preceding works \cite{BDL,BDLS,Liao-JDE,LS} set up a universal framework and introduce handy tools to attack signed solutions. The homogeneous case
$q=p-1$ was treated in \cite{BDL}; Parts II and III, respectively,
established H\"older regularity throughout the degenerate slow and the
singular fast diffusion regimes. 
The remaining {\it mixed regimes} present a different difficulty: the behavior
of the spatial operator and the dependence of the intrinsic time on the
amplitude no longer favor the same arrangement of the oscillation
argument.

Recently, Gianazza and Jesus \cite{GJ} adapted the method of Vespri and Vestberg \cite{VV} to enter the  degenerate fast diffusion regime, under the strict condition \eqref{eq:strict}$_2$, by making clever use of the so-called integral Harnack inqualities. This result was recovered in 
\cite{CHSSY} and further extended to the singular slow diffusion regime, under the strict condition \eqref{eq:strict}$_1$, by a similar use of integral Harnack inequalities. All of these treated nonnegative solutions.
Skrypnik \cite{Skrypnik} subsequently extended the corresponding
regularity to signed solutions under \eqref{eq:strict}, by establishing integral Harnack inequalities for
nonnegative differences of the signed powers of solutions. These works bring the
regularity theory up to the two critical curves displayed in
Figures~\ref{fig:pq} and~\ref{fig:pq-all}.

The main novelty of the present work consists in including both critical
curves and showing that they are the boundaries of the general regularity
theory in the mixed regimes. More specifically,  Theorem~\ref{thm:main} gives a quantitative
H\"older estimate for bounded, possibly sign-changing solutions, when $(p,q)$
lies exactly on the critical curves, whereas Theorem~\ref{thm:counter} shows that on the
other side of either threshold even bounded nonnegative solutions can
be discontinuous. Thus the restrictions on $p$ and $q$ are not an artifact of the method of proof.

\subsection{Double-intrinsic-scale in oscillation reduction}
All the mentioned works share a common strategy for handling the doubly nonlinear structure: distinguish cylinders on which the solution is separated from zero in the {\it pointwise sense}, relative to its oscillation, from those on which it approaches or crosses zero. The former case is favorable as it allows the use of the $p$-parabolic regularity theory.

Near zero, the argument is more delicate and proceeds through measure alternatives: the solution is separated from zero in the {\it measure theoretical sense} or not. To wit, suppose that $0\le u\le1$ and consider a small level $\eta\in(0,1)$. Depending on whether the set $\{u\ge\eta\}$ occupies a sufficiently large portion of the relevant cylinder, the two alternatives yield oscillation reduction on time scales proportional to $\eta^{q+1-p}$ and $\eta^{2-p}$, respectively. The degenerate slow diffusion and singular fast diffusion regimes are favorable, because the two exponents of $\eta$ have the same sign, which facilitates the choice of a {\it common} cylinder accommodating both alternatives. In the mixed regimes, however, their signs are opposite: decreasing $\eta$ enlarges one time scale and shortens the other, that is, compatibility is at stake.

Although each measure alternative may yield a reduction of oscillation somewhere, the inductive argument can continue only if both lead to a {\it common} smaller cylinder in which the same process can be repeated after normalization.  In the mixed regimes, choosing $\eta$ smaller does not by itself secure this compatibility. One needs additional control of the persistence of positivity in measure, carrying such information forward to the interval where oscillation must be reduced.

In the strict ranges \eqref{eq:strict}, integral Harnack estimates provide this control through a suitable choice of geometric parameters. At the critical thresholds, the favorable difference between the scaling powers disappears, and that choice no longer closes the argument. Our new approach tackles the critical thresholds and restores the required persistence through a {\it quantitative retention estimate}, which is motivated by the {\it conservation of mass}. The same argument can also be adapted to deal with the whole mixed regimes and thus provide a unified perspective. In Section~\ref{S:endpoint}, we further explain this mechanism and show how it yields regularity at the two critical endpoints.

Last but not least, we point out that the discontinuity phenomenon presented in Theorem~\ref{thm:counter} is hinted by the discrepancy of the two scales. For instance, when $q+1-p>0$, a solution with range $[0,1]$ tends to become extinct in finite time. For the same solution, if $2-p<0$, it also tends to stay close to $1$ for a short time. The dramatic difference of the two tendencies leads to potential discontinuity. The method that captures this discontinuity phenomenon together with precise ranges of $p,\,q$ is a proper self-similar construction presented in Section~\ref{sec:radial}. See the graphs of some discontinuous solutions in Section~\ref{sec:prototype}.

\subsection{The endpoint mechanism and conservation of mass} \label{S:endpoint}
The difficulty at the endpoints can already be seen in the singular
$p$-parabolic equation
\[
 \partial_tu-\Div(|Du|^{p-2}Du)=0,
 \qquad 1<p<2.
\]
Let $N\ge2$, and set
\[
 p_c:=\frac{2N}{N+1},\qquad
 \lambda:=N(p-2)+p.
\]
For its Cauchy problem, conservation of mass means that a nonnegative
solution with initial datum $u_o\in L^1(\R^N)$ satisfies
\begin{equation}\label{eq:mass-conservation-intro}
 \int_{\R^N}u(x,t)\,\dx=\int_{\R^N}u_o(x)\,\dx
 \qquad\hbox{for all }t>0.
\end{equation}
The equation is posed in any bounded domains of $\R^N\times\R_+$.
Its divergence form alone does not justify this identity: one must
show that the flux through expanding spatial cutoffs tends to zero.
In the supercritical singular range $p_c<p<2$, Fino, D\"uzg\"un and
Vespri \cite{FDV} establish mass conservation for a structural
class and compactly supported finite nonnegative measure data. Their
proof uses integral Harnack and local boundedness estimates. The former
has the form
\begin{align}\label{eq:integral-harnack-intro}
 \sup_{s\le\tau\le t}\int_{B_R}u(x,\tau)\,\dx
 &\le\boldsymbol\gamma
       \inf_{s\le\tau\le t}\int_{B_{2R}}u(x,\tau)\,\dx+\boldsymbol\gamma
       \left(\frac{t-s}{R^\lambda}\right)^{\frac1{2-p}}.
\end{align}
It is valid throughout $1<p<2$; see \cite[Appendix~A]{DGV}.
The strict inequality $p>p_c$ makes the power $\lambda$ positive and the additive error decay as
$R\to\infty$. Together with an $L^1$--$L^\infty$ estimate, it
also leads to a far-field bound,
which is used to control the flux.

At $p=p_c$, however, $\lambda=0$: enlarging the ball no longer
reduces the error in \eqref{eq:integral-harnack-intro}. Moreover,
the $L^1$--$L^\infty$ estimate used in that proof requires
$\lambda>0$, and the spatial power $\frac{p}{2-p}$ reaches the borderline
value $N$. Thus the supercritical argument does not pass to the
endpoint, although the integral Harnack inequality itself remains
valid. Mass conservation at $p=p_c$ is nevertheless known for the
nonnegative $L^1$ semigroup solutions of the prototype equation;
see \cite{Benilan-Crandall} and \cite[Theorem~7.3]{Vazquez-mass}.

A related obstruction occurs in the regularity argument of
\cite{VV, GJ, CHSSY, Skrypnik}. Essentially, mass conservation in the language of regularity means preserving positivity in measure along the time direction.
For the $p$-parabolic equation, the integral Harnack inequality \eqref{eq:integral-harnack-intro} bounds an earlier spatial integral by a later integral over a larger ball and an additive error. The strict condition \(p>p_c\) allows this error to be reduced by spatial enlargement, ensuring that a definite fraction of the initial integral persists. Said differently, local mass can be largely retained for a given time period, provided the spatial domain is large enough to hold it. At the critical relation, the spatial powers balance exactly, and enlarging the cylinder no longer reduces the error relative to the integral that must be retained. The parameter choice available in the strict range therefore fails to guarantee persistence over the time interval required for oscillation reduction. The integral Harnack
inequalities do not themselves
require those strict conditions. Hence the two difficulties have the
same source: the loss of a scaling gain needed to control the flux,
globally for conservation and locally for retention. Failure of these
arguments does not imply failure of either conclusion at the endpoint.

Our approach recovers a small factor by spreading the cutoff over
a logarithmic annulus. To explain its two uses, both global and local ones, first keep $p=p_c$
and set
\[
 \psi_L(x):=\begin{cases}
 1,&|x|\le1,\\
 \displaystyle\frac{\log(L/|x|)}{\log L},&1<|x|<L,\\
 0,&|x|\ge L,
 \end{cases}
 \qquad
 Y_L(t):=\int_{B_L}u(x,t)\psi_L^N(x)\,\dx.
\]
A negative-power test, combined with a matching radial weight,
controls the absolute flux through this cutoff. For solutions, the
calculation in Lemma~\ref{lem:mass}, with $Q=1$, yields for $0<s<t$,
\begin{align}\label{eq:critical-flux-intro}
 |Y_L(t)-Y_L(s)|
 \le \frac{\boldsymbol\gamma(t-s)^{\frac1p}}{(\log L)^{\frac{N-1}{N}}}
       X_{L,t}^{\frac{N-1}{N}}+\frac{\boldsymbol\gamma(t-s)}{(\log L)^{p-1}}
       X_{L,t}^{p-1},
\end{align}
where
\[
 X_{L,t}:=\max_{0\le\tau\le t}Y_L(\tau).
\]
The critical relation cancels the spatial powers, while the
logarithmic cutoff supplies the small factors that are absent from
\eqref{eq:integral-harnack-intro}.

For the Cauchy problem with bounded integrable data,
$L^1$-contractivity gives
$X_{L,t}\le\|u_o\|_{L^1(\R^N)}$, independently of $L$; this bound
does not presuppose conservation. Sending $L\to\infty$ in
\eqref{eq:critical-flux-intro}, and using $\psi_L\uparrow1$, proves
\eqref{eq:mass-conservation-intro}. 
Thus the estimate recovers the known critical mass conservation
law. We will give further consequences of our new estimates in this direction; see Appendix~\ref{app:mass}.

For local regularity, there is neither a whole-space solution nor a
global $L^1$ bound available. Instead, one has an initial integral
bounded from below, and needs to retain a definite fraction of it
inside a fixed enlargement of the cylinder. This is the content of
Proposition~\ref{lem:mass}. More generally, let
$$\partial_tH(v)-\Div\mathcal C(x,t,v,Dv)\ge0,$$ where $H(v)$ is
comparable to $v^Q$ and
\[
 Q(N-p)=N(p-1).
\]
Writing $\psi=\psi_L$, set
\[
 Y(t):=\int_{B_L}H(v(x,t))\psi^N\,\dx,
 \qquad X_t:=\max_{0\le s\le t}Y(s).
\]
The same calculation, now using the supersolution inequality, gives
\begin{align*}%\label{eq:gain-intro}
 X_t\le Y(t)
 +\frac{\boldsymbol\gamma S^{\frac1p}}{(\log L)^{\frac{N-1}{N}}}
                 X_t^{\frac{N-1}{N}} + \frac{\boldsymbol\gamma S}{(\log L)^{\frac{N-p}{N}}}
                 X_t^{\frac{N-p}{N}}.
\end{align*}
If $Y(0)\ge m_o>0$, then $X_t\ge m_o$. Since both powers of $X_t$
on the right are smaller than one, choosing $L$ sufficiently large
absorbs the errors into $\frac12X_t$ and gives
$Y(t)\ge\frac12X_t\ge\frac12m_o$ for $0<t<S$. Unlike the Cauchy
argument, this requires only one fixed radius, chosen in terms of
$m_o$, $S$ and the structural data. For a bounded supersolution,
the retained integral gives a positive measure of a superlevel set,
which is the input for expansion of positivity.

Both endpoints in this paper fit this argument. At $p=p_c$ we apply
it to a truncated enthalpy deficit near an extremal level separated
from zero. Its equation has a linear time derivative, so $Q=1$;
the critical relation belongs to this deficit equation, rather than
to the mass scaling of the original slow diffusion equation. At
$q=\frac{N(p-1)}{N-p}$, $p>2$, we apply it to a shifted solution with
$Q=q$. The estimates are uniform in the small shift used to handle
the negative part. Corollaries~\ref{cor:linear-mass}
and~\ref{lem:direct-mass} record the two applications.

The subsequent positivity arguments use, respectively, singular
$p$-parabolic expansion of positivity and an expansion of positivity of signed solutions to doubly nonlinear equations in the fast regime; see Section~\ref{sec:positivity}.
After normalization, the retained measure and the spatial enlargement
are fixed in terms of the data, yielding a uniform reduction of
oscillation and hence H\"older continuity. In this way the same
logarithmic flux estimate both recovers mass conservation for the
critical Cauchy problem and supplies the local retention needed to
resolve the two critical regularity cases.

\subsection{Boundedness, Harnack and Hölder estimates} 
The relation between local boundedness, H\"older continuity, and
Harnack's inequalities deserves further discussion. In the classical
uniformly parabolic theory these properties are closely connected:
local boundedness and positivity estimates lead to Harnack's
inequalities, which in turn yield a reduction of oscillation.
For doubly nonlinear equations, however, this connection depends
on the balance between the two nonlinearities. Our results show
that the ranges of validity of these three properties need not
coincide, even within the same structural class.

To see this distinction, fix $2<p<N$ and write
\[
 q_{\mathrm H}:=\frac{N(p-1)}{N-p},
 \qquad
 q_{\mathrm B}:=\frac{N(p-1)+p}{N-p}.
\]
The intrinsic Harnack estimates of \cite{BDGLS-cv} hold in the
strict range $p-1<q<q_{\mathrm H}$, and this restriction is sharp.
On the other hand, local boundedness of nonnegative weak solutions
follows from their natural energy class throughout the larger
range $p-1<q<q_{\mathrm B}$; see
\cite[Theorem~4.1 and Corollary~4.3]{BDGLS-cv}.
Theorem~\ref{thm:main} includes $q=q_{\mathrm H}$ in the
H\"older regularity range, whereas Theorem~\ref{thm:counter}
provides bounded discontinuous solutions for $q>q_{\mathrm H}$.
In particular, in the nonempty interval
\[
 q_{\mathrm H}<q<q_{\mathrm B},
\]
local boundedness is a consequence of the equation and its energy
class, but continuity is not. The loss of continuity therefore
cannot be attributed to a failure of local boundedness.

H\"older continuity in the absence of the usual universal
intrinsic Harnack estimate is already familiar from classical
fast diffusion; see \cite{ChenDiBenedetto,DGV}. The additional
feature here is that, in the degenerate fast diffusion regime,
the critical curve also marks the boundary of H\"older
regularity for the general structural class (note that $q_c=q_{\mathrm H}$), although the
boundedness range extends strictly beyond it. The endpoint
theorem and the discontinuous examples together distinguish
a threshold for oscillation decay from one for boundedness.

The singular slow diffusion regime exhibits the complementary
phenomenon. The forward intrinsic Harnack inequality of
\cite{BHSS} holds throughout $0<q<p-1$, including the range
of the discontinuous examples in Theorem~\ref{thm:counter}.
Hence even local boundedness together with this Harnack
inequality does not force continuity. There is no contradiction
with the classical oscillation argument: subtracting an extremal
level changes the nonlinear time law, and the intrinsic waiting
time in the forward comparison need not resolve the shrinking
space-time region responsible for discontinuity.

Consequently, the distinction is not simply that Harnack
inequalities are stronger than H\"older estimates, or that
boundedness is weaker than continuity. In the mixed regimes,
the equation can control amplitudes without controlling
oscillations, and it can propagate positive values in its
intrinsic forward geometry without enforcing continuity.
Our results locate precisely where these mechanisms separate.
The examples and the relevant Harnack geometries are discussed
further in Section~\ref{sec:harn}.

\subsection{Weak solutions and notation}
 
\begin{definition} \label{def-weak-local}
    A local weak solution is a function
\begin{equation*}%%%\label{eq:weak-class}
 u\in  L^p_{\loc}((0,T);W^{1,p}_{\loc}(E))
\end{equation*}
such that
\begin{equation}\label{eq:weak}
\iint_{E_T}
 \big[- \beta(u) \partial_t\varphi+\A(x,t,u,Du)\cdot D\varphi\big]\d x\d t=0
\end{equation}
for all test functions $\varphi\in C_c^\infty( E_T)$.
 Replacing equality in \eqref{eq:weak}
by $\le0$ or $\ge0$ for nonnegative test functions defines sub- or supersolutions respectively.
\end{definition}
\begin{remark}\label{rem:test-class}\upshape
The notion of solution is the same one as in \cite{BDGLS-cv, BDL, BDLS, BHSS, LS}.
    The extension of admissibility of $\varphi$ to the usual Sobolev classes follows by approximation.
    In case of solution, the weak formulation will yield $u\in C_{\loc}((0,T);L^{q+1}_{\loc}(E))$.
    In case of sub- and supersolutions, the time traces need not be continuous in $L^{q+1}$. However, the time traces \(\|u(t)\|_{L^{q+1}}\) are well-defined a.e. and are locally bounded on the time interval under consideration.
\end{remark}

Symbols for balls $B_r(x_o)$ and for cylinders are standard:
\begin{align*}
     Q_{r,s}(x_o,t_o):=B_r(x_o)\times(t_o-s,t_o),\qquad
 Q_r^\omega(x_o,t_o):=Q_{r,\omega^{q+1-p}r^p}(x_o,t_o).
\end{align*}
We also use $Q_{r}(x_o,t_o)=Q_{r,r^p}(x_o,t_o)=Q^1_{r}(x_o,t_o)$.
Centers $x_o$ and $(x_o,t_o)$ will be omitted when they are the origin or when they are clear from the context. 

Critical exponents are 
\begin{equation*}%\label{eq:critical-exp}
    p_c:=\frac{2N}{N+1},\qquad q_c:=\frac{N(p-1)}{N-p}\quad\text{for }\>\> 2<p<N.
\end{equation*}

Throughout this paper, we denote
$$\mathrm{data}\equiv\data.$$
A positive constant denoted by $\boldsymbol\gamma$ may change from line to line;
its dependence is specified when it includes quantities other than the data.

\section{Energy estimates and truncation}%\label{sec:prelim}
\subsection{Energy and truncation}
For a real number $k$, consider the truncations
\[
(u-k)_+=\max\{u-k,\, 0\},\qquad (u-k)_-=(k-u)_+.
\]
Let
\[
 \mathfrak g_\pm(u,k):=
 q\int_0^{(u-k)_\pm}|k\pm s|^{q-1}s\,\d s.
\]
The energy estimates can be found in \cite[Proposition~2.1]{BDLS}.
\begin{proposition}%\label{Prop:2:1}
	Let $u$ be a local weak sub(super)-solution to \eqref{eq:main}--\eqref{eq:structure} in $E_T$.
	There exists a constant $\boldsymbol \gamma(C_o,C_1,p)>0$, such that
 	for all cylinders $Q_{R,S}\equiv Q_{R,S}(x_o,t_o) \Subset E_T$,
 	every $k\in\R$, and every nonnegative, piecewise smooth cutoff function
 	$\zeta$ vanishing on $\partial B_{R}(x_o)\times (t_o-S,t_o)$,  there holds
\begin{align*}
	\max\bigg\{\sup_{t_o-S<t<t_o}&\int_{B_R(x_o)\times\{t\}}	
	\zeta^p\mathfrak g_\pm (u,k)\,\dx
	,
	\iint_{Q_{R,S}}\zeta^p|D(u-k)_\pm|^p\,\dx\dt\bigg\}\\
	&\le
	\boldsymbol \gamma\iint_{Q_{R,S}}
		\Big[
		(u-k)^{p}_\pm|D\zeta|^p + \mathfrak g_\pm (u,k)|\partial_t\zeta^p|
		\Big]
		\,\dx\dt\\
	&\phantom{\le\,}
	+\int_{B_R(x_o)\times \{t_o-S\}} \zeta^p \mathfrak g_\pm (u,k)\,\dx.
\end{align*}
\end{proposition}

\begin{remark}\label{rem:subharmonic}\upshape
    The usual parabolic truncation
property holds true: $\max\{u,k\}$ is a subsolution if $u$ is a solution, and
$\min\{u,k\}$ is a supersolution. See \cite[Appendix A]{BDLS}.
\end{remark}

\begin{remark}\upshape
    Whenever $u$ solves \eqref{eq:main}--\eqref{eq:structure}, the normalization
\begin{equation}\label{eq:normalization}
 v(y,\tau)=\frac{u(x_o+ry,t_o+\omega^{q+1-p}r^p\tau)}{\omega}
\end{equation}
solves a similar equation in the transformed domain, with the transformed field
$$
(r/\omega)^{p-1}\A(x,t,\omega v,(\omega/r)Dv)
$$
which preserves the same structure as \eqref{eq:structure}.
\end{remark}

\section{Mass retention at the critical exponent}%\label{sec:mass}
This section provides the central mechanism of mass retention.
We prove a common estimate for supersolutions with an effective time
law $u^Q$. The original exponent $q$ in \eqref{eq:main} is unchanged.
The choices $Q=1$ and $Q=q$ will give the two endpoint estimates.
Throughout this section, assume
\begin{equation*}%\label{eq:effective-critical}
 1<p<N,\qquad Q\ge1,\qquad Q(N-p)=N(p-1).
\end{equation*}
In particular,  we have $Q>p-1$.

\subsection{The common retention estimate}
\begin{proposition}[Critical mass retention]\label{lem:mass}
Let $h_o>0$, and let $H$ be a strictly increasing $C^1([h_o,\infty))$ function, satisfying
\begin{equation}\label{eq:H-bounds}
 c_Hr^Q\le H(r)\le C_Hr^Q,\qquad
 0\le H'(r)\le C_Hr^{Q-1}\quad\hbox{for }r\ge h_o,
\end{equation}
where $c_H,\, C_H>0$. Fix $m_o,\,S_o>0$. There exists $L>4$, depending
only on $m_o$, $S_o$, $c_H$, $C_H$ and the $\mathrm{data}$, with the following
property:\\
Let $0<S\le S_o$, and let $v\ge h_o$ be a bounded weak supersolution,
defined in a similar way as in Definition~\ref{def-weak-local}, to
\begin{equation}\label{eq:retention-equation}
 \partial_tH(v)-\Div\mathcal C(x,t,v,Dv)= 0 
 \quad\hbox{in }B_{2L}\times(0,S),
\end{equation}
where $\mathcal C$ satisfies \eqref{eq:structure} with constants
$C_o,C_1$. Assume that $H(v)$ has a continuous local $L^1$ time trace,
including the initial time, and that
\begin{equation*}%\label{eq:mass-initial}
 \int_{B_1}H(v(x,0))\,\dx\ge m_o.
\end{equation*}
Then, for all $0<t<S$,
\begin{equation}\label{eq:mass-retention} Y(t):=\int_{B_L}H(v(x,t))\psi^N\,\dx\ge\frac{m_o}{2},
\end{equation}
where 
\begin{equation}\label{eq:log-cutoff}
 \psi(x)=\begin{cases}
 1,&|x|\le1,\\
 \displaystyle\frac{\log(L/|x|)}{\log L},&1<|x|<L,\\
 0,&|x|\ge L.
 \end{cases}
\end{equation}

If in addiction $v\le K$, then there exist $h,\vartheta\in(0,1)$, depending also on $K$, such that for all $0<t<S$,
\begin{equation}\label{eq:mass-measure}
 |B_L\cap\{v(\cdot,t)\ge h\}|\ge\vartheta|B_L|.
\end{equation}
\end{proposition}

\begin{proof}
The constants in this proof depend only on
$N,p,Q,C_o,C_1,c_H,C_H$, unless specified otherwise.
Choose 
\[
 0<\delta<\min\left\{1,\, p-1,\, \frac Q{p-1}-1\right\},
\]
take 
\begin{equation*}%\label{eq:direct-exponents}
 b:=\frac{N\delta}{Q},\quad a:=N-b>p, \quad k:=\log L\ge1 \ ,
\end{equation*} 
 where $L$ will be chosen later on, introduce the energy weight
\begin{equation*}%\label{eq:direct-weight}
 \zeta(x)=\phi^{-b}(x)\psi^a(x), \quad \mbox{where} \ \ \phi(x):=\max\{1,|x|\} ,
\end{equation*}
and, for fixed $0<t<S$, consider the finite identity \[ m_o \le X_t:=\max_{0\le\tau\le t}Y(\tau). \]
Noting that $\zeta$ is an admissible spatial cutoff function  (see Remark~\ref{rem:test-class}),
supported in $\overline{B_L}\Subset B_{2L}$, consider as test function $\varphi= v^{-\delta}\zeta$ over $B_L\times(s,t)$, for fixed $0\le s<t$. Modulo a time mollification, the parabolic term can be estimated by  
\[ \int_{B_L}[J(v(t))-J(v(s))]\zeta\,\dx,\qquad \text{where}\quad J(v):=\int_{h_o}^v  H'(r)r^{-\delta}\, \d r. \]
Therefore, the supersolution inequality yields
\begin{align*}
 \delta C_o\iint_{B_L\times(s,t)}|Dv|^p v^{-1-\delta}\zeta\,\dx\d\tau
 &\le \int_{B_L}[J(v(t))-J(v(s))]\zeta\,\dx\\
 &\quad+\iint_{B_L\times(s,t)}
       v^{-\delta}\mathcal C(x,\tau,v,Dv)\cdot D\zeta\,\dx\d\tau.
\end{align*}
Discarding the nonpositive initial term, estimating the terminal term by recalling \eqref{eq:H-bounds}:
\[ 0 \le J(v)=\int_{h_o}^v  H'(r)r^{-\delta}\, \d r \le \boldsymbol{\gamma} v^{Q-\delta} \ ,
\]
and applying Young's inequality after using the growth structure condition to the last integral, we obtain
\begin{align}\label{eq:direct-energy}
\iint_{B_L\times(s,t)}&|Dv|^p v^{-1-\delta}\zeta\,\d x\d\tau
 \notag\\
 &\le \boldsymbol{\gamma}\int_{B_L\times\{t\}}v^{Q-\delta} \zeta\,\d x
 +\boldsymbol{\gamma}\iint_{B_L\times(s,t)}
     v^{p-1-\delta}\frac{|D\zeta|^p}{\zeta^{p-1}}\,\d x\d\tau.
\end{align} 

 We now estimate the two terms on  the right-hand side of \eqref{eq:direct-energy}. For the first one,  H\"older's inequality
and \eqref{eq:H-bounds} yield
\begin{align}\label{eq:direct-terminal}
 \int_{B_L\times\{t\}} v ^{Q-\delta}\zeta\,\d x
 &=\int_{B_L\times\{t\}} (v^Q\psi^N)^{1-\frac{\delta}{Q}}\phi^{-b}\,\dx\notag\\
 &\le \boldsymbol{\gamma} Y(t)^{1-\frac{\delta}{Q}}
        \left(\int_{B_L}\phi^{-N}\,\d x\right)^{\frac{\delta}{Q}}
 \le \boldsymbol{\gamma} k^{\frac{\delta}{Q}}Y(t)^{1-\frac{\delta}{Q}},
\end{align}
the last estimate being a consequence of
\[\int_{B_L}\phi^{-N}\,\d x =|B_1| + \int_{\{1<|x|<L\}} |x|^{-N}\,\d x \leq \boldsymbol\gamma(N) k \ .\]
To estimate the last term of \eqref{eq:direct-energy}, we first note that the gradient of $\zeta$ vanishes in $B_1$. Thus, the relevant domain of integration is the annulus $\mathcal A_L:=B_L\setminus\overline{B_1}$, on which we have 
\begin{equation}\label{eq:Dz-Dpsi}
     |D\zeta(x)|=|x|^{-b-1}\psi^{a-1}
             \left(b\psi+\frac a k\right),
 \qquad |D\psi(x)|=\frac1{k|x|} .
\end{equation}
Moreover, the critical exponent  $Q=\frac{N(p-1)}{N-p}$ gives the exact
identities
\begin{equation}\label{eq:direct-cancellations-one}
a-p=N\frac{p-1-\delta}{Q}, \qquad  b+p=N\bigg(1-\frac{p-1-\delta}{Q}\bigg) \ , 
\end{equation}
and the estimates $b\psi+a/k\le N$ and $0<\frac{p-1-\delta}{Q}<1$.
Therefore, using these facts, and applying Hölder's inequality at each time, for the last term of \eqref{eq:direct-energy} we find that
\begin{align}\label{eq:direct-cutoff-energy}\nonumber
    \iint_{B_L\times(s,t)}&
     v^{p-1-\delta}\frac{|D\zeta|^p}{\zeta^{p-1}}\,\d x\d\tau 
     \\& = \iint_{\mathcal{A}_L\times(s,t)} v^{p-1-\delta}\psi^{a-p}|x|^{-(p+b)} 
       \left(b\psi+\frac a k\right)^p \, \dx\d\tau \nonumber \\ 
       & = \iint_{\mathcal{A}_L\times(s,t)}  (v^Q\psi^N)^{\frac{p-1-\delta}{Q}}|x|^{-N(1-\frac{p-1-\delta}{Q})}
       \left(b\psi+\frac a k\right)^p \, \dx\d\tau \nonumber \\
       & \le  N^p \iint_{\mathcal{A}_L\times(s,t)}  (v^Q\psi^N)^{\frac{p-1-\delta}{Q}}|x|^{-N(1-\frac{p-1-\delta}{Q})} \, \dx \d\tau \nonumber \\
       &\le N^p\int_s^t\bigg(\int_{\mathcal{A}_L} v^Q\psi^N \,\dx\bigg)^{\frac{p-1-\delta}{Q}}\bigg(\int_{\mathcal A_L}|x|^{-N}\,\d x\bigg)^{1-\frac{p-1-\delta}{Q}}\,\d\tau \nonumber \\
 &\le \boldsymbol{\gamma}(t-s)k^{1-\frac{p-1-\delta}{Q}}X_t^{\frac{p-1-\delta}{Q}}.
 \end{align}
Combining \eqref{eq:direct-terminal} and \eqref{eq:direct-cutoff-energy} in \eqref{eq:direct-energy}, we have
\begin{equation}\label{eq:direct-G}
 \iint_{B_L\times(s,t)}|Dv|^p v^{-1-\delta}\zeta\,\d x\d\tau\le\boldsymbol{\gamma} k^{\frac{\delta}{Q}}Y(t)^{1-\frac{\delta}{Q}}
            +\boldsymbol{\gamma}(t-s)k^{1-\frac{p-1-\delta}{Q}}X_t^{\frac{p-1-\delta}{Q}}.
\end{equation}
We are now one step away from proving \eqref {eq:mass-retention}. For that purpose we test \eqref{eq:retention-equation} with the spatial function $\psi^N$, which is admissible by density (see Remark~\ref{rem:test-class}).
The  weak formulation and the growth bound in \eqref{eq:structure} imply
\begin{align}\label{eq:direct-flux} \notag
 Y(s)-Y(t)
 &\le \boldsymbol{\gamma}\iint_{B_L\times(s,t)} |Dv|^{p-1}|D(\psi^N)|\,\dx\d\tau\notag\\
 &\le \boldsymbol{\gamma} \bigg(\iint_{B_L\times(s,t)}|Dv|^p v^{-1-\delta}\zeta\,\d x\d\tau\bigg)^{\frac{p-1}{p}}\\
 &\qquad \cdot \bigg(\iint_{B_L\times(s,t)} v^{(1+\delta)(p-1)}
                 \frac{|D(\psi^N)|^p}{\zeta^{p-1}}\,\dx\d \tau\bigg)^{\frac1p}.\notag
\end{align}
The first integral on the right-hand side is already estimated in \eqref{eq:direct-G}, whereas the second one effectively takes place on the annulus $\mathcal{A}_L$. Noticing 
 \begin{equation}\label{eq:direct-cancellations-two}
\begin{aligned}
 b(p-1)-p&=-N\bigg(1-\frac{(1+\delta)(p-1)}{Q}\bigg),\\
 p(N-1)-a(p-1)&=N\frac{(1+\delta)(p-1)}{Q}
\end{aligned}
\end{equation}
with $0<\frac{(1+\delta)(p-1)}{Q}<1$, and using  \eqref{eq:Dz-Dpsi}, we find
\[
 v^{(1+\delta)(p-1)}\frac{|D(\psi^N)|^p}{\zeta^{p-1}}
 =\frac{N^p}{k^p}(v^Q\psi^N)^{\frac{(1+\delta)(p-1)}{Q}}
                  |x|^{-N(1-\frac{(1+\delta)(p-1)}{Q})}
 \quad\text{on }\mathcal A_L.
\]
By taking these into account, together with  H\"older's inequality, we arrive at
\begin{align}\label{eq:direct-W}\nonumber
 \iint_{B_L\times(s,t)} & v^{(1+\delta)(p-1)}
                 \frac{|D(\psi^N)|^p}{\zeta^{p-1}}\,\dx\d \tau\\ \nonumber
                 &\le \frac{N^p}{k^p} \iint_{\mathcal{A}_L\times(s,t)} (v^Q\psi^N)^{\frac{(1+\delta)(p-1)}{Q}}
                  |x|^{-N[1-\frac{(1+\delta)(p-1)}{Q}]}\,\dx\d \tau\\ \nonumber
                  &\le \frac{N^p}{k^p} \int_s^t\bigg(\int_{\mathcal A_L} v^Q\psi^N \,\dx\bigg)^{\frac{(1+\delta)(p-1)}{Q}}\bigg(\int_{\mathcal A_L}|x|^{-N}\,\d x\bigg)^{1-\frac{(1+\delta)(p-1)}{Q}}\,\d\tau\\
                 &\le \boldsymbol{\gamma}(t-s)k^{1-\frac{(1+\delta)(p-1)}{Q}-p}X_t^{\frac{(1+\delta)(p-1)}{Q}}.
\end{align}
 Substituting
\eqref{eq:direct-G} and \eqref{eq:direct-W} in
\eqref{eq:direct-flux}, using $Y(t)\le X_t$ and considering
\[ \mu:= \frac{(Q-\delta)(p-1)+(1+\delta)(p-1)}{pQ} =\frac{(p-1)(Q+1)}{pQ}=\frac{N-1}{N} \in (0,1)  \]
and 
\[\theta:= \frac{(p-1-\delta)(p-1)+(1+\delta)(p-1)}{pQ} =\frac{p-1}{Q}=\frac{N-p}{N} \in (0,1) , \] we obtain
\begin{equation}\label{eq:direct-log-gain}
 Y(s)\le Y(t)+\boldsymbol{\gamma}(t-s)^{\frac1p}k^{-\mu}X_t^\mu
                    +\boldsymbol{\gamma}(t-s)k^{-\theta}X_t^\theta,
\end{equation}
and finally, taking the supremum in \eqref{eq:direct-log-gain} over $s\in[0,t]$ yields
\begin{align}\label{eq:direct-sup}
 X_t &\le Y(t)+\boldsymbol{\gamma} S_o^{\frac1p}k^{-\mu}X_t^\mu +\boldsymbol{\gamma} S_ok^{-\theta}X_t^\theta \nonumber \\
   &\le  Y(t)+ \left\{ \boldsymbol{\gamma} S_o^{\frac1p}k^{-\mu}m_o^{\mu-1}
       +\boldsymbol{\gamma} S_ok^{-\theta}m_o^{\theta-1} \right\}X_t\nonumber \\
& \le  Y(t)+ \frac{1}{2}  X_t
\end{align}
once we choose $k\ge1$, depending only on $m_o$, $S_o$ and the indicated structural parameters, so large that
\begin{equation*}%\label{eq:choose-log-radius}
 \boldsymbol{\gamma} S_o^{\frac1p}k^{-\mu}m_o^{\mu-1}
       +\boldsymbol{\gamma} S_ok^{-\theta}m_o^{\theta-1}\le\frac12,
 \qquad \mbox{ and then take} \ \ L=e^k.
\end{equation*}
Hence $Y(t)\ge \frac12X_t \ge \frac12m_o $.

 Finally, suppose $v\le K$. Choose
\[
 h=\min\left\{\frac12,\frac K2,
        \left(\frac{m_o}{4C_H|B_L|}\right)^{\frac1Q}\right\},
 \qquad
 \vartheta=\min\left\{\frac12,
              \frac{m_o}{4C_HK^Q|B_L|}\right\}.
\]
By using \eqref{eq:H-bounds} and splitting  the retained integral, one gets
\[
 \frac{m_o}{2}\le Y(t)
 \le C_Hh^Q|B_L|+C_HK^Q|B_L\cap\{v(\cdot,t)\ge h\}| ,
\]
completing therefore \eqref{eq:mass-measure}.
\end{proof}

\begin{remark}\upshape
The estimate retains a weighted local integral; it does not assert
global mass conservation. Neither compact support of the initial
datum nor an upper bound on the total mass independent of $L$ is
used. The two sublinear powers of $X_t$ in \eqref{eq:direct-sup}
allow the errors to be absorbed without such an upper bound.
\end{remark}

\subsection{The linear time law}
Let us first examine the consequence of Proposition~\ref{lem:mass} for the first critical exponent $Q=1$.
\begin{corollary}\label{cor:linear-mass}
Let $p=\frac{2N}{N+1}$, and fix $m_o,S_o>0$. There exists $L>4$,
depending only on these numbers and $N,p,C_o,C_1$, such that the
following holds. Let $0<S\le S_o$ and let $w\ge0$ be a bounded
weak supersolution to
\[
 \partial_t w-\Div\mathcal C(x,t,w,Dw)=0
 \quad\hbox{in }B_{2L}\times(0,S),
\]
with continuous local $L^1$ time trace and
$$\int_{B_1}w(x,0)\,\dx\ge m_o.$$ Then, for all $0<t<S$,
\[
 \int_{B_L}w(x,t)\psi^N\,\dx\ge\frac{m_o}{2},
\]
 for $\psi$ as in \eqref{eq:log-cutoff}.
If $w\le K$, the conclusion \eqref{eq:mass-measure} holds with $w$
in place of $v$, with constants depending additionally on $K$.
\end{corollary}

\begin{proof}
For $\epsilon>0$, the function $v_\epsilon=w+\epsilon$ is a
supersolution with linear time law and vector field
$\mathcal C_\epsilon(x,t,r,\xi)=\mathcal C(x,t,r-\epsilon,\xi)$,
with unchanged structural bounds.  By applying Proposition~\ref{lem:mass} for $Q=1$, $H(r)=r$ and $h_o=\epsilon$, one assures the existence of a radius $L=L(m_o,S_o, C_o,C_1, p, N)$ for which 
\[ \frac{m_o}{2} \leq 
 \int_{B_L}v_\epsilon(t)\psi^N\,\dx
=\int_{B_L}w(t)\psi^N\,\dx+\epsilon\int_{B_L}\psi^N\,\dx . \] 
We then take the limit $\epsilon\downarrow0$ and arrive at the desired estimate 
\[ \int_{B_L}w(t)\psi^N\,\dx \ge \frac{m_o}{2}.\]
The same splitting as in Proposition~\ref{lem:mass}, now applied to $w$
itself, gives the measure estimate. The choice of $L$ precedes this
limit; no uniform integrability on expanding balls is required.
\end{proof}

\subsection{Mass retention for signed solutions}
Next, we obtain a similar consequence for the second critical exponent $Q=q$.
\begin{corollary}\label{lem:direct-mass}
Let $2<p<N$ and $q=\frac{N(p-1)}{N-p}$. Fix $m_o,S_o>0$.
There exists $L>4$, depending only on $m_o,S_o$ and the $\mathrm{data}$, with
the following property. Let $0<\eta\le1$, $0<S\le S_o$, and let
$u\ge-\eta$ be a bounded weak solution to
\eqref{eq:main}--\eqref{eq:structure} in $B_{2L}\times(0,S)$,
having an initial energy trace. Set
\[
 v:=u+2\eta\ge\eta,\qquad
 \mathcal H_\eta(v):=\beta(v-2\eta)-\beta(-2\eta).
\]
If
\begin{equation*}%\label{eq:direct-initial}
 \int_{B_1}\mathcal H_\eta(v(x,0))\,\dx\ge m_o,
\end{equation*}
then, for all $0<t<S$,
\begin{equation*}%\label{eq:direct-retention}
 \int_{B_L}\mathcal H_\eta(v(x,t))\psi^N\,\dx\ge\frac{m_o}{2},
\end{equation*}
 where $\psi$ is taken as in \eqref{eq:log-cutoff}.
The choice of $L$ is independent of $\eta$ and of an upper bound for
$u$. If also $u\le K$, $K\ge1$, there exist $h,\vartheta\in(0,1)$,
depending only on $m_o,S_o,K$ and the $\mathrm{data}$, such that  for all $0<t<S$,
\begin{equation}\label{eq:direct-measure}
 |B_L\cap\{u(\cdot,t)+2\eta\ge h\}|\ge\vartheta|B_L|.
\end{equation}
\end{corollary}

\begin{proof}
The shifted function solves
\[
 \partial_t\mathcal H_\eta(v)
 -\Div\A(x,t,v-2\eta,Dv)=0.
\]
On the range $v\ge\eta$, the signed power inequality gives
\begin{equation}\label{eq:shifted-power-bounds}
 2^{1-q}v^q\le\mathcal H_\eta(v)\le C(q)v^q,
 \qquad 0\le\mathcal H_\eta'(v)\le C(q)v^{q-1}.
\end{equation}
Indeed, $\beta(r'+r)-\beta(r')\ge2^{1-q}r^q$ for $r\ge0$ and $r'\in\R$;
for the upper bounds use $\eta\le v$ and $|v-2\eta|\le3v$.
Apply Proposition~\ref{lem:mass} with $Q=q$, $H=\mathcal H_\eta$ and
$h_o=\eta$. Its constants are uniform in $\eta$. If $u\le K$,
then $v\le K+2$, and the measure conclusion \eqref{eq:direct-measure} is a direct consequence of the same lemma.
\end{proof}

\section{Positivity tools}\label{sec:positivity}
We state the forms of the known positivity results used in the proof.
 In particular, none of
the statements in this section requires either strict inequality in
\eqref{eq:strict}.

\begin{lemma}[De Giorgi-type lemma]\label{lem:DG}
Suppose $u$ is a weak solution to \eqref{eq:main}--\eqref{eq:structure} in $E_T$ in the sense of Definition~\ref{def-weak-local}. Assume that $Q_{8\rho}\subset E_T$ for some $\rho\in(0,1)$ and that  $\mu^-\le u\le \mu^+$ in $Q_{8\rho}$ with numbers $\mu^-$ and $\mu^+$ satisfying
$\mu^+-\mu^-\le1$ and $|\mu^\pm|\le2$. There exists $\nu\in(0,1)$,
depending only on the $\mathrm{data}$, with the following implications:
\begin{align*}
 |Q_{\rho}\cap\{u\le \mu^- +\tfrac14\}|\le\nu|Q_{\rho}|
 &\ \Longrightarrow\ u\ge \mu^- +\tfrac18
       \quad\text{ a.e. in }Q_{\frac12\rho},\\
 |Q_{\rho}\cap\{u\ge \mu^+-\tfrac14\}|\le\nu|Q_{\rho}|
 &\ \Longrightarrow\ u\le \mu^+ -\tfrac18
       \quad\text{ a.e. in }Q_{\frac12\rho}.
\end{align*}
\end{lemma}
This is \cite[Lemma 3.1]{BDLS}, with  $\xi=\frac14$ and 
$\omega=1$; it holds for all $p>1$ and $q>0$. Although according to the original definition $\theta=(\xi\omega)^{q+1-p}=4^{p-1-q}$ in \cite[Lemma 3.1]{BDLS}, it is harmless to take $\theta=1$ by adjusting relevant constants. The exceptional alternative in \cite[Lemma 3.1]{BDLS} is
excluded by the assumption $|\mu^\pm |\le2$, whereas the critical density $\nu$ is uniform in $\rho$.

\begin{lemma}[Expansion of positivity near extrema]\label{lem:near-extremum}
Let $p>2$, $q>0$, and let $u$ be a weak  solution \eqref{eq:main}--\eqref{eq:structure} in $E_T$ in the sense of Definition~\ref{def-weak-local}. Suppose that
$\mu^-\le u\le\mu^+$ holds in some $\mathcal{Q}\subset E_T$ and that $\mu^+-\mu^-\le\omega$. Assume, for one choice of sign, we have
\[
 \lambda\omega\le\pm\mu^\pm\le\Lambda\omega,
 \qquad
 |B_r\cap\{\pm(\mu^\pm-u(\cdot,s))\ge a\omega\}|
 \ge\vartheta|B_r|,
\]
where $0<a<\frac12\lambda$. There are $\eta\in(0,1)$,
depending only on the $\mathrm{data}$, $\lambda$, $\Lambda$, and $\vartheta$, and $b>1$, depending on the same numbers and $a$, such that
\[
 \pm(\mu^\pm-u)\ge\eta a\omega
 \quad\text{ a.e. in }B_{2r}\times
 (s+\tfrac12b\omega^{q+1-p}r^p,
           s+b\omega^{q+1-p}r^p),
\]
provided $B_{4r}\times
 (s,s+b\omega^{q+1-p}r^p)$ lies in $\mathcal{Q}$.
\end{lemma}
This is \cite[Lemma~3.3]{BDLS}. We will use it with fixed $a,\,\lambda,\,\Lambda$ and $\vartheta=\frac12$.

\begin{lemma}[Signed expansion of positivity]\label{lem:signed}
Let $q>p-1$, and let $u$ solve \eqref{eq:main}--\eqref{eq:structure} in $E_T$, in the sense of Definition~\ref{def-weak-local}.
Suppose that $\mu^-\le u\le \mu^+$, $\mu^+-\mu^-\le\omega$ on some $\mathcal{Q}\subset E_T$ and $$B_{2r}\times(t_o-2b\omega^{q+1-p}r^p,t_o)\subset\mathcal{Q}.$$ Assume that for some $b,\,h,\,\vartheta\in(0,1)$ we have  
\[
 |B_r\cap\{u(\cdot,t)-\mu^-\ge h\omega\}|
 \ge\vartheta|B_r| 
\]
for almost every $t\in(t_o-b\omega^{q+1-p}r^p,t_o)$.
There are $\epsilon,\,\xi\in(0,1)$, depending only on $b$, $h$, $\vartheta$, and the $\mathrm{data}$,
 such that, if $-\mu^-\le\epsilon\omega$, then
\begin{equation*}%\label{eq:signed-output}
 u\ge\xi\omega\quad\text{ a.e. in }
 B_{\frac12r}\times \big( t_o-\tfrac14b\omega^{q+1-p}r^p,t_o \big).
\end{equation*}
The reflected statement holds near the upper extremum.
\end{lemma}
This is a signed solutions version of \cite[Proposition~5.1]{BDGLS-cv} and also of \cite[Proposition~4.3]{Henriques-22}; see~\cite[Theorem 1.4]{Skrypnik}.
That theorem assumes $q>p-1$ but does not impose
$qp+N(p-1-q)>0$.

We also need the following consequence for the singular $p$-parabolic equation.
Its proof explains the role of persistent mass.
Note that no boundary values are prescribed.

\begin{lemma}[Critical expansion of positivity]\label{lem:singular-seed}
Let $p=\frac{2N}{N+1}$. Fix $m_o,K>0$ and $\tau_o\in(0,1)$, and assume that the vector field $\mathcal{C}$ satisfies \eqref{eq:structure}.
There exist $L>4$ and $\eta_o>0$, depending only on these numbers
and the structural constants of $\mathcal{C}$, with the following property. Let
$\tau_o<S\le1$, and let $0\le w\le K$ be a weak supersolution to
\[
 \partial_t w-\Div\mathcal C(x,t,w,Dw) = 0
 \quad\hbox{in }B_{8L}\times(0,S).
\]
Assume that $w$ has a continuous local $L^1$ time trace and
\[
 \int_{B_1}w(x,0)\,\dx\ge m_o.
\]
Then
\begin{equation}\label{eq:seed-positive}
 w\ge\eta_o\quad\hbox{ a.e. in }B_1\times(\tau_o,S).
\end{equation}
\end{lemma}
\begin{proof}
Applying Corollary~\ref{cor:linear-mass} with $S_o=1$ fixes a
radius $L$ and numbers $h,\vartheta\in(0,1)$, depending only on
$m_o,K$ and the structural $\mathrm{data}$, such that
\begin{equation}
    |B_L\cap\{w(\cdot,t)\ge h\}|\ge\vartheta|B_L|
    \quad\hbox{for all }0<t<S.
    \label{eq:exp-pos-pLaplace-aux}
\end{equation}
We use the expansion of positivity for nonnegative supersolutions of singular $p$-parabolic equations;
see \cite[Chapter~4, Proposition~5.1]{DGV} and \cite[Lemma~3.4, Remark~3.1]{LS}.
%\color{teal}
This tool is available as such for any $1<p<2$, and does not require $p>\frac{2N}{N+1}$.
It translates the fraction that a superlevel set of $w$ at a fixed time $s$ occupies in $B_L$ into a pointwise lower bound in a cylinder involving an enlarged ball at a later time.
More precisely, it shows that the measure information
\[
 |B_L\cap\{w(\cdot,t)\ge a\}|\ge\vartheta|B_L|
 \quad\hbox{for a fixed }0<t<S,
\]
with a level $a$ and some $\vartheta \in (0,1)$, implies that $w(\cdot,s) \geq \eta a$ in $B_{2L}$ for any $s \in (t+ (1-\varepsilon) d_o,t+d_o)$, where $d_o := \delta_o a^{2-p}L^p$, provided that $B_{8L} \times (t,t+d_o) \subset B_{8L} \times (0,S)$.
Here $\eta,\delta_o,\varepsilon>0$ depend on the structural $\mathrm{data}$ and $\vartheta$, but not on $a$.
In our case, note that \eqref{eq:exp-pos-pLaplace-aux} continues to hold for any smaller level $0<a\le h$.
Since $p<2$, and the radius $L$ and the measure fraction $\vartheta$ have already been fixed, we may choose $a = a(N,C_o,C_1,m_o,K,\tau_o) \in (0,h]$ so small that
\[
    (1-\varepsilon) d_o < \tau_o.
\]
Since \eqref{eq:exp-pos-pLaplace-aux} holds for any $t \in (0, S-d_o)$, we conclude that \eqref{eq:seed-positive} holds with $\eta_o=\eta a$ depending on the structural $\mathrm{data}$, $m_o$, $K$, and $\tau_o$.
\end{proof}

\section{\texorpdfstring{Oscillation reduction at $p=\frac{2N}{N+1}$}{Oscillation reduction at p=2N/(N+1)}}\label{sec:low}
We first treat the endpoint
\[
 p=\frac{2N}{N+1},\qquad 0<q<p-1.
\]
%Throughout this section the original field $\A$ is subject only to \eqref{eq:structure}. 
We apply  the
retention estimate in Corollary~\ref{cor:linear-mass} together with proper positivity tools to reduce the oscillation.

\begin{proposition}\label{prop:low}
There are constants $r_o,\,\eta\in(0,1)$, depending only on the $\mathrm{data}$, such
that if $u$ is a bounded weak solution to \eqref{eq:main}--\eqref{eq:structure} in $Q_1$
and if
\begin{equation}\label{eq:normalized-low}
 \osc_{Q_1}u\le1,\qquad \|u\|_{L^\infty(Q_1)}\le2,
\end{equation}
then
\[
 \osc_{Q_{r_o}}u\le1-\eta.
\]
\end{proposition}
\begin{proof}
Set $$\mu^+=\sup_{Q_1}u,\qquad \mu^-=\inf_{Q_1}u.$$
We may assume $\mu^+-\mu^->\frac12$, since if $\mu^+-\mu^-\le\frac12$, the conclusion is immediate.
Under this assumption, by reflection we may further stipulate that  $\mu^+\ge\frac14$, because $\mu^+<\frac14$ and $\mu^+-\mu^->\frac12$ imply that $\mu^-<-\frac14$, and consequently, we only need to replace $u$ by $-u$ and $\A$ by
$$\A^\#(x,t,s,\xi)=-\A(x,t,-s,-\xi)$$ in the following argument. The reflected field has the same structural bounds.

 Consider a radius $\rho>0$ to be selected below, depending only on the $\mathrm{data}$,  for which $Q_{8\rho}\subset Q_1$, and also consider {\bf two alternatives}.
In the {\bf first alternative}, suppose that the critical measure density is reached in $Q_\rho$:
\begin{equation}\label{eq:low-small}
 |Q_\rho\cap\{u\le\mu^-+\tfrac14\}|\le\nu|Q_\rho|,
\end{equation}
then Lemma~\ref{lem:DG},  that fixes $\nu\in(0,1)$ in terms of the $\mathrm{data}$, reduces the oscillation by $\frac18$ in
$Q_{\frac12\rho}$, that is
\begin{align*}
    \osc_{Q_{\frac12\rho}} u\le 1-\tfrac18.
\end{align*}
Here, we have also used \eqref{eq:normalized-low}$_1$ to get it.

In the {\bf second alternative}, suppose the measure density in \eqref{eq:low-small} has not been reached.  Then, it is not hard to see there exists a time $t_*\in(-\rho^p,-\tfrac12\nu\rho^p)$ such that
\begin{equation}\label{eq:seedtime-low}
 |B_\rho\cap\{u(\cdot,t_*)\le\mu^-+\tfrac14\}|
 \ge\tfrac12\nu|B_\rho|.
\end{equation}
Set  $k:=\mu^+-\frac1{16}\ge\frac3{16}$, and define
\begin{equation*}%\label{eq:deficit}
 z:=\max\{u,k\},\qquad v:=\beta(\mu^+)-\beta(z).
\end{equation*}
Here, $v$ represents a {\it truncated enthalpy deficit}, whose pointwise positivity will reduce the oscillation of $u$.
 Recalling ~Remark~\ref{rem:subharmonic}, the function $z$ is a subsolution to \eqref{eq:main}, namely
\begin{equation}\label{subsolz}
\partial_t\beta(z)-\Div\A(x,t,z,Dz)\le0
 \qquad \text{in} \ Q_1.
\end{equation}
Let us examine what does this mean for $v$. First of all, from \eqref{eq:normalized-low}, we have
$$\tfrac3{16}\le k\le z\le \mu^+\le2\quad \text{ in} \ Q_1. $$ Observe that, on the set $Q_1 \cap [k\le z \leq \mu^+]$, we have
\begin{equation*}%\label{eq:beta-bounded}
0< q(\tfrac{1}{2})^{1-q} =d_o\le\beta'(z)\le d_1 = q(\tfrac{16}{3})^{1-q} ,
\end{equation*}
and
\[ \partial_t v = - \partial_t \beta(z), \quad  Dv=-\beta'(z)Dz \ . \]
Therefore, the vector field
\begin{equation*}%\label{eq:deficit-field}
 \mathcal C(x,t,\xi):=
 -\A\left(x,t,z(x,t),-\frac{\xi}{\beta'(z(x,t))}\right),
\end{equation*} is measurable in $(x,t)$ and continuous in $\xi$, satisfying
\begin{align*}
 \mathcal C(x,t,\xi)\cdot\xi
 &\ge C_o\beta'(z)^{1-p}|\xi|^p,\\
 |\mathcal C(x,t,\xi)|
 &\le C_1\beta'(z)^{1-p}|\xi|^{p-1}.
\end{align*}
This is uniform $p$-structure, with
constants determined by the original data. 
These calculations have pointwise meaning over $Q_1$. Now,  gathering these informations together with \eqref{subsolz} yields that $v$ is a supersolution to a $p$-parabolic type equation:
\begin{equation*}%\label{eq:deficit-equation}
 \partial_t v-\Div\mathcal C(x,t,Dv)\ge0\quad\text{in }Q_1.
\end{equation*}
By the mean value theorem we have $0\le v\le \beta(\mu^+)-\beta(k)\le \frac{1}{16}d_1$, and $v$ inherits a continuous local
$L^1$-time trace from $u$.

Now, we study positivity of $v$.
On the set in \eqref{eq:seedtime-low}, we have
$u(\cdot, t_*)\le\mu^-+\frac14<\mu^+-\frac14<k$. Hence, on that set, we have $z(\cdot,t_*)=k=\mu^+-\frac{1}{16}$ by definition of $z$ and
\[
 v(\cdot,t_*)=\beta(\mu^+)-\beta(z(\cdot,t_*))=\beta(\mu^+)-\beta(\mu^+-\tfrac{1}{16})\ge \tfrac{1}{16}d_o.
\]
This calculation joint with the measure estimate \eqref{eq:seedtime-low}, in terms of the normalization $\widetilde v(y,\tau):= v(\rho y,t_*+\rho^p\tau)$, gives that
\[
 \int_{B_1}\widetilde v(y, 0)\,\d y \ge \tfrac1{32}d_o\nu|B_1|=:m_o.
\]
The new function $\widetilde v$ is a supersolution to the same equation with the normalized field
$\rho^{p-1}\mathcal C(\rho y,t_*+\rho^p\tau,\xi/\rho)$, in  $B_{1/\rho} \times (-\frac{1}{\rho^{p}} - \frac{t_*}{\rho^p}, - \frac{t_*}{\rho^p}) $, that has the same structural bounds as $\mathcal{C}$. Observe that the normalized time horizon
$S=-t_*/\rho^p$ belongs to $(\frac12\nu,1)$. We now apply Lemma~\ref{lem:singular-seed}, with
this $m_o$, for $K=\frac{1}{16}d_1$ and $\tau_o=\frac14\nu$, and therefore obtain $L$
and $\eta_o$ in terms of the $\mathrm{data}$ and get $\tilde{v} \ge \eta_o$, in $B_1\times (\tau_o,S)$. By choosing 
\begin{equation}\label{eq:rho-low}
 \rho=\frac1{16L},
\end{equation}
(even smaller if necessary), we get  
\[ v\ge\eta_o\quad\hbox{in }B_\rho\times(-\tfrac14\nu\rho^p,0).
\]
Since $\beta(\cdot)$ is an increasing function and by the mean value theorem, we have 
$\eta_o \le v\le d_1(\mu^+-u)$ in the cylinder  $B_\rho\times(-\tfrac14\nu\rho^p,0)$  and then 
\[
 u\le \mu^+-\eta,\qquad
 \eta:=\min\{1/16,\eta_o/d_1\},
\]
in the same cylinder. Combining the two alternatives proves the
proposition. To conclude the proof, take for instance, $r_o=4^{-1/p}\sqrt{\nu}\rho$ whereas $\rho$ has been fixed in \eqref{eq:rho-low}.
\end{proof}

\section{\texorpdfstring{Oscillation reduction at $q=\frac{N(p-1)}{N-p}$}{Oscillation reduction at q=N(p-1)/(N-p)}}\label{sec:high}
In this section we take
\[
 2<p<N,\qquad q=q_c=\frac{N(p-1)}{N-p}>p-1.
\]
In particular $q>1$.  
Corollary~\ref{lem:direct-mass}  will be applied  with the effective exponent $Q=q$.

\begin{proposition}\label{prop:high}
 Let $u$ be a bounded weak solution to \eqref{eq:main}--\eqref{eq:structure} in $Q_{1}$. There exist $\eta,\,r_o\in(0,1)$, depending only on the $\mathrm{data}$,
such that if \begin{equation}\label{eq:normalized-high}
\osc_{Q_1}u\le1,\qquad \|u\|_{L^\infty(Q_1)}\le1+\eta
\end{equation}
then $$\osc_{Q_{r_o}}u\le1-\eta.$$
\end{proposition}

%%%%%%%%%%%%%%%
\begin{proof}
Set
\[
 \mu^+=\sup_{Q_{1}}u,\qquad\mu^-=\inf_{Q_{1}}u.
\]
It suffices to consider $\mu^+-\mu^->\frac12$,  otherwise the conclusion is immediate. We first work with the provisional restriction $\eta\le\frac14$,  being its final value chosen at the end. We also have 
$\max\{\mu^+,\,-\mu^-\}\le2$. We will work with an alternative measure argument like the one presented in Lemma~\ref{lem:DG}: therefore, fix $\nu$ in terms of the $\mathrm{data}$, and independent of the radius $\rho\in (0,1)$ considered in $Q_\rho$ (which  will be chosen after the logarithmic radius $L$).

\smallskip\noindent
\textbf{When an extremum is close to zero.}
In this step, we deal with {\bf two cases}: either
\[
-\mu^-\le\epsilon_*\quad\text{or} \quad \mu^+\le\epsilon_*,
\]
where 
$\epsilon_*\in(0,\frac{1}{16})$ will be fixed below.
Let us consider the {\bf case} $-\mu^-\le\epsilon_*$; the other case is similar. Consider {\bf two alternatives} related to the measure density in $Q_\rho$. In the {\bf first alternative}  we consider that the measure density in $Q_\rho$ reaches the critical level $\nu$, i.e.
\[
 |Q_{\rho}\cap\{u\ge \mu^+-\tfrac14\}|\le\nu|Q_{\rho}|,
\]
then Lemma~\ref{lem:DG} lowers the supremum by $\frac18$ in
$Q_{\frac12\rho}$; as a result, recalling \eqref{eq:normalized-high}$_1$, we have
\begin{align*}
    \osc_{Q_{\frac12\rho}} u \le 1-\tfrac18.
\end{align*} 
In the {\bf second alternative}, we assume the measure density is above the critical level. Then (it is not hard to see that) there exists a time slice $t_*\in(-\rho^p,-\frac12\nu\rho^p)$, such that 
\begin{equation}\label{eq:seed-high}
 |B_\rho\cap\{u(\cdot,t_*)\ge \mu^+-\tfrac14\}|\ge\tfrac12\nu|B_\rho|.
\end{equation}
 Our goal is to transform this measure information, valid at time level $t_\star$, into a pointwise information on $u$ over a cylinder leading therefore to the reduction of the oscillation. This will be accomplished in two steps: first we use Corollary~\ref{lem:direct-mass} and afterwards Lemma~\ref{lem:signed}.

\noindent Consider the function $v=u + 2 \epsilon_*$. In $Q_1$ we have 
\[ v \ge \mu^-  +2\epsilon_*\ge \epsilon_*,\] while on the level set displayed in \eqref{eq:seed-high}, and since $\mu^+-\mu^->\frac12$, we get
\[ v(\cdot, t_*):=u(\cdot, t_*)+2\epsilon_*\ge  \mu^+-\tfrac14+ 2\epsilon_* \ge \mu^+-\mu^--\tfrac14+ \epsilon_* \ge\tfrac14 ,
\]
hence  $|B_\rho\cap\{v(\cdot,t_*)\ge \tfrac14\}|\ge \tfrac12\nu|B_\rho|$. The new coordinates
$y=\frac{x}{\rho}$ and $\tau= \frac{t-t_*}{\rho^p}$ transform the cylinder $Q_1$ into the new cylinder $B_{1/\rho} \times (-\frac{1}{\rho^{p}} - \frac{t_*}{\rho^p}, - \frac{t_*}{\rho^p}) $ and then, the new functions 
\[  \widetilde u(y,\tau):= u(x,t) \quad \mbox{and} \quad \widetilde v(y,\tau):= v(x,t) = \widetilde u(y,\tau)+ 2 \epsilon_* \] which satisfy the same equation with the same structure as $u$ and $v$, verify 
\[
\widetilde v = \widetilde u+2\varepsilon_*\ge \varepsilon_*\quad\text{in } B_{1/\rho} \times \left(-\frac{1}{\rho^{p}} - \frac{t_*}{\rho^p}, - \frac{t_*}{\rho^p}\right)
\supset B_{1/\rho}\times \left(0, - \frac{t_*}{\rho^p}\right)\]
and 
\[
|B_1\cap\{\widetilde v(\cdot,0)\ge  \tfrac14\}|\ge\tfrac12\nu|B_1|.
\]
Define $ \mathcal H_{\epsilon_*}(\widetilde v):=\beta(\widetilde v-2{\epsilon_*})-\beta(-2{\epsilon_*})$ and observe that
\begin{equation*}%\label{eq:m-uniform}
 \int_{B_1}\mathcal H_{\epsilon_*}(\widetilde v(y,0))\,\d y
 \ge 2^{1-q}4^{-q}\tfrac12\nu|B_1|=:m_o,
\end{equation*}
recalling \eqref{eq:shifted-power-bounds} and the above initial measure estimate. We can then apply Corollary~\ref{lem:direct-mass} to $\widetilde v$ with $S_o=1$, $K=2$ and this
$m_o$, and fix $L,h,\vartheta$, independently of $\epsilon_*$, such that for all $0<\tau<S= -\frac{t_*}{\rho^p}$,
\[
|B_L\cap\{\widetilde u(\cdot,\tau)+2\varepsilon_*\ge h\}|\ge\vartheta|B_L|.
\]
Reverting to $u(x,t)$ and recalling that $t_*\in(-\rho^p,-\frac12\nu\rho^p)$, it gives that
\begin{equation*}%\label{eq:measure-high}
 |B_{L\rho}\cap\{u(\cdot,t)+2\epsilon_*\ge h\}|
 \ge\vartheta|B_{L\rho}|
 \quad\text{for a.e. }t\in(-\tfrac12\nu\rho^p,0).
\end{equation*}
With this measure estimate at hand, we plan to apply Lemma~\ref{lem:signed} with the lower bound $-\epsilon_*$,
not necessarily the actual infimum $\mu^-$, and the upper bound $\mu^+$.  By recalling  \eqref{eq:normalized-high}$_2$,  $\varepsilon_*\le \frac1{16}$ and $\eta\le \frac14$, we have $\mu^++\epsilon_*\le 1+\eta+\epsilon_*\le \frac54+\frac{1}{16}<2$   and choosing 
\begin{equation*}%\label{eq:positivity-parameters}
 r=L\rho =\tfrac1{16},\quad t_o=0, \quad \omega=2,\quad
 b=\frac{\nu}{2^{q+3-p}L^p},\quad \epsilon_*\leq \min\{\tfrac1{16}, \tfrac{1}{2}h\}
\end{equation*}
most of the assumptions appearing in Lemma~\ref{lem:signed} are verified. Let  $\epsilon,\,\xi>0$ denote the constants supplied by the lemma and if necessary take $\epsilon_*$ even small so that $\epsilon_*\leq 2 \epsilon$. Then we can conclude 
\begin{equation*}%\label{eq:positive-high}
 u\ge2\xi\quad\text{in }
 B_{\frac12 L\rho}\times(-\tfrac1{8}\nu\rho^p,0).
\end{equation*}
hence
\[
\osc_{Q_{\frac12L\rho,\frac{1}{8}\nu\rho^p}} u \le \mu^+ -2\xi\le 1+\eta-2\xi \leq  1-\xi , \qquad \eta \leq \min\{ \tfrac{1}{4}, \xi\} .
\]
Combining the \textbf{two alternatives}, we arrive at
\begin{align}\label{eq:osc-1}
    \osc_{Q_{\frac12\rho,\frac{\nu}{8}\rho^p} } u\le 1-\xi.
\end{align}
If the other case $\mu^+\le\epsilon_*$ holds, we apply the same argument to $-u$, with the vector  field
$$\A^\#(x,t,s,\zeta):=-\A(x,t,-s,-\zeta)$$ which satisfies the same structural bounds. This completes the analysis when one extremum is close to zero.

\smallskip\noindent
{\bf When both extrema are separated from zero.}
It remains to treat
\begin{equation*}%\label{eq:both-away}
 \mu^+>\epsilon_*\qquad\text{and}\qquad -\mu^->\epsilon_*, 
\end{equation*}
  alongside an alternative line of reasoning.  Observe that, due the $L^{q+1}$-continuity, one also has $\mu^- \le u(\cdot,s)\le \mu^+$, for $-1<s<0$. Fix $0<r\leq \frac{1}{4}$ and take $s=-cr^p$, for $c$ to be determined (if necessary take $r$ even smaller to that $-1<s<0$). At least one of the two measure estimates holds true, either 
\[
 |\{\mu^+-u(\cdot,s)\ge \tfrac{1}{4}\epsilon_*\}\cap B_{ r}|\ge\tfrac12|B_{ r}|\]
 or
 \[
 |\{u(\cdot,s)-\mu^-\ge \tfrac{1}{4}\epsilon_*\}\cap B_{ r}|\ge\tfrac12|B_{r}|;
\]
recall the fact that $ \mu^+-\mu^-> \frac12>\frac{1}{2}\epsilon_*$. By applying 
 Lemma~\ref{lem:near-extremum}, for the choices $Q=Q_1$, $a=\frac14\epsilon_*$,
$\lambda=\epsilon_*$, $\Lambda=1$, $\omega=1$ and
$\vartheta=\frac12$, one gets $b>1$ and $0<\widetilde{\eta}<1$, only depending on $\epsilon_*$, and either
\[
 u\le \mu^+-\widetilde{\eta}a\quad\text{or}\quad u\ge\mu^- +\widetilde{\eta} a
 \qquad\text{in }B_{2r}\times(s-\tfrac{1}{2}b r^p, s+b r^p).
\]
We now choose $c=b$, so that the time interval reaches zero, and the previous estimates lead to the reduction of the oscillation 
\begin{align}\label{eq:osc-2}
    \osc_{Q_{2r, \frac{b}2 r^p}}u \le 1-\widetilde{\eta} a
\end{align}
Taking a common smaller cylinder in \eqref{eq:osc-1} and \eqref{eq:osc-2} and defining
$\eta:=\min\{\frac14, \xi,\widetilde{\eta} a\}$ prove the proposition.
The choices were made in the order
$\nu,m_o$, $L,h,\vartheta$, $\rho$, $\epsilon_*,\xi$, $\widetilde{\eta}$;
no smallness parameter depends on $\eta$ before it is fixed.
\end{proof}

%%%%%%%%%%%%%%%
\begin{remark}\upshape
The reader may have noticed that the second condition in \eqref{eq:normalized-high} is stronger than that of \eqref{eq:normalized-low}. 
This is because the two proofs reduce the oscillation in different ways. In Proposition~\ref{prop:low}, positivity of the truncated enthalpy deficit gives a separation from the actual supremum, namely $u\le \mu^+-c$, which directly reduces the oscillation. In the near-zero alternative of Proposition~\ref{prop:high}, the argument instead gives $u\ge2\xi $. The bound $\mu^+\le1+\eta$, with $\eta\le\xi $, then yields
\[
 \operatorname{osc}u\le   \mu^+-2\xi\le 1+\eta-2\xi\le 1-\xi.
\]
Thus the tighter normalization converts separation from zero into a reduction of oscillation.

The difference between the two conditions is immaterial as Proposition~\ref{prop:high} is also true under \eqref{eq:normalized-low}, after a futher step. 
Indeed, the remaining normalization range is covered by the standard $p$-parabolic theory. Indeed, if $\mu^+-\mu^-\le1$ and $\max\{\mu^+,-\mu^-\}\le2$, but $\max\{\mu^+,-\mu^-\}>1+\eta$, then either $\mu^->\eta$ or $\mu^+<-\eta$. After reflection if necessary, the solution satisfies $\eta<u\le2$, and the derivative of the enthalpy is bounded above and below by positive constants depending only on the $\mathrm{data}$. Hence, Proposition~\ref{prop:high} isolates the case requiring the critical argument; its stronger normalization does not impose an additional restriction on the final regularity theorem.
\end{remark}
%%%%%%%%%%%%%%%%%%%%%%%%%%%%
\section{Intrinsic iteration and proof of the regularity theorem}\label{sec:iteration}

In this section, we conclude the proof of Theorem \ref{thm:main} by iterating the reduction of oscillation along Sections \ref{sec:low}--\ref{sec:high} in a suitable sequence of nested cylinders.
Since the two critical cases present the same features, we treat them together.

Let $u$ be a bounded local weak solution to \eqref{eq:main}--\eqref{eq:structure}.  Fix $(x_o,t_o) \in E_T$ and assume that $Q_R^\omega(x_o,t_o) \Subset E_T$ for some $\omega,R>0$. 
Denoting the minima of the respective constants in Propositions~\ref{prop:low} and \ref{prop:high} by $\eta, \, r_o$, set
$$
    \sigma=1-\eta
    \quad\text{and}\quad
    \lambda = \min\left\{1,\sigma^\frac{p-q-1}{p}\right\} r_o.
$$
Rescaling $u$ according to \eqref{eq:normalization}, applying Propositions~\ref{prop:low} and \ref{prop:high}, and reverting to $u$ implies that
\begin{equation}\label{eq:intrinsic-step}
 \left.
 \begin{gathered}
 \osc_{Q_R^\omega{(x_o,t_o)}}u\le\omega,\\
 \max\Big\{\sup_{Q_R^\omega(x_o,t_o)}u,-\inf_{Q_R^\omega(x_o,t_o)}u\Big\}
 \le(1+\eta)\omega
 \end{gathered}\right\}
 \quad\Longrightarrow\quad
 \osc_{Q_{\lambda R}^{\sigma\omega} (x_o,t_o)}u\le\sigma\omega.
\end{equation}

In the conclusion of \eqref{eq:intrinsic-step}, the choice of $\lambda$ takes into account that reducing the amplitude lengthens the intrinsic time factor in the slow diffusion case $q+1-p<0$.
Assuming that $u$ satisfies the conditions on the left side of \eqref{eq:intrinsic-step}, we perform the iteration.
To this end, for $j\in\N_0$ define
\begin{equation*}%\label{eq:sequences}
    R_j=\lambda^j R, \quad
    \omega_j=\sigma^j \omega,\quad
    %T_j=\omega_j^{q+1-p}R_j^p=\tau^j,\quad
    Q_j=Q_{R_j}^{\omega_j}(x_o,t_o).
\end{equation*}
In what follows, all cylinders are understood to be centered at \((x_o,t_o)\). For the sake of simplicity, we omit this indication from the notation. Writing \eqref{eq:intrinsic-step} with $\omega$ and $R$ replaced by $\omega_j$ and $R_j$, we have
\begin{equation}\label{eq:intrinsic-step-j}
 \left.
 \begin{gathered}
 \osc_{Q_j}u\le\omega_j,\\
 \max\Big\{\sup_{Q_j}u,-\inf_{Q_j}u\Big\}
 \le(1+\eta)\omega_j
 \end{gathered}\right\}
 \quad\Longrightarrow\quad
 \osc_{Q_{j+1}}u\le \omega_{j+1}.
\end{equation}
Now, we consider two cases.
First, assume that the solution is near zero in the sense that the second hypothesis in \eqref{eq:intrinsic-step-j} always holds.
Then, induction gives that
$$
    \osc_{Q_j}u\le\omega_j\quad\text{for all }j\in\N_0.
$$
Setting
$$
    \theta = \min \left\{ 1, \sigma^\frac{q+1-p}{p} \right\} \lambda
    \quad \text{and} \quad
    \alpha_o=\frac{\log\sigma}{\log\theta}>0,
$$
we have that $Q_{\theta^j R}^{\omega} \subset Q_j$.
For an arbitrary $r \in (0,R)$, choose $j \in \N_0$ such that $\theta^{j+1}R < r \leq \theta^j R$.
Using the penultimate display, we conclude that
\begin{equation}
    \osc_{Q_r^\omega} u
    \leq
    \osc_{Q_{\theta^j R}^{\omega}} u
    \leq
    \osc_{Q_j} u
    \leq
    \omega_j
    =
    \theta^{-\alpha_o} \theta^{(j+1)\alpha_o} \omega
    \leq
    \boldsymbol{\gamma} \omega \left( \frac{r}{R} \right)^{\alpha_o},
    \label{eq:near-modulus}
\end{equation}
where the constant $\boldsymbol{\gamma}>0$ depends only on the $\mathrm{data}$.

Next, we consider the case that the solution is bounded away from zero, so that that the second hypothesis in \eqref{eq:intrinsic-step-j} becomes false after a finite number of steps.
Let $j \in \N$ denote the first index for which the second hypothesis in \eqref{eq:intrinsic-step-j} fails.
Reflecting $u$  if necessary, we may assume without loss of generality that
$$
    \sup_{Q_j}u>(1+\eta)\omega_j.
$$
Since $$\osc_{Q_j}u\le\omega_j$$ and the second hypothesis in \eqref{eq:intrinsic-step-j} held at $j-1$, we obtain that
\begin{equation}\label{eq:exit-bounds}
 \eta\omega_j\le u\le
 \frac{1+\eta}{\sigma}\omega_j\quad\text{in }Q_j.
\end{equation}

Next, rescaling as in the respective Sections 4.5 in \cite{BDLS,LS}, we show that $u$ is a nonnegative weak solution to a $p$-parabolic type equation in $Q_j$; a similar reasoning was also considered in Section 3.2 in \cite{Henriques}, but for a different geometric approach evolving an exponential shift.
Indeed, we consider
$$
    w(x,t) = \omega_j^{-q} u^q \left(x, \omega_j^{q+1-p} t +t_o \right), %{\color{blue} \quad (x,t) \in Q_{R_j}}
$$
Note that $w \in L^p(-R_j^p,0;W^{1,p}(B_{R_j}))$, since $u^{q-1}$ is bounded in $Q_j$ for any $q \in (0,\infty)$ by \eqref{eq:exit-bounds}.
Define
$$
    \widetilde{w} = \min\left\{ \max\left\{ \frac{\eta^q}{2}, w \right\}, 2 \left( \frac{1+\eta}{\sigma} \right)^q \right\},
$$
and
$$
    \widetilde{\A}(x,t,w,\xi)
    =
    \omega_j^{1-p} \A \left(x,\omega_j^{q+1-p} t, \omega_j \widetilde{w}^\frac{1}{q}, \tfrac{1}{q} \omega_j \widetilde{w}^\frac{1-q}{q} \xi \right).
$$
Then, we have that
$$
    \left\{
    \begin{array}{l}
       \widetilde{\A}(x,t,w,\xi) \cdot \xi \geq \widetilde{C}_o |\xi|^p \\[5pt]
       |\widetilde{\A}(x,t,w,\xi)| \leq \widetilde{C}_1 |\xi|^{p-1}
    \end{array}
    \right.
$$
with constants $\widetilde{C}_o$, $\widetilde{C}_1$ depending only on the $\mathrm{data}$.
Moreover, $w$ is a weak solution to
$$
    w_t - \Div\widetilde{\A}(x,t,w,Dw) = 0
    \quad \text{in } Q_{R_j}.
$$
Now, note that the oscillation of $w$ in $Q_{R_j}$ depends only on the $\mathrm{data}$.
Namely, we have that
$$
    \osc_{Q_{R_j}} w \leq \left( \frac{1+\eta}{\sigma} \right)^q - \eta^q = \widehat{\omega}
$$
Thus, defining $\bar\lambda := \min \{1, \widehat{\omega}^\frac{p-2}{p} \}$, we obtain the $p$-intrinsic relation
$$
    \osc_{B_{\bar\lambda R_j} \times ( -\widehat{\omega}^{2-p}(\bar\lambda R_j)^p,0 )} w
    \leq
    \osc_{Q_{R_j}} w
    \leq \widehat{\omega}.
$$
This allows us to apply the oscillation decay estimate for the $p$-parabolic theory.
The formulations in \cite[Proposition 4.1]{BDLS} and \cite[Proposition 4.1]{LS} are adapted for our purposes; see also the classical references \cite{ChenDiBenedetto,DB-86,DiBenedetto}.
This gives us $\alpha_1\in(0,1)$ and $\boldsymbol{\gamma}>0$ such that
$$
    \osc_{B_{r} \times \left( -\widehat{\omega}^{2-p} r^p,0 \right)} w
    \leq
    \boldsymbol{\gamma} \widehat{\omega} \left( \frac{r}{R_j} \right)^{\alpha_1}
    \quad \text{for any } r \in (0,R_j].
$$
Reverting to $u$, we conclude that
\begin{equation}
    \osc_{B_r \times ( -\widehat{\omega}^{2-p} \omega_j^{q+1-p} r^p,0 )} u
    \leq
    \boldsymbol{\gamma} \omega_j \osc_{B_{r} \times \left( -\widehat{\omega}^{2-p} r^p,0 \right)} w
    \leq
    \boldsymbol{\gamma} \omega_j \left( \frac{r}{R_j} \right)^{\alpha_1}
    \label{eq:exit-Holder-away-from-zero}
\end{equation}
for any $r \in (0,R_j]$.
At this stage, it remains to derive an oscillation decay estimate that is independent of the precise stopping index $j$.
Let us consider the slow and the fast diffusion separately.

In the slow diffusion case,  we notice that $\omega^{q+1-p} \leq \omega_j^{q+1-p}$ for any $j \in \N$, such that  the oscillation in \eqref{eq:exit-Holder-away-from-zero} can be estimated from below by the oscillation on $Q_{\widehat{\lambda} r}^{\omega}$ where $$\widehat{\lambda} := \min\left\{1, \widehat{\omega}^\frac{2-p}{p}\right\}.$$
Furthermore, we set $$\alpha := \min\{\alpha_o,\alpha_1\}$$ and estimate the right-hand side of \eqref{eq:exit-Holder-away-from-zero} by  $R_j \ge \theta^j R$, $\theta^{\alpha}> \theta^{\alpha_o}$, and  $\sigma=\theta^{\alpha_o}$ (see the definition of $\alpha_o$). As a result, 
$$
    \omega_j \left( \frac{r}{R_j} \right)^{\alpha_1}
    \leq
    \omega_j \left( \frac{r}{R_j} \right)^{\alpha}
    \leq
    \left( \frac{\sigma}{\theta^{\alpha_o}} \right)^j \omega \left( \frac{r}{R} \right)^\alpha
    =
    \omega \left( \frac{r}{R} \right)^\alpha.
$$
We combine the result with the fact that $$\osc_{Q_i} u \leq \omega_i \quad\text{for any } i \in \{0,\ldots,j\}$$ which gives an oscillation decay estimate in terms of $(r/R)^{\alpha_o}$ for $r \approx \theta^i R$ by a similar argument as in \eqref{eq:near-modulus}.
Therefore, we arrive at
$$
    \osc_{Q_{\widehat{\lambda} r}^{\omega}} u
    \leq
    \boldsymbol{\gamma} \omega \left( \frac{r}{R} \right)^\alpha
    \quad \text{for any } r \in (0,R).
$$
Here, $\widehat{\lambda}$, $\boldsymbol{\gamma}$, and $\alpha$ depend only on the $\mathrm{data}$.

In the fast diffusion case, we proceed as in \cite[Section 4.6]{LS}.
More precisely, for $i \in \N_0$ we define
$$
    \widetilde{R}_i := \min \left\{ \lambda, \sigma^\frac{1}{\alpha_1} \right\}^i R,
$$
and $\widehat{\lambda}$ as above.
Thus, for $i \in \{0,\ldots,j\}$ we have that $Q_{\widehat{\lambda} \widetilde{R}_i}^{\omega_i} \subset Q_i$.
Further noting that $\omega_i^{q+1-p} \leq \omega_j^{q+1-p}$ for $i > j$, we obtain the set inclusion $$Q_{\lambda \widetilde{R}_i}^{\omega_i} \subset B_r \times \big( -\widehat{\omega}^{2-p} \omega_j^{q+1-p} r^p,0 \big).$$
Using that $\widetilde{R}_i \leq \sigma^\frac{i-j}{\alpha_1} R_j$ to estimate the right-hand side of \eqref{eq:exit-Holder-away-from-zero}, and combining the result with the oscillation decay estimate for $i \in \{0,\ldots,j\}$, we conclude that
$$
    \osc_{Q_{\widehat{\lambda}\widetilde{R}_i}^{\omega_i}} u
    \leq
    \omega_i
    \quad \text{for any } i \in \N_0.
$$
At this stage, we observe that for any radius $r \in (0,R)$ there exists an $i \in \N_0$ such that $$\omega_{i+1}^{q+1-p} \widetilde{R}_i^p \leq \omega^{q+1-p} r^p < \omega_i^{q+1-p} \widetilde{R}_i^p.$$
Therefore, using a similar argument as in \eqref{eq:near-modulus} yields
$$
    \osc_{Q_{\widehat{\lambda} r}^{\omega}} u
    \leq
    \boldsymbol{\gamma} \omega \left( \frac{r}{R} \right)^\alpha
    \quad \text{for any } r \in (0,R)
$$
with $\widehat{\lambda}$, $\boldsymbol{\gamma}$, and $\alpha$ depending only on the $\mathrm{data}$.
\color{black}

At this point, we conclude the proof of Theorem \ref{thm:main}.
Fix a set $\mathcal{K} \Subset E_T$, and consider $z_1 = (x_1,t_1),\, z_2 = (x_2,t_2) \in \mathcal{K}$.
Without loss of generality, assume that $t_2>t_1$, set $R := \frac{1}{2} \dist_{\mathrm{par}}(\mathcal{K},\Gamma)$, and consider the cylinder
$$
    Q_R^{2M}(z_2) \Subset E_T.
$$
Further, by definition of $M$, the intrinsic relation $$\osc_{Q_R^{2M}(z_2)} u \leq 2M$$ is satisfied.
On the one hand, if $z_1 \in Q_{\widehat{\lambda} R}^{2M}(x_2,t_2)$, we may apply the oscillation decay estimate above with $r := \widehat{\lambda}^{-1}\dist_{\mathrm{par}}(z_1,z_2)$ to obtain \eqref{eq:holder}.
On the other hand, if $z_1 \not\in Q_{\widehat{\lambda} R}^{2M}(x_2,t_2)$, the estimate $|u(z_1)-u(z_2)|\le2M$ implies \eqref{eq:holder}.

%\clearpage

\section{Self-similar constructions and the weak formulation}\label{sec:radial}
We now prove Theorem~\ref{thm:counter} by constructing radial,
backward self-similar solutions. The profiles will be chosen so
that the solutions approach a constant spatial trace as
$t\uparrow0$, while retaining essential oscillation one in every
backward cylinder centered at $(0,0)$. 

For $t<0$, we seek solutions to \eqref{eq:scalar} of the form
\begin{equation}\label{eq:similarity}
 s=-t,\qquad r=|x|,\qquad \rho=rs^{-\frac1p},\qquad
 u(x,t)=F(\rho),\qquad a(x,t)=\mathsf{a}(\rho).
\end{equation}
Under this ansatz, a formal calculation reduces the original
parabolic equation to an ordinary differential equation for
the profile. More precisely, suppose that $F$ is nonnegative
and monotone, and put $g=|F'|$. On a region where $F>0$ and
the profile is sufficiently smooth, we have
\[
 \partial_t u^q
 =\frac{q}{ps}\rho F^{q-1}F',
 \qquad
 \Div(a|Du|^{p-2}Du)
 =\frac1s\rho^{1-N}
   \big(\rho^{N-1}\mathsf{a}|F'|^{p-2}F'\big)'.
\]
Consequently, writing $F'=\sigma g$, where
$\sigma\in\{-1,1\}$ is fixed by the direction of monotonicity,
and canceling the common sign, we obtain
\begin{equation}\label{eq:profile-ode}
 \big(\rho^{N-1}\mathsf{a}(\rho)g(\rho)^{p-1}\big)'
 =\frac qp\rho^NF(\rho)^{q-1}g(\rho).
\end{equation}
The same profile equation therefore governs both increasing
and decreasing profiles.

This calculation provides the equation used to construct the
examples. Its formal validity away from the spatial origin
does not, by itself, establish the weak formulation on the
whole cylinder. For profiles with a flat part, we must also
check that the radial flux produces no additional
distribution at the interface. Once the equation has been
verified distributionally for $r>0$ and $t<0$, it remains to
justify passage across the spatial origin and to join the
solution to its constant extension for $t\ge0$.
The following lemma gives sufficient conditions for these
steps and for membership in the required energy class.

\begin{lemma}[Admissibility of the radial examples]\label{lem:radial-weak}
Suppose $N>p$, and $F(\rho)$ lies in $[0,1]$,  being continuous on $[0,\infty)$
and locally absolutely continuous on $(0,\infty)$. Let $\mathsf{a}(\rho)$ be bounded above and below
by positive constants on $[0,\infty)$. Assume the following:
\begin{enumerate}
 \item Equation \eqref{eq:profile-ode} is satisfied
 distributionally for $r>0$, $t<0$;
 \item $\rho|F'(\rho)|\le C$ almost everywhere;
 \item $F(\rho)\to c_\infty\in\{0,1\}$ as $\rho\to\infty$.
\end{enumerate}
Extend $u$ in \eqref{eq:similarity} by $u=c_\infty$ for $t\ge0$,
and extend $a(x,t)$ by any bounded positive constant there. Then $u$ belongs
to the class in Theorem~\ref{thm:counter} and solves \eqref{eq:scalar}
in the sense of Definition~\ref{def-weak-local}.
If $F$ takes values arbitrarily close to both $0$ and $1$ on
nonempty intervals in $\R_+$, then \eqref{eq:essential-osc} holds.
\end{lemma}
\begin{proof}
Recalling the definition of $u$ from \eqref{eq:similarity} for $t<0$ we set $u=c_{\infty}$ for $t\ge0$. The value assigned to $a(0)$ is immaterial; denote the flux by
\[
 \mathbf J:=a(x,t)|Du|^{p-2}Du.
\]

\medskip\noindent
\textit{Spatial energy membership.}
Fix $t<0$. Local absolute continuity of $F$ implies that
$u(\cdot,t)\in W^{1,1}_{\loc}(\R^N\setminus\{0\})$, with weak gradient
\begin{equation}\label{eq:weak-deriv}
     Du(x,t)=\frac{1}{(-t)^{\frac1p}}
 F'\!\left(\frac{|x|}{(-t)^{\frac1p}}\right)\frac{x}{|x|}
 \qquad\text{for a.e. }x\ne0.
\end{equation}
The bound $\rho|F'(\rho)|\le C$ then yields
\[
 |Du(x,t)|\le\frac{C}{|x|}.
\]
Consequently, $u(\cdot,t)\in
W^{1,p}_{\loc}(\R^N\setminus\{0\})$ as we assume that $p<N$. 
 
Moreover, for $t>0$, the spatial gradient vanishes. Hence, for every bounded
time interval $I$ and every $R>0$,
\begin{equation}\label{eq:gradient-integrable}
 \iint_{B_R\times I}|Du|^p\,\mathrm dx \mathrm dt
 \le \boldsymbol{\gamma}|I|\int_0^R r^{N-1-p}\,\mathrm dr
 =\frac{\boldsymbol{\gamma}}{N-p}|I|R^{N-p}<\infty.
\end{equation}

Next, we verify that \eqref{eq:weak-deriv} is also the distributional gradient across
the origin. Choose $\chi_\varepsilon\in C^\infty(\mathbb R^N)$
such that
\[
 0\le\chi_\varepsilon\le1,\qquad
 \chi_\varepsilon=0\ \text{in }B_\varepsilon,\qquad
 \chi_\varepsilon=1\ \text{outside }B_{2\varepsilon},
 \qquad |D\chi_\varepsilon|\le \boldsymbol{\gamma}/\varepsilon.
\]
For $\zeta\in C_c^\infty(B_R)$, integration by parts away from
the origin gives
\[
 \int_{B_R}u\chi_\varepsilon\partial_i\zeta\,\mathrm dx
 =-\int_{B_R}\partial_i u\,\chi_\varepsilon\zeta\,\mathrm dx
  -\int_{B_R}u\zeta\,\partial_i\chi_\varepsilon\,\mathrm dx.
\]
Since $0\le u\le1$ (because $0 \le F\le 1$), and $|D\chi_{\eps}|= 0$ outside of $B_{2\eps}\backslash B_\eps$, the last term is bounded in absolute value by
$\boldsymbol{\gamma}\|\zeta\|_\infty\varepsilon^{N-1}$, which tends to zero because
$N>p>1$. The other terms converge by dominated convergence,
using $|Du|\le \boldsymbol{\gamma}/|x|$, $\chi_\eps \le 1$. Thus the gradient \eqref{eq:weak-deriv} is the distributional gradient on $B_R$. Together with
\eqref{eq:gradient-integrable} and boundedness of $u$
we have
\begin{equation*}
\begin{aligned}
    ||u||_{L^p(I;W^{1,p}(B_R))} &= \int_I \int_{B_R} |u(x,t)|^p \, dx dt + \int_I \int_{B_R} |Du(x,t)|^p \, dx dt  \\
    &\le \boldsymbol{\gamma} |I|R^N + \frac{\boldsymbol{\gamma}}{N-p}|I|R^{N-p}<\infty
    \end{aligned}
\end{equation*}
for every bounded time interval $I$ and every $R>0$. Therefore, this proves
\[
 u\in L^p_{\mathrm{loc}}
 \bigl(\mathbb R;W^{1,p}_{\mathrm{loc}}(\mathbb R^N)\bigr)
\]
with the weak gradient \eqref{eq:weak-deriv}.
Moreover, boundedness of $a$ yields
\[
 |\mathbf J|^{\frac{p}{p-1}}\le \boldsymbol{\gamma}|Du|^p,
 \qquad
 \mathbf J\in L^{\frac{p}{p-1}}_{\mathrm{loc}}(\R^{N+1}).
\]

\medskip\noindent
\textit{Removal of the spatial axis.}
By assumption (i), the equation holds distributionally for $x\ne0$
and $t<0$. We aim to show that it continues to hold in $\R^{N}\times (-\infty,0)$ distributionally. First let
$\varphi\in C_c^\infty(\mathbb R^N\times(-\infty,0))$;
test with $\chi_\varepsilon\varphi$ to obtain
\[
 \iint_{\R^{N+1}}
 \bigl[-u^q\chi_\varepsilon\partial_t\varphi
       +\chi_\varepsilon\mathbf J\cdot D\varphi
       +\varphi\mathbf J\cdot D\chi_\varepsilon\bigr]
 \,\mathrm dx \mathrm dt=0.
\]
 We examine its limiting equation as $\varepsilon\to0$.  The first two terms converge to the corresponding integrals
without $\chi_\varepsilon$. To estimate the last term, note that
\[
 |\mathbf J(x,t)|\le\boldsymbol{\gamma}|Du|^{p-1} \le \boldsymbol{\gamma}|x|^{1-p}.
\]
We may assume the temporal support of $\varphi$ is contained in  a bounded time interval  $I$, then
\begin{align*}
 \left|\iint_{\R^{N+1}}\varphi\mathbf J\cdot D\chi_\varepsilon
       \,\mathrm dx\,\mathrm dt\right|
 &\le \frac{\boldsymbol{\gamma}\|\varphi\|_\infty|I|}{\varepsilon}
       \int_\varepsilon^{2\varepsilon}r^{N-p}\,\mathrm dr\\
 &\le \boldsymbol{\gamma}\|\varphi\|_\infty|I|\varepsilon^{N-p}
 \longrightarrow0.
\end{align*}
It follows that
\[
 \iint_{\{t<0\}}
 \bigl[-u^q\partial_t\varphi +\mathbf J\cdot D\varphi\bigr]
 \,\mathrm dx \mathrm dt=0.
\]
Thus the equation holds weakly across the spatial axis $x=0$. 

\medskip\noindent
\textit{Continuity of the time trace.}
Let $K\subset\mathbb R^N$ be compact. If $t_j\to t_o<0$,
continuity of $F$ gives
\[
 u(x,t_j)\longrightarrow u(x,t_o)
\]
for every $x$. Since $0\le u\le1$, we have 
\begin{equation*}
    |u(x,t_j)-u(x,t_o)| \le 2 \in L^{q+1}(K)
\end{equation*}
as $K$ is compact. Therefore, by dominated convergence we have that
\begin{equation*}
    \lim_{t_j \to t_o } \int_{K} |u(x,t_j)-u(x,t_o)|^{q+1} \, \dx =0 \, ,
\end{equation*}
which yields convergence in $L^{q+1}(K)$. 

For every $x\ne0$,
\[
 \frac{|x|}{(-t)^{\frac1p}}\longrightarrow\infty
 \quad\text{as }t\uparrow0.
\]
Therefore $u(x,t)\to c_\infty$ for almost every $x\in \R^N$, and by the same reasoning as before,
dominated convergence gives
\begin{equation*}%\label{eq:trace-general}
 u(\cdot,t)\longrightarrow c_\infty
 \quad\text{in }L^{q+1}(K)\qquad\text{as}\>\>t\uparrow0.
\end{equation*}
Since the extension is constant for $t\ge0$, we conclude that
\[
 u\in C_{\mathrm{loc}}
 \bigl(\mathbb R;L^{q+1}_{\mathrm{loc}}(\mathbb R^N)\bigr).
\]
The same argument gives the enthalpy trace
\begin{equation}\label{eq:radial-enthalpy-trace}
 u^q(\cdot,t)\longrightarrow c_\infty^q
 \quad\text{in }L^1(K)\qquad\text{as}\>\>t\uparrow0.
\end{equation}

\medskip\noindent
\textit{Joining across time zero.}
Now we show the so-defined $u$ is a weak solution in $\R^{N+1}$.
Indeed, fix $\varphi\in C_c^\infty(\mathbb R^{N+1})$ and let $\theta_\delta$ be a smooth temporal cutoff satisfying
\[
 \theta_\delta=1\quad\text{for }t\le-2\delta,\qquad
 \theta_\delta=0\quad\text{for }t\ge-\delta,\qquad
 \theta_\delta'\le0.
\]
In particular,
$\int_{\mathbb R}\theta_\delta'(t)\,\mathrm dt=-1$.
The  equation below $t=0$, tested with
$\theta_\delta\varphi$, gives
\begin{equation}\label{eq:radial-time-cutoff}
 \iint_{\{t<0\}}\theta_\delta
 \bigl[-u^q\partial_t\varphi +\mathbf J\cdot D\varphi\bigr]
 \,\mathrm dx \mathrm dt
 =
 \iint_{\{t<0\}}u^q\varphi\theta_\delta'
 \,\mathrm dx \mathrm dt.
\end{equation}
We examine its limiting equation as $\delta\to0$.
Choose $K$ containing the spatial support of $\varphi$. First of all, we observe that by \eqref{eq:radial-enthalpy-trace} and smoothness of $\varphi$,
\[
 \sup_{-2\delta<t<-\delta}
 \left|
 \int_Ku^q(x,t)\varphi(x,t)\,\mathrm dx
 -\int_Kc_\infty^q\varphi(x,0)\,\mathrm dx
 \right|\longrightarrow0.
\]
In fact
\begin{equation*}
    \begin{aligned}
         &\left|
 \int_Ku^q(x,t)\varphi(x,t)\,\mathrm dx
 -\int_Kc_\infty^q\varphi(x,0)\,\mathrm dx
 \right|  \\
 \le &   \left|
 \int_K (u^q(x,t)-c_{\infty}^q)\varphi(x,t)\,\mathrm dx \right| + \left| \int_K c_\infty^q (\varphi(x,t)-\varphi(x,0))\,\mathrm dx
 \right| \\
 \le & ||\phi||_{L^{\infty}(K)} ||u^q(x,t)-c^q_{\infty}||_{L^1(K)} + c_{\infty}^q |K|\, ||\varphi(\cdot,t)-\varphi(\cdot,0)||_{L^{\infty}(K)} \, .
    \end{aligned}
\end{equation*}
Taking the supremum for $-2\delta<t<-\delta$ and then letting $\delta \to 0$ give the convergence.
Now we focus on the term on the right-hand side of \eqref{eq:radial-time-cutoff}. Using the convergence we found before and
 since $\int_{\R}\theta_\delta'(t)\,\mathrm dt=-1$, we have
\begin{equation*}
\begin{aligned}
& \left| \int_{-2\delta}^{-\delta}\int_Ku^q(x,t)\varphi(x,t) \theta_{\delta}' \, \mathrm dx \mathrm dt +\int_{K}c_\infty^q\varphi(x,0)\,\mathrm dx \right| \\
= & \left| \int_{-2\delta}^{-\delta} \biggl[ \int_Ku^q(x,t)\varphi(x,t)   -c_\infty^q\varphi(x,0)\,\mathrm dx \biggl] \theta_{\delta}' \,\mathrm dt\right| \\
\le & \sup_{-2\delta<t<-\delta}
 \left|
 \int_Ku^q(x,t)\varphi(x,t)\,\mathrm dx
 -\int_Kc_\infty^q\varphi(x,0)\,\mathrm dx
 \right| \left| \int_{-2\delta}^{-\delta} \theta_{\delta}' \, \mathrm dt \right| \to 0 .
 \end{aligned}
\end{equation*}
Therefore, the right-hand side of \eqref{eq:radial-time-cutoff} converges to
\begin{equation*}
    -\int_{K}c_\infty^q\varphi(x,0)\,\mathrm dx \, .
\end{equation*}
The local integrability of $u^q$ and $\mathbf J$ permits passage
to the limit on the left-hand side of \eqref{eq:radial-time-cutoff}. Consequently,
\[
 \iint_{\{t<0\}}
 \bigl[-u^q\partial_t\varphi+\mathbf J\cdot D\varphi\bigr]
 \,\mathrm dx \mathrm dt
 =
 -\int_{\mathbb R^N}c_\infty^q\varphi(x,0)\,\mathrm dx.
\]
On the other hand, for $t>0$ we have $u=c_\infty$ and
$\mathbf J=0$, and hence
\[
 \iint_{\{t>0\}}-c_\infty^q\partial_t\varphi 
 \,\mathrm dx \mathrm dt
 =
 \int_{\mathbb R^N}c_\infty^q\varphi(x,0)\,\mathrm dx.
\]
Adding these identities cancels the interface terms and proves
\[
 \iint_{\R^{N+1}}
 \bigl[-u^q\partial_t\varphi +\mathbf J\cdot D\varphi\bigr]
 \,\mathrm dx \mathrm dt=0.
\]
Thus the extension solves the equation weakly through time zero.
The bounds on $a$ and the energy and time-continuity properties
proved above give the asserted solution class.

\medskip\noindent
\textit{Essential discontinuity.}
Fix $R,S>0$ and $0<\eta<1/2$. By the profile assumption and
continuity of $F$, there are bounded intervals
\[
 I_+=(a_+,b_+),\qquad I_-=(a_-,b_-)
 \subset(0,\infty)
\]
such that
\[
 F>1-\eta\quad\text{on }I_+,\qquad
 F<\eta\quad\text{on }I_-.
\]
Choose
\[
 0<s_o<\min\{S,(R/b_+)^p,(R/b_-)^p\}.
\]
For either sign, the set
\[
 E_\pm:=
 \bigl\{(x,-s):0<s<s_o,\ 
 a_\pm s^{\frac1p}<|x|<b_\pm s^{\frac1p}\bigr\}
\]
is contained in $B_R\times(-S,0)$ and has positive measure:
\[
 |E_\pm|
 =|B_1|(b_\pm^N-a_\pm^N)
   \int_0^{s_o}s^{\frac{N}{p}}\,\mathrm ds>0.
\]
Moreover, $u>1-\eta$ on $E_+$ and $u<\eta$ on $E_-$.
Therefore
\[
 \operatorname*{ess\,sup}_{B_R\times(-S,0)}u\ge1-\eta,
 \qquad
 \operatorname*{ess\,inf}_{B_R\times(-S,0)}u\le\eta.
\]
Letting $\eta\downarrow0$ and recalling that $0\le u\le1$
proves \eqref{eq:essential-osc}. In particular, no modification
on a null set can restore continuity at $(0,0)$.
\end{proof}

\section{Counterexamples with measurable coefficients}\label{sec:variable}
Both constructions in this section prescribe the coefficient by
integrating the radial equation. The limits of that coefficient at the
two ends are what determine the strict ranges.

\subsection{\texorpdfstring{The range $2<p<N$, $q>q_c$}{The range 2<p<N, q>q c}}
Put
\begin{equation*}%\label{eq:var-high-parameters}
 d=q-p+1,\qquad m=\frac p{p-2},\qquad
 b=\frac{p-2}{d},\qquad \sigma=mb=\frac p d.
\end{equation*}
Define
\begin{align}
 F(\rho)&=(1+\rho^m)^{-b},\notag\\
 g(\rho)&=-F'(\rho)
 =\sigma\rho^{m-1}(1+\rho^m)^{-b-1},\notag\\
 J(\rho)&=\int_0^\rho z^NF(z)^{q-1}g(z)\d z,
 \qquad
 \mathsf{a}(\rho)=\frac qp\frac{J(\rho)}{\rho^{N-1}g(\rho)^{p-1}}.
 \label{eq:coefficient-formula}
\end{align}
The coefficient is positive and continuous for $\rho>0$.
As $\rho\downarrow0$, $F\to1$, $g\sim\sigma\rho^{m-1}$, and
\[
 J(\rho)\sim\frac\sigma{N+m}\rho^{N+m}.
\]
Since $N-1+(m-1)(p-1)=N+m$,
\begin{equation*}%\label{eq:var-high-zero}
 \mathsf{a}(\rho)\longrightarrow
 a_-:=\frac{q\sigma^{2-p}}{p(N+m)}>0.
\end{equation*}
At infinity, $F\sim\rho^{-\sigma}$ and
$g\sim\sigma\rho^{-\sigma-1}$. The condition $q>q_c$ is
equivalent to $N-q\sigma>0$. Consequently
\[
 J(\rho)\sim\frac\sigma{N-q\sigma}\rho^{N-q\sigma}.
\]
The identity $\sigma(q-p+1)=p$ gives
$N-p-\sigma(p-1)=N-q\sigma$, and hence
\begin{equation*}%\label{eq:var-high-infty}
 \mathsf{a}(\rho)\longrightarrow
 a_+:=\frac{q\sigma^{2-p}}{p(N-q\sigma)}>0.
\end{equation*}
The two positive limits and continuity show
$\mathsf{a}$ is uniformly positive and bounded on $(0,\infty)$.

Take $u,a$ as in \eqref{eq:similarity}, define $a(0,t)=a_-$ for
$t<0$, and extend $u=0$, $a=a_+$ for $t\ge0$.
By construction, \eqref{eq:profile-ode} holds. Moreover,
\[
 \rho g(\rho)=\sigma\frac{\rho^m}{1+\rho^m}F(\rho)\le\sigma.
\]
The profile decreases from $1$ to $0$. Lemma~\ref{lem:radial-weak}
proves all the assertions of Theorem~\ref{thm:counter} in
\eqref{eq:bad-high}. For fixed negative time the radial flux also
vanishes explicitly at the origin, since $J(\rho)=O(\rho^{N+m})$.

\subsection{\texorpdfstring{The range $1<p<p_c$, $0<q<p-1$}{The range 1<p<p c, 0<q<p-1}}
Put
\begin{equation*}%\label{eq:var-low-parameters}
 e=p-1-q,\qquad m=\frac p{2-p},\qquad
 b=\frac{2-p}{e},\qquad \sigma=mb=\frac p e.
\end{equation*}
Define
\begin{align}
 F(\rho)&=\left(\frac{\rho^m}{1+\rho^m}\right)^b,
 \notag\\
 g(\rho)&=F'(\rho)
 =\sigma\rho^{\sigma-1}(1+\rho^m)^{-b-1},\notag
\end{align}
and define $J$ and $\mathsf{a}$ by \eqref{eq:coefficient-formula} with this
increasing profile. At zero,
$F\sim\rho^\sigma$, $g\sim\sigma\rho^{\sigma-1}$, and
\[
 J(\rho)\sim\frac\sigma{N+\sigma q}\rho^{N+\sigma q}.
\]
The relation $\sigma(p-1-q)=p$ gives
$N-p+\sigma(p-1)=N+\sigma q$. Thus
\begin{equation*}%\label{eq:var-low-zero}
 \mathsf{a}(\rho)\longrightarrow
 a_-:=\frac{q\sigma^{2-p}}{p(N+\sigma q)}>0.
\end{equation*}
At infinity, $F\to1$, $g\sim\sigma\rho^{-m-1}$, and $m<N$
because $p<p_c$. Therefore
\[
 J(\rho)\sim\frac\sigma{N-m}\rho^{N-m}.
\]
Using $N-1-(m+1)(p-1)=N-m$, we obtain
\begin{equation*}%\label{eq:var-low-infty}
 \mathsf{a}(\rho)\longrightarrow
 a_+:=\frac{q\sigma^{2-p}}{p(N-m)}>0.
\end{equation*}
Again $\mathsf{a}$ is uniformly positive and bounded.

The solution is
\begin{equation}\label{eq:var-low-u}
 u(x,t)=
 \begin{cases}
 \displaystyle\left(\frac{|x|^m}{|x|^m+(-t)^{\frac{1}{2-p}}}\right)^b,
       &t<0,\\[5pt]
 1,&t\ge0.
 \end{cases}
\end{equation}
Define $a(x,t)$ by \eqref{eq:similarity}, $a(0,t)=a_-$ for $t<0$,
and $a\equiv a_+$ for $t\ge0$. The profile equation holds by its construction,
and
\[
 \rho g(\rho)=\sigma\frac{F(\rho)}{1+\rho^m}\le\sigma.
\]
Here $N>p$ follows from $N\ge2$ and $p<p_c<2$.
The profile increases from $0$ to $1$, and the radial flux at the
origin is $O(\rho^{N+\sigma q})$. Lemma~\ref{lem:radial-weak}
proves the assertions in \eqref{eq:bad-low}.

\subsection{Why these coefficients fail at equality}
The coefficient constructions also expose the critical obstruction.
In the first family, at $q=q_c$ one has $N-q\sigma=0$ and
\[
 J(\rho)\sim\sigma\log\rho,
 \qquad
 \rho^{N-1}g^{p-1}\longrightarrow\sigma^{p-1}.
\]
In the second family, at $p=p_c$ one has $m=N$, and the same
asymptotic identities hold. In either case
\begin{equation*}%\label{eq:log-coefficient}
 \mathsf{a}(\rho)\sim\frac qp\sigma^{2-p}\log\rho
 \qquad(\rho\to\infty).
\end{equation*}
Thus these profiles do not give an endpoint counterexample under
\eqref{eq:structure}: the upper structural bound fails.
The logarithmic divergence here and the logarithmic cutoff in
Proposition~\ref{lem:mass} are consistent manifestations of the zero
radial exponent at equality. This observation is supplementary;
the endpoint regularity follows from the proof in
Sections~\ref{sec:low}--\ref{sec:iteration}.

\section{Counterexamples for the prototype equation}\label{sec:prototype}
We give constant-coefficient profiles in both mixed ranges. They are
more restrictive in their parameters than the preceding constructions,
but have closed formulas and require no prescribed coefficient.

\subsection{\texorpdfstring{A backward extinction profile for $p>2$}{A backward extinction profile for p>2}}
Let $2<p<N$ and define
\begin{equation*}%\label{eq:proto-high-parameters}
\begin{aligned}
 &m=\frac p{p-2},\qquad
 \sigma=\frac{N-p}{p-1},\qquad b=\frac\sigma m,\\
 &q=(p-1)\left(1+\frac1b\right),\qquad
 c=p^{-\frac{1}{p-2}}\sigma^{-\frac{p-1}{p-2} }.
 \end{aligned}
\end{equation*}
Then $q$ is the value in \eqref{eq:proto-high-curve}, and in particular
$q>q_c$. Define
\begin{equation}\label{eq:proto-high-u}
 u(x,t)=
 \begin{cases}
 \left[1+c\left(\displaystyle\frac{|x|}{(-t)^{\frac1p}}\right)^m\right]^{-b},&t<0,\\
 0,&t\ge0.
 \end{cases}
\end{equation}
We verify that $\partial_t u^q -\Delta_pu=0$ by Lemma~\ref{lem:radial-weak}.
Write $F(\rho)=(1+c\rho^m)^{-b}$ and
$g=-F'=\sigma c\rho^{m-1}(1+c\rho^m)^{-b-1}$.
The identities needed in the radial equation are
\begin{gather*}%\label{eq:proto-high-identities}
 N-1+(m-1)(p-1)=N+m,\qquad (b+1)(p-1)=bq,\notag\\
 mbq=N+m,\qquad (\sigma c)^{p-2}(N+m)=\frac qp.
\end{gather*}
It follows that
\begin{align*}
 \big(\rho^{N-1}g^{p-1}\big)'
 &=(\sigma c)^{p-1}
   \big[\rho^{N+m}(1+c\rho^m)^{-bq}\big]'\\
 &=(\sigma c)^{p-1}(N+m)
   \rho^{N+m-1}(1+c\rho^m)^{-bq-1}\\
 &=\frac qp\rho^NF^{q-1}g.
\end{align*}
This is \eqref{eq:profile-ode} with $\mathsf{a}=1$.
Furthermore,
\[
 \rho g=\sigma\frac{c\rho^m}{1+c\rho^m}F\le\sigma.
\]
The decreasing profile joins $1$ to $0$, and $N>p$.
Lemma~\ref{lem:radial-weak} proves energy membership, the zero trace,
the weak equation across $t=0$, and the essential discontinuity.

\

\begin{figure}[h]
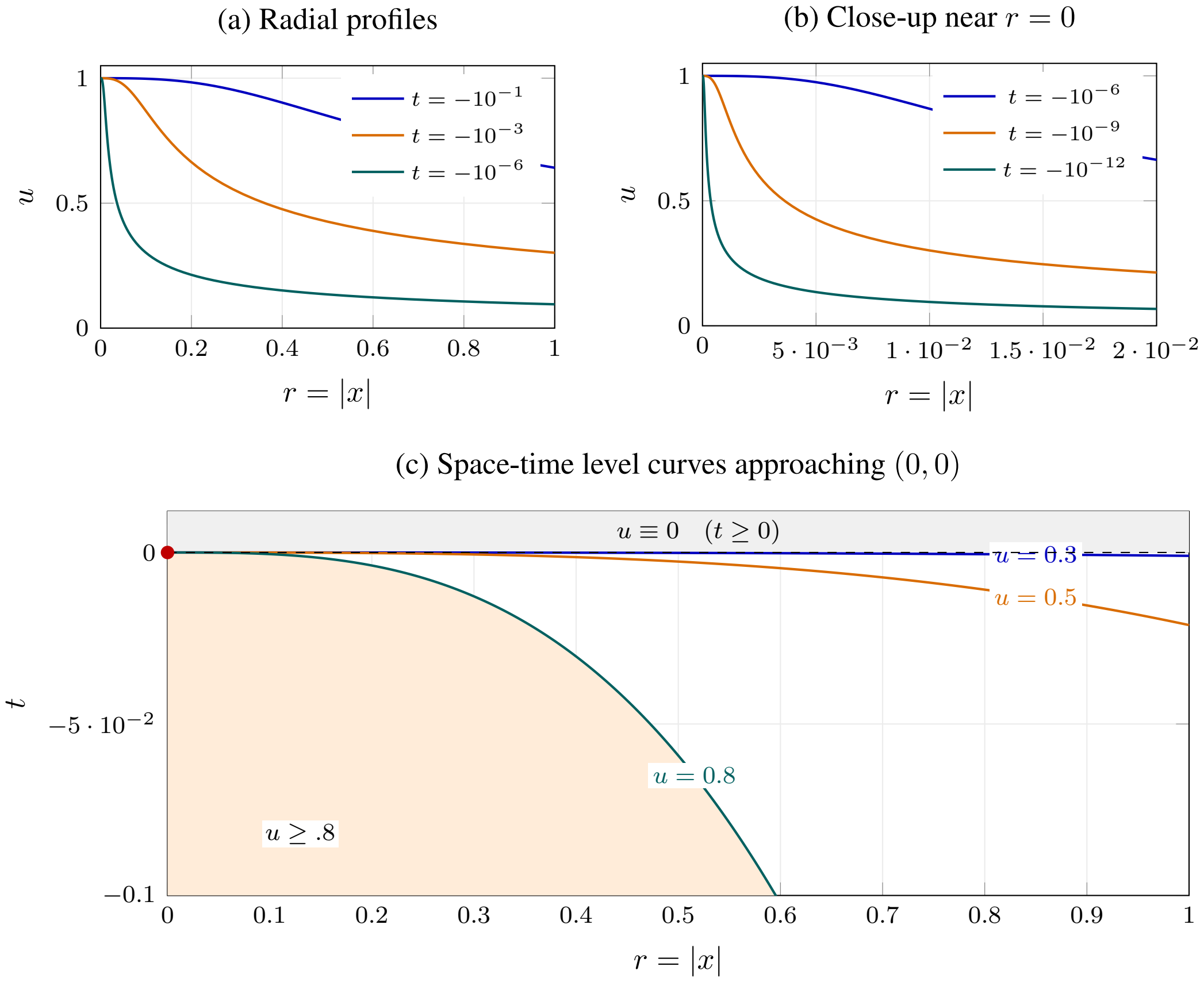

\centering
\begin{minipage}{.49\textwidth}\centering
\caption{The extinction example \eqref{eq:concrete-proto-high}. Panels (a)--(b) resolve the narrowing peak at successively smaller times and spatial scales. Panel (c) shows exact level curves; the shaded core has $u\ge0.8$. Every curve $r=\rho(-t)^{\frac13}$ carries the constant value $(1+\frac43\rho^3)^{-\frac16}$. Thus distinct values persist along paths ending at $(0,0)$, although the time-zero trace is $0$ almost everywhere. The vertical axis has $u(0,t)=1$ for $t<0$; the assigned value at $(0,0)$ is $0$.}
\label{fig:peak}
\end{figure}

\noindent $\bullet$~{\bf Example for $N=4$, $p=3$, $q=14$.}  
Here $m=3$, $b=\frac16$, $c=\frac43$. Formula \eqref{eq:proto-high-u} becomes
\begin{equation}\label{eq:concrete-proto-high}
 u(x,t)=
 \begin{cases}
 \displaystyle\bigg(\frac{-t}{-t+\frac43|x|^3}\bigg)^{\frac16},&t<0,\\[5pt]
 0,&t\ge0.
 \end{cases}
\end{equation}
For $r=|x|$, $s=-t$, $D=s+cr^3$,
\[
 u_r=-\frac c2s^{\frac16}r^2D^{-\frac76},\qquad
 \partial_t(u^{14})=-\frac{7c}3s^{\frac43}r^3D^{-\frac{10}3},
\]
whereas
\[
 \Delta_3u=-\frac{7c^2}4s^{\frac43}r^3D^{-\frac{10}3}.
\]
These agree for $c=\frac43$. Also $r|u_r|\le\frac12$, so the
$L^3$ gradient integral is finite near the focusing point.
For every $x\ne0$ the trace at time zero is $0$, while the values
near the negative-time axis approach $1$ on sets of positive measure.
Figure~\ref{fig:peak} makes this local behavior visible.
The plots are radial sections of the solution in $\mathbb R^4$.
%\clearpage

\subsection{\texorpdfstring{A focusing hole for $p<2$}{A focusing hole for p<2}}
Let $1<p<p_c$ and set
\begin{equation*}%\label{eq:proto-low-parameters}
 m=\frac p{2-p},\qquad
 S_o=\frac{N-p}{p-1},\qquad b=\frac{S_o}{m},\qquad
 q=\frac{N-m}{S_o},\qquad \Lambda=pS_o^{p-1}.
\end{equation*}
Then $m<N$, $b>1$, and $q$ is the value in
\eqref{eq:proto-low-curve}; in particular $0<q<p-1$.
For $t<0$, $x\ne0$, define
\begin{equation*}%\label{eq:proto-low-u}
 u(x,t)=\left[1-
       \left(\frac{-\Lambda t}{|x|^p}\right)^{\frac{1}{2-p}}
       \right]_+^b.
\end{equation*}
Set $u(0,t)=0$ for negative times, and $u=1$ for $t\ge0$.
There is a shrinking zero region
\begin{equation}\label{eq:hole}
 |x|^p\le-\Lambda t .
\end{equation}

Put $s=-t$, $A=(\Lambda s)^{\frac{1}{2-p}}$, $z=Ar^{-m}$,
$v=1-z$, and $d_o=bq$. The parameter relations are
\begin{equation*}%\label{eq:proto-low-identities}
 d_o=\frac{N-m}{m}>0,
 \qquad (b-1)(p-1)=d_o,
 \qquad N-1-(m+1)(p-1)=N-m.
\end{equation*}
On $\{v>0\}$,
\begin{equation*}%\label{eq:proto-low-derivatives}
 u_r=S_oAr^{-m-1}v^{b-1},\qquad
 \partial_t u^q=\frac{N-m}{ps}Ar^{-m}v^{d_o-1}.
\end{equation*}
The radial flux is
\[
 r^{N-1}(u_r)^{p-1}
 =S_o^{p-1}A^{p-1}r^{N-m}v^{d_o}.
\]
Since $md_o=N-m$, differentiating this expression cancels the
terms containing $z$, and gives
\begin{align*}
 \Delta_pu
 &=S_o^{p-1}A^{p-1}(N-m)r^{-m}v^{d_o-1}\\
 &=\frac{N-m}{ps}Ar^{-m}v^{d_o-1}
 =\partial_t u^q.
\end{align*}
The second equality uses $A^{2-p}=pS_o^{p-1}s$.

At the moving boundary of \eqref{eq:hole}, both $u^q=v_+^{d_o}$
and the spatial flux have zero trace. The differentiated factor
$v^{d_o-1}$ is locally integrable there since $d_o>0$.
No measure supported on that interface is produced in the equation.
Inside the zero region both sides vanish. Finally,
\[
 r|Du|=S_o z(1-z)^{b-1}\le S_o
 \quad\text{on }\{u>0\}.
\]
Thus Lemma~\ref{lem:radial-weak} applies: $u$ is a bounded energy
solution across the focusing time, its trace is $1$ in
$L^{q+1}_{\loc}$, and \eqref{eq:essential-osc} holds.

\

\begin{figure}[h]
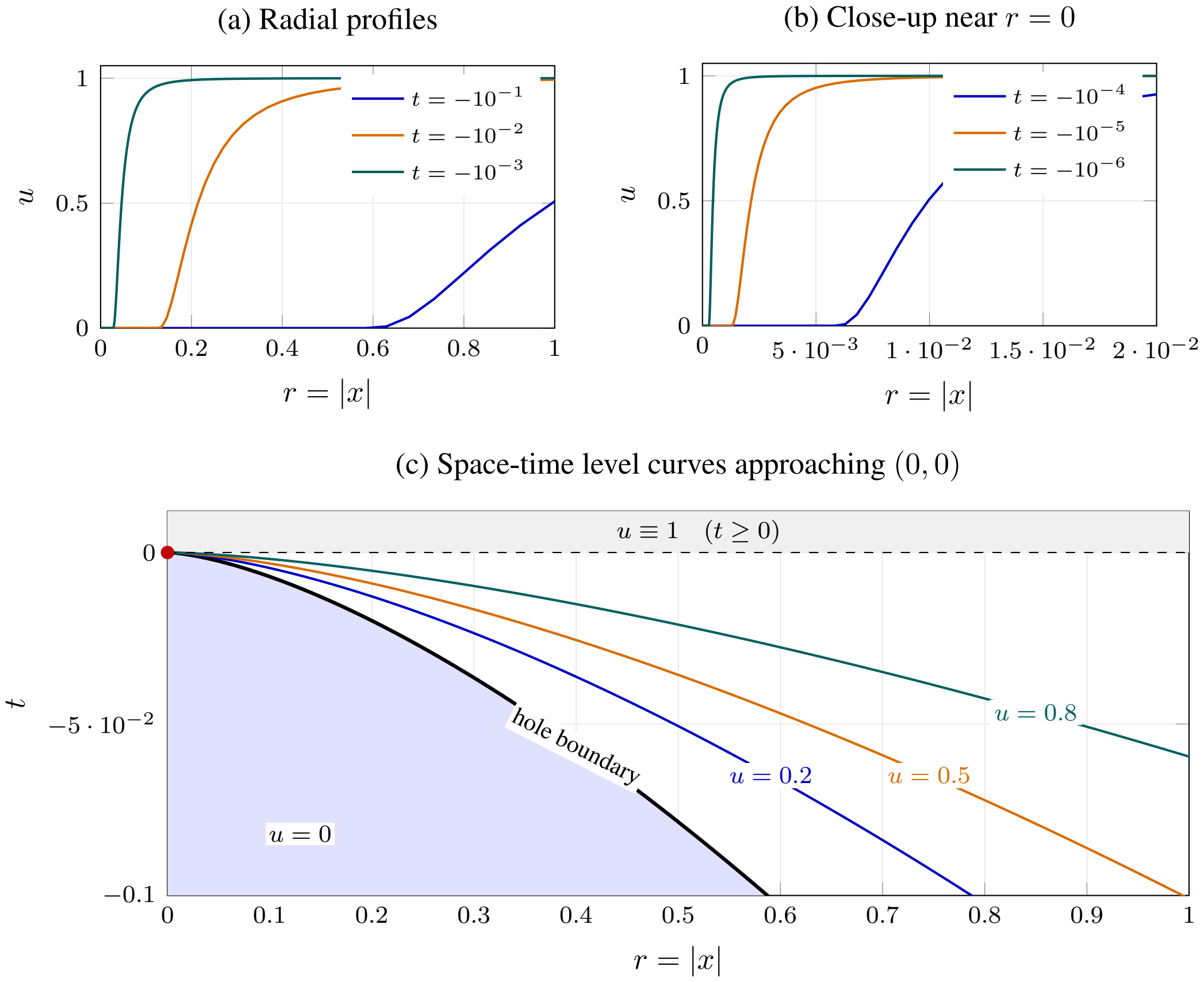

\centering
\begin{minipage}{.49\textwidth}\centering
\caption{The focusing-hole example \eqref{eq:concrete-proto-low}. Panels (a)--(b) resolve the shrinking zero region. In panel (c), the shaded hole is $r\le(\frac92(-t))^{\frac23}$; the remaining curves are exact positive levels. Along $r=\rho(-t)^{\frac23}$ the value is $(1-\frac{81}{4\rho^3})_+^3$, independently of time. The hole closes at $(0,0)$, while the time-zero trace is $1$ almost everywhere. The vertical axis has $u(0,t)=0$ for $t<0$; the assigned value at $(0,0)$ is $1$.}
\label{fig:hole}
\end{figure}

\noindent $\bullet$ {\bf Example for $N=6$, $p=\frac32$, $q=\frac13$.} 
The parameters are $m=3$, $S_o=9$, $b=3$, $\Lambda=\frac92$.
Hence, for $t<0$ and $x\ne0$,
\begin{equation}\label{eq:concrete-proto-low}
 u(x,t)=\left(1-\frac{81(-t)^2}{4|x|^3}\right)_+^3.
\end{equation}
On the positive set, let $v=1-81s^2/(4r^3)$. Then
\[
 \partial_t u^{\frac13} =\frac{81s}{2r^3},\qquad
 u_r=\frac{729s^2}{4r^4}v^2,\qquad
 (u_r)^{\frac12}=\frac{27s}{2r^2}v.
\]
In six dimensions,
\[
 \Delta_{\frac32}u
 =\frac1{r^5}\partial_r\left[
       \frac{27s}2\left(r^3-\frac{81s^2}4\right)\right]
 =\frac{81s}{2r^3}.
\]
The bound $r|Du|=9z(1-z)^2\le\frac43$, $z=81s^2/(4r^3)$,
directly gives the local $L^{\frac32}$ gradient integrability.
Extend by $u=1$ for $t\ge0$. The hole supplies values $0$ in every
backward cylinder, while approaching time zero off the axis supplies
values arbitrarily close to $1$ on sets of positive measure.
Figure~\ref{fig:hole} displays radial sections in
$\mathbb R^6$ and the geometry of the shrinking hole.
In both examples the different limits are not an artifact of the value
assigned at the origin. Continuity of the profile in the similarity
variable gives neighborhoods of the displayed paths on which these
values remain separated. In particular, every backward cylinder
centered at $(0,0)$ has essential oscillation $1$.
%\clearpage

\subsection{Scope of the prototype examples}
The first family assigns the value \eqref{eq:proto-high-curve} to each
$2<p<N$. The second assigns the value \eqref{eq:proto-low-curve}
to each $1<p<p_c$. In the latter, $q\downarrow0$ as
$p\uparrow p_c$, hence the family does not reach the critical curve with
$q>0$. In the former, the curve remains strictly above $q_c$.
The two families establish failure of regularity for prototype equations on special curves of $(p,q)$
in both mixed regimes. For the full discontinuity range of $(p,q)$, the present construction discontinuous solutions
satisfy the equations with coefficients in Section~\ref{sec:variable}.
Together, Sections~\ref{sec:variable} and \ref{sec:prototype} prove
Theorem~\ref{thm:counter}.

%\clearpage
\section{Continuity versus intrinsic Harnack estimates}\label{sec:harn}
The preceding results distinguish the thresholds for local continuity
from those for intrinsic Harnack estimates. Two comparisons are relevant:
in singular slow diffusion, an intrinsic Harnack estimate can coexist
with a bounded discontinuous solution; on the critical fast-diffusion
curve, local H\"older continuity holds although a universal intrinsic
Harnack estimate fails. The Harnack estimates in these two regimes
have different time geometries, which we specify below. The regularity
statements concern bounded signed solutions, whereas Harnack estimates
concern nonnegative solutions. Our discontinuous examples are themselves
nonnegative.

\subsection{The two Harnack estimates}
An intrinsic Harnack inequality is established in \cite[Theorem 1.2]{BHSS} throughout $p>1$, $0<q<p-1$.
Their variable is $v=u^q$ and their exponent is $m=1/q$, so that
$v^m=u$ and $m(p-1)>1$. The energy classes agree: in particular,
$v^{m+1}=u^{q+1}$ and $Dv^m=Du$. With zero forcing, the forward
estimate takes the form
\begin{equation}\label{eq:slowH}
 u(x_o,t_o)\le C\mathop{\mathrm{ess\,inf}}_{B_R(x_o)}
 u\big(\cdot,t_o+c\,u(x_o,t_o)^{q+1-p}R^p\big),
\end{equation}
subject to the intrinsic cylinder inclusion, with structural constants
$C,c>1$. Even though they assume continuity, a lower semicontinuous representative suffices, cf.~\cite{Liao-semicon}.

In fast diffusion, a forward-backward Harnack
estimate is proven in \cite[Theorems 1.1--1.2]{BDGLS-cv}, including same-time comparison, in the range
\[
 p-1<q<\frac{N(p-1)}{(N-p)_+}.
\]
Its constants depend only on the structural $\mathrm{data}$. Below, ``failure of
Harnack'' refers to these universal estimates; it does not exclude
estimates with additional solution-dependent quantities.

\subsection{A shrinking low-value region in slow diffusion}
Consider the example~\eqref{eq:var-low-u}, where
$1<p<2N/(N+1)$ and $0<q<p-1$. Write
\[
 e=p-1-q,\qquad a=\frac p{2-p},\qquad b=\frac{2-p}{e}.
\]
For $s=-t>0$ it reads
\[
 u(x,-s)=\left(\frac{|x|^a}{|x|^a+s^{\frac{1}{2-p}}}\right)^b
 =F\big(|x|s^{-\frac1p}\big).
\]
The spatial profile is continuous at every negative time. Its low-value
region has radius of order $s^{\frac1p}$, and shrinks to the origin as
$s\downarrow0$. Along $|x|=\rho s^{\frac1p}$ the value is $F(\rho)$,
so different approaches to $(0,0)$ yield different limits. The
discontinuity is therefore not removed by changing the value at one
point. Nevertheless, the shrinking region is consistent with continuity
in $L^{q+1}_{\loc}$.

\begin{figure}[htbp]
\centering
\resizebox{\textwidth}{!}{%
\begin{tikzpicture}[font=\small]
\begin{axis}[name=first,width=6.15cm,height=5.3cm,scale only axis,axis lines=left,xlabel={$p$},ylabel={$q$},tick label style={font=\small},clip=false,xmin=1,xmax=2,ymin=0,ymax=1,xtick={1,1.6,2},xticklabels={$1$,$p_{\mathrm c}$,$2$},ytick={0,.5,1},title={(a) Local H\"older continuity},title style={font=\small}]
\path[fill=hcOutside,draw=none] (axis cs:1.0000000,0.0000000)--(axis cs:2.0000000,1.0000000)--(axis cs:1.0000000,1.0000000)--cycle;
\path[fill=hcRegular,draw=none] (axis cs:1.0000000,0.0000000)--(axis cs:2.0000000,0.0000000)--(axis cs:2.0000000,1.0000000)--cycle;
\path[fill=hcFailure,draw=none] (axis cs:1.0000000,0.0000000)--(axis cs:1.6000000,0.0000000)--(axis cs:1.6000000,0.6000000)--cycle;
\path[pattern=north east lines,pattern color=gray,draw=none] (axis cs:1.0000000,0.0000000)--(axis cs:1.6000000,0.0000000)--(axis cs:1.6000000,0.6000000)--cycle;

\draw[black,line width=.8pt] (axis cs:1,0)--(axis cs:2,1);
\path (axis cs:1.55,.55)--(axis cs:1.95,.95) node[midway,above=2pt,sloped,fill=white,inner sep=1pt] {$q=p-1$};
\draw[hcCritical,line width=1.8pt] (axis cs:1.6,0)--(axis cs:1.6,.6);
\addplot[only marks,mark=o,mark size=2pt,mark options={draw=hcCritical,fill=white}] coordinates {(1.6,0) (1.6,.6)};
\node[font=\small,align=center,text=gray] at (axis cs:1.3,.76) {Fast diffusion\\outside this comparison};
\node[text=hcCritical] at (axis cs:1.68,.51) {$\mathcal C_{\mathrm s}$};
\node[align=center,font=\small\bfseries] at (axis cs:1.80,.22) {H\"older};
\node[align=center,font=\footnotesize,fill=white,inner sep=1pt] at (axis cs:1.35,.105) {Discontinuity\\possible};
\end{axis}
\begin{axis}[at={(first.south east)},anchor=south west,xshift=1.35cm,width=6.15cm,height=5.3cm,scale only axis,axis lines=left,xlabel={$p$},ylabel={$q$},tick label style={font=\small},clip=false,xmin=1,xmax=2,ymin=0,ymax=1,xtick={1,1.6,2},xticklabels={$1$,$p_{\mathrm c}$,$2$},ytick={0,.5,1},title={(b) Slow-diffusion Harnack},title style={font=\small}]
\path[fill=hcOutside,draw=none] (axis cs:1.0000000,0.0000000)--(axis cs:2.0000000,1.0000000)--(axis cs:1.0000000,1.0000000)--cycle;
\path[fill=hcHarnack,draw=none] (axis cs:1.0000000,0.0000000)--(axis cs:2.0000000,0.0000000)--(axis cs:2.0000000,1.0000000)--cycle;
\path[pattern=north east lines,pattern color=gray,draw=none] (axis cs:1.0000000,0.0000000)--(axis cs:1.6000000,0.0000000)--(axis cs:1.6000000,0.6000000)--cycle;

\draw[black,line width=.8pt] (axis cs:1,0)--(axis cs:2,1);
\path (axis cs:1.55,.55)--(axis cs:1.95,.95) node[midway,above=2pt,sloped,fill=white,inner sep=1pt] {$q=p-1$};
\draw[hcCritical,line width=1.8pt] (axis cs:1.6,0)--(axis cs:1.6,.6);
\addplot[only marks,mark=o,mark size=2pt,mark options={draw=hcCritical,fill=white}] coordinates {(1.6,0) (1.6,.6)};
\node[font=\small,align=center,text=gray] at (axis cs:1.3,.76) {Fast diffusion\\outside this comparison};
\node[text=hcCritical] at (axis cs:1.68,.51) {$\mathcal C_{\mathrm s}$};
\node[align=center,font=\small\bfseries] at (axis cs:1.80,.22) {Harnack\\holds};
\node[align=center,font=\footnotesize,fill=white,inner sep=1pt] at (axis cs:1.35,.105) {Harnack holds;\\discontinuity possible};
\end{axis}
\node[anchor=north,align=center,text=hcCritical] at (6.8,-.95) {$\mathcal C_{\mathrm s}:\ p=2N/(N+1),\quad 0<q<p-1$};
\node[anchor=north,align=center,font=\footnotesize] at (6.8,-1.55) {Critical segment: H\"older continuity and slow-diffusion Harnack both hold.};
\node[anchor=north,align=center,font=\footnotesize] at (6.8,-1.95) {Illustration for $N=4$. Hatching: bounded discontinuous solutions exist.};
\end{tikzpicture}
}
\caption{Singular slow diffusion, illustrated for $N=4$ and $1<p<2$.
Green denotes the H\"older range; blue denotes the range of the
slow-diffusion Harnack estimate~\cite{BHSS}. Hatching marks parameters
admitting bounded nonnegative discontinuous solutions. 
}
\label{fig:hs}
\end{figure}
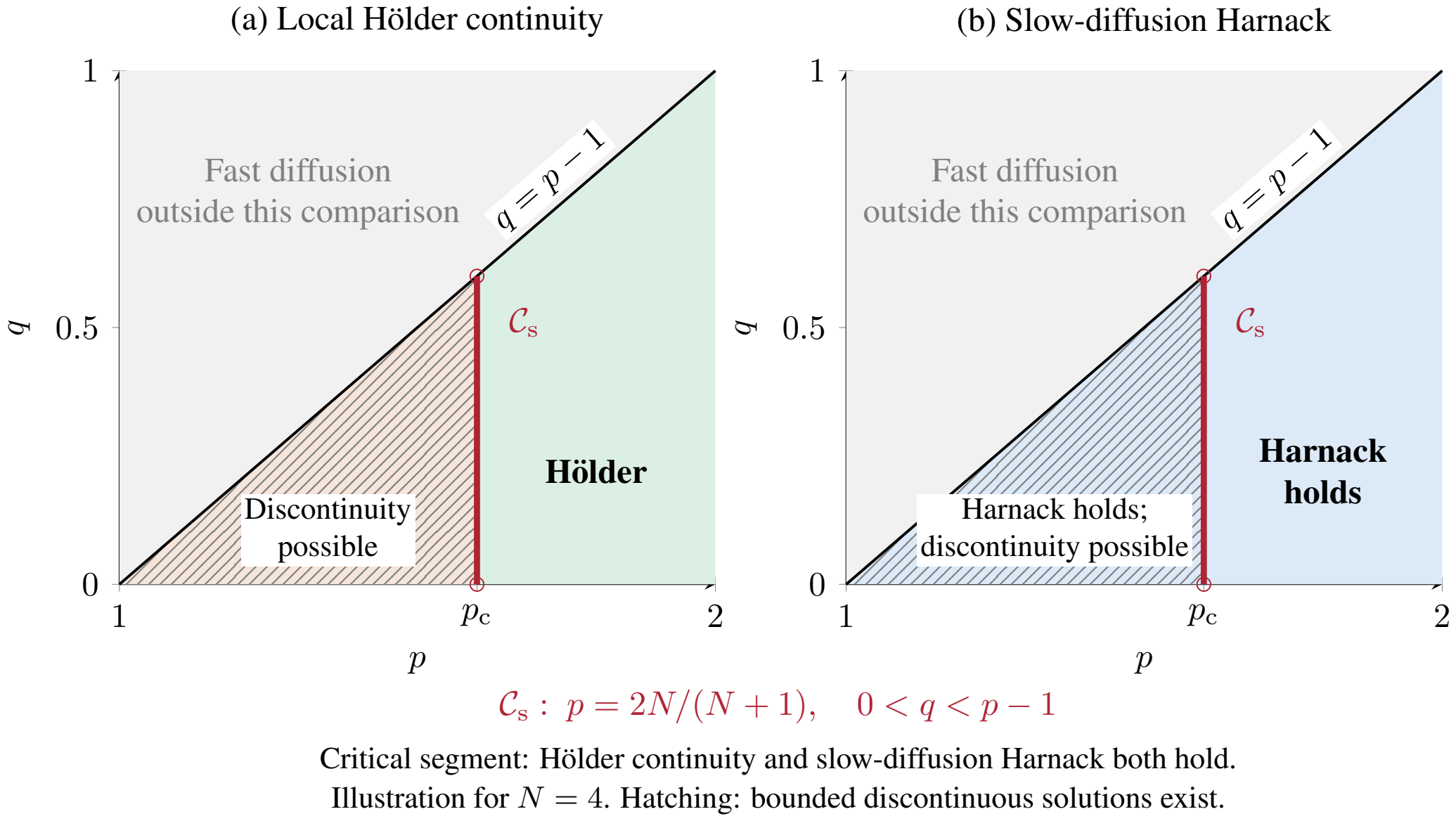

The intrinsic waiting time explains why~\eqref{eq:slowH} does not
contradict this behavior. Let $r=|x_o|>0$ and take $R\ge r$, so that
the comparison ball reaches the origin. Direct calculation gives
\begin{equation*}%\label{eq:wait}
 u(x_o,-s)^{-e}R^p
 =\left(\frac Rr\right)^p
   \left(r^a+s^{\frac{1}{2-p}}\right)^{2-p}\ge s.
\end{equation*}
The forward comparison thus reaches time zero or later, where the
extension is identically one. In particular, it supplies no positive
lower bound at the origin before the collapse. At smaller radii near
the origin the competing factors are especially transparent:
$u(r,-s)\asymp r^{p/e}s^{-1/e}$, whence
$u(r,-s)^{-e}r^p\asymp s$. Decreasing the spatial scale does not
shorten this intrinsic time relative to the time remaining before
the event. Figure~\ref{fig:hs} compares the relevant parameter ranges.

\appendix
\section{Conservation of enthalpy for the Cauchy problem}\label{app:mass}
The local estimate underlying Proposition~\ref{lem:mass} has a whole-space
consequence. For solutions, rather than supersolutions, it controls
the absolute variation of a weighted integral. The sublinear
powers in this estimate first give a global integral bound; the
logarithmic factors then make the flux vanish as the cutoff expands.
We give the details, including the treatment of the zero set and
the initial trace.

\subsection{The Cauchy problem and its solution class}
Throughout this appendix assume
\begin{equation}\label{eq:app-critical}
 N\ge2,\qquad 1<p<N,\qquad q\ge1,\qquad
 q(N-p)=N(p-1).
\end{equation}
Let $\A:\R^N\times(0,T)\times[0,\infty)\times\R^N\to\R^N$
be a Carath\'eodory vector field satisfying
\begin{equation}\label{eq:app-structure}
 \A(x,t,s,\xi)\cdot\xi\ge C_o|\xi|^p,
 \qquad |\A(x,t,s,\xi)|\le C_1|\xi|^{p-1}
\end{equation}
for almost every $(x,t)$ and every $r\ge0$, $\xi\in\R^N$.
We consider
\begin{equation}\label{eq:app-cauchy}
 \begin{cases}
 \partial_t u^q-\Div\A(x,t,u,Du)=0
       &\text{in }\R^N\times(0,T),\\
 u(\cdot,0)=u_o\ge0&\text{in }\R^N.
 \end{cases}
\end{equation}
No monotonicity in $\xi$ or Lipschitz dependence on $s$ is imposed.

\begin{definition}\label{def:app-cauchy}
Let $u_o\ge0$ be measurable and locally bounded. A nonnegative
weak solution to \eqref{eq:app-cauchy}, locally bounded up to the
initial time, is a function $u\ge0$ such that, for every $R>0$
and $0<S<T$,
\[
 u\in L^\infty(B_R\times(0,S))
       \cap L^p(0,S;W^{1,p}(B_R)),
 \qquad u^q\in C([0,T);L^1_{\loc}(\R^N)),
\]
with $u^q(\cdot,0)=u_o^q$ in $L^1_{\loc}(\R^N)$, and
\begin{equation*}%\label{eq:app-weak}
 \int_0^T\int_{\R^N}
 \big[- u^q \partial_t\varphi+\A(x,t,u,Du)\cdot D\varphi\big]\,\dx\dt
 =\int_{\R^N}u_o^q(x)\varphi(x,0)\,\dx
\end{equation*}
for every $\varphi\in C_c^\infty(\R^N\times[0,T))$.
\end{definition}
Here the test functions are smooth up to $t=0$ and vanish near $t=T$.
The bounds of a solution in this definition may depend on $R$ and $S$; no
whole-space boundedness or integrability at positive times is part
of the definition.

\begin{theorem}[Critical conservation of enthalpy]\label{thm:app-mass}
Assume \eqref{eq:app-critical} and \eqref{eq:app-structure}. Let $u$
be a solution in the sense of Definition~\ref{def:app-cauchy}, with
\[
 M_o:=\int_{\R^N}u_o^q\,\dx<\infty.
\]
Then
\begin{equation}\label{eq:app-conservation}
 \int_{\R^N}u^q(x,t)\,\dx=M_o
 \qquad\text{for every }0\le t<T.
\end{equation}
Moreover, $u^q\in C([0,T);L^1(\R^N))$.
\end{theorem}
The conserved density is $u^q$, and therefore we think it more proper to call conservation of {\it enthalpy} in this appendix.  The time representative is always the one
specified by the continuous local enthalpy trace. The theorem asserts a property of
every solution in the stated class; it does not assert existence
or uniqueness for the general field \eqref{eq:app-structure}.
In particular, an extension to initial data that are not locally
bounded requires a separate construction.

\subsection{Proof of Theorem~\ref{thm:app-mass}}
Fix $0<S<T$. All constants below depend only on
$\{N,p,q,C_o,C_1\}$, unless otherwise indicated. For $L\ge e^2$,
let $k=\log L$ and let $\psi_L$ be the cutoff in
\eqref{eq:log-cutoff}. Define
\begin{equation*}%\label{eq:app-YX}
 Y_L(t):=\int_{B_L}u(x,t)^q\psi_L^N\,\dx,
 \qquad X_{L,t}:=\max_{0\le\tau\le t}Y_L(\tau).
\end{equation*}
These quantities are finite for each fixed $L$ and $t\le S$, by
the definition of solutions. Their bounds are not yet uniform in $L$.

\medskip\noindent\textit{Regularization of the time law.}
For $0<\varepsilon<1$ put
\[
 v_\varepsilon=u+\varepsilon,\qquad
 H_\varepsilon(r)=(r-\varepsilon)^q+\varepsilon^q
 \quad(r\ge\varepsilon).
\]
Then $Dv_\varepsilon=Du$ and
$H_\varepsilon(v_\varepsilon)=u^q+\varepsilon^q$. Thus
\[
 \partial_tH_\varepsilon(v_\varepsilon)
 -\Div\mathcal C_\varepsilon(x,t,v_\varepsilon,Dv_\varepsilon)=0,
 \qquad
 \mathcal C_\varepsilon(x,t,r,\xi)
 :=\A(x,t,r-\varepsilon,\xi).
\]
On its relevant range $r\ge\varepsilon$, the shifted field has
the same structure constants. Since $q\ge1$,  using the convexity and super-additivity   of the map $\R_{\ge0}\ni s\mapsto s^q$ we have 
\begin{equation*}%\label{eq:app-H}
 2^{1-q}r^q\le H_\varepsilon(r)\le r^q,
 \qquad
 0\le H_\varepsilon'(r)\le qr^{q-1}.
\end{equation*}
These bounds are independent of $\varepsilon$.
The function $H_\varepsilon$ is strictly increasing and $C^1$
on $[\varepsilon,\infty)$, including when its derivative vanishes
at $\varepsilon$. Consequently, it satisfies the assumptions used
in the proof of Proposition~\ref{lem:mass}, with $Q=q$.
Notice that replacing $u$ by $u+\varepsilon$ while retaining the
time law $r^q$ would not preserve the equation when $q\ne1$.

Set
\[
 Y_{\varepsilon,L}(t):=
 \int_{B_L}H_\varepsilon(v_\varepsilon(x,t))\psi_L^N\,\dx,
 \qquad X_{\varepsilon,L,t}:=
 \max_{0\le\tau\le t}Y_{\varepsilon,L}(\tau).
\]
In particular, with $V_L=\int_{B_L}\psi_L^N\,\dx$, we have
\begin{equation}\label{eq:app-eps-exact}
 Y_{\varepsilon,L}(t)=Y_L(t)+\varepsilon^qV_L,
 \qquad X_{\varepsilon,L,t}=X_{L,t}+\varepsilon^qV_L.
\end{equation}

\medskip\noindent\textit{The absolute flux estimate.}
For completeness we record the estimates from Proposition~\ref{lem:mass}
that are needed here. Choose
\[
 0<\delta<\min\left\{1,p-1,\frac{q}{p-1}-1\right\},\qquad
 b=\frac{N\delta}{q},\qquad a=N-b>p,
\]
and set $\phi(x):=\max\{1,|x|\}$,
$\zeta:=\phi^{-b}\psi_L^a$.
The choice is possible because \eqref{eq:app-critical} implies
$q>p-1$. In the following calculation {\bf abbreviate}
$v=v_\varepsilon$, $Y=Y_{\varepsilon,L}$ and
$X=X_{\varepsilon,L,t}$.
Testing the equation satisfied by $v$ with $v^{-\delta}\zeta$ on $(s,t)$, where
$0\le s<t\le S$, gives
\begin{equation*}
    \iint_{B_L\times(s,t)} -\partial_\tau(H_\eps(v))v^{-\delta}\zeta \, \dx \d\tau + C_\varepsilon(x,\tau,v,Dv) \cdot D(v^{-\delta}\zeta)  \, \dx \d\tau = 0
\end{equation*}
Consider, as in Proposition \ref{lem:mass}, $J_\varepsilon(r)=\int_\varepsilon^r
H_\varepsilon'(z)z^{-\delta}\,\d z \ge 0$, so that, following the same calculation as in \eqref{eq:direct-energy} we get
\begin{equation*}
\begin{aligned}
    \iint_{B_L\times(s,t)} -\partial_\tau(H_\eps(v))v^{-\delta}\zeta \, \dx \d\tau &= \iint_{B_L \times(s,t)} -\partial_\tau J_\varepsilon(v)\zeta \, \dx \d\tau \\
    &= \int_{B_L}[J(v(s))-J(v(t))] \zeta \, \dx  \, ,
    \end{aligned}
\end{equation*}
and
\begin{equation*}
    \begin{aligned}
        & \iint_{B_L\times(s,t)} C_\varepsilon(x,\tau,v,Dv) \cdot D(v^{-\delta}\zeta)  \, \dx \d\tau  \\
        &\quad\le  - \delta \iint_{B_L\times(s,t)} C_{\varepsilon}(x,\tau,v.Dv) \cdot Dv \, v^{-1-\delta} \,\dx \d\tau\\
        &\qquad+ \iint_{B_L\times(s,t)} v^{-\delta} C_{\varepsilon}(x,\tau,v.Dv) \cdot D\zeta \,\dx \d\tau\, .
    \end{aligned} 
\end{equation*}
Using the structure conditions of $\mathbf{A}$ and hence $\mathcal{C}_{\varepsilon}$, the estimate on $H'(v)$, and  H\"older's inequality and then discarding the term $J_{\eps}(v(s))$ we get
\begin{equation*}
\begin{aligned}
    \iint_{B_{L}\times(s,t)} |Dv|^{p}v^{-1-\delta} \,\dx\d\tau \le \boldsymbol\gamma \int_{B_{L}\times\{t\}} v^{q-\delta} \zeta\, \dx + \boldsymbol\gamma \iint_{B_{L}\times(s,t)} v^{p-1-\delta} \frac{|D\zeta|^{p}}{\zeta^{p-1}} \,\dx \d\tau\, .
    \end{aligned}
\end{equation*}
Time regularization justifies this test for weak solutions; see \eqref{eq:direct-energy}. 
Now the two integrals on the right-hand side are estimated exactly as in
\eqref{eq:direct-terminal}--\eqref{eq:direct-G} to finally obtain
\begin{equation}\label{eq:app-energy}
\begin{aligned}
 G&:= \iint_{B_L\times(s,t)}|Dv|^pv^{-1-\delta}\zeta\,\dx\d\tau\\
 &\le\boldsymbol\gamma k^{\frac{\delta}q}Y(t)^{1-\frac{\delta}q} +\boldsymbol\gamma(t-s)
    k^{1-\frac{p-1-\delta}{q}}X^{\frac{p-1-\delta}{q}}.
\end{aligned}
\end{equation}
The local energy
assumption up to $t=0$ and the continuous trace allow $s=0$.

Next, H\"older's inequality gives
\begin{equation}\label{eq:app-factorization}
 \iint_{B_L\times(s,t)}|Dv|^{p-1}|D(\psi_L^N)|\,\dx\d\tau
 \le G^{\frac{p-1}{p}}W^{\frac1p},
\end{equation}
where
\begin{align}\label{eq:app-W}
 W&:=\iint_{B_L\times(s,t)}v^{(1+\delta)(p-1)}
       \frac{|D(\psi_L^N)|^p}{\zeta^{p-1}}\,\dx\d\tau\notag\\
 &\le\boldsymbol\gamma(t-s)
     k^{1-\frac{(1+\delta)(p-1)}{q}-p}X^{\frac{(1+\delta)(p-1)}{q}}.
\end{align}
Estimate \eqref{eq:app-W} is obtained by working as in \eqref{eq:direct-W}, using that
the gradients of the weights are supported in
$B_L\setminus\overline{B_1}$. The identities
\eqref{eq:direct-cancellations-one} and
\eqref{eq:direct-cancellations-two}, with $Q=q$, reduce the radial
integrals in these estimates to multiples of
$\int_1^L r^{-1}\,\d r=k$. The two H\"older exponents are
admissible because
\[
 0<p-1-\delta<q,
 \qquad 0<(1+\delta)(p-1)<q.
\]
Using the growth condition \eqref{eq:app-structure} of $\mathbf{A}$ together with \eqref{eq:app-factorization}, we continue to estimate 
\begin{align}\label{eq:app-flux}\notag
\iint_{B_L\times(s,t)}&|\A(x,\tau,u,Du)|\,|D(\psi_L^N)|\,\dx\d\tau\\\notag
 &\le C_1\iint_{B_L\times(s,t)}\underbrace{|Du|^{p-1}}_{=|Dv_\varepsilon|^{p-1}}\,|D(\psi_L^N)|\,\dx\d\tau\\
 &\stackrel{\eqref{eq:app-factorization}}{\le}\boldsymbol\gamma(t-s)^{\frac1p}k^{-\mu}X^\mu+\boldsymbol\gamma(t-s)k^{-\theta}X^\theta,
\end{align}
where  the exponents $\mu$ and $\theta$ are computed by using \eqref{eq:app-factorization} together with \eqref{eq:app-energy} and \eqref{eq:app-W} in the last estimate: 
\begin{equation*}%\label{eq:app-powers}
 \mu=\frac{(p-1)(q+1)}{pq}=\frac{N-1}{N},
 \qquad \theta=\frac{p-1}{q}=\frac{N-p}{N}.
\end{equation*}
In particular, $0<\mu,\,\theta<1$. The constants are independent
of $L$, $\varepsilon$ and the local upper bound for $u$.
This calculation precedes the choice of $L$ in Proposition~\ref{lem:mass};
it is valid for every $L\ge e^2$ and requires no positive initial integral.

 Now, if we test the weak equation with $\psi_L^N$, as seen in \eqref{eq:direct-flux}, by spatial approximation,
we obtain the exact identity
\[
 Y_L(t)-Y_L(s)
 =-\iint_{B_L\times(s,t)}\A(x,\tau,u,Du)\cdot D(\psi_L^N)\,\dx\d\tau.
\]
Both sides are well defined on closed time intervals by the local
energy and trace assumptions. Taking the absolute value, using
\eqref{eq:app-flux}, and then letting $\varepsilon\downarrow0$
in \eqref{eq:app-eps-exact}, at fixed $L$, yields
\begin{align}\label{eq:app-variation}
 |Y_L(t)-Y_L(s)|
 &\le\boldsymbol\gamma(t-s)^{\frac1p}k^{-\mu}X_{L,t}^\mu +\boldsymbol\gamma(t-s)k^{-\theta}X_{L,t}^\theta.
\end{align}
The order of these limits matters: a positive constant 
has infinite integral on $\R^N$.

\medskip\noindent\textit{A uniform integral bound.}
Since $Y_L(0)\le M_o$, apply \eqref{eq:app-variation} with initial
time zero and take the supremum over terminal times in $[0,S]$.
This gives
\begin{equation*}%\label{eq:app-bootstrap}
 X_{L,S}\le M_o+
 \boldsymbol\gamma S^{\frac1p}k^{-\mu}X_{L,S}^\mu
 +\boldsymbol\gamma Sk^{-\theta}X_{L,S}^\theta.
\end{equation*}
For $0<\alpha<1$, Young's inequality in the form
$A z^\alpha\le \frac14z+C_\alpha A^{\frac1{1-\alpha}}$, applied twice with $z=X_{L,s}$, $A=k$ and $\alpha= \mu$, $\alpha=\theta$, therefore implies
\begin{equation*}
     X_{L,S}\le M_o+ \frac{X_{L,S}}{2}+
 \boldsymbol\gamma S^{\frac{N}p}
 \left[k^{-(N-1)}+k^{-\frac{N-p}{p}}\right] \, .
\end{equation*}
Reabsorbing the terms and using that $k= \ln(L)\ge 2$
\begin{equation}\label{eq:app-uniform}
 X_{L,S}\le 2M_o+
 \boldsymbol\gamma S^{\frac{N}p}
 \left[k^{-(N-1)}+k^{-\frac{N-p}{p}}\right]
 \le 2M_o+\boldsymbol\gamma S^{\frac{N}p}=:K_S.
\end{equation}
No global mass bound, contraction property or conservation law has
been used to obtain \eqref{eq:app-uniform}.

\medskip\noindent\textit{Passage to the whole space.}
As $L\to\infty$, the cutoffs $\psi_L$ increase pointwise to one.
Monotone convergence and \eqref{eq:app-uniform} imply
\[
 M(t):=\int_{\R^N}u^q(x,t)\,\dx
       =\lim_{L\to\infty}Y_L(t)\le K_S
 \qquad(0\le t\le S).
\]
We may now use $X_{L,t}\le K_S$ in
\eqref{eq:app-variation}.  By taking $L \to \infty$ we have that $k^{-\mu}, k^{-\theta}\to0$, so its right-hand side tends to zero
and consequently $M(t)=M(s)$ for all $0\le s<t\le S$.
Taking $s=0$ proves \eqref{eq:app-conservation}. Since $S<T$
was arbitrary, the conclusion holds on the full interval.

Finally, the same estimate gives uniform control of the tails.
Indeed, by the conservation of mass just established and the fact
that $0\le\psi_L\le1$, for every $t\in[0,S]$ we have
\begin{align*}
 \int_{\R^N\setminus B_L}u(x,t)^q\,\dx
 &=M_o-\int_{B_L}u(x,t)^q\,\dx\\
 &\le M_o-Y_L(t)\\
 &\le M_o-Y_L(0)+|Y_L(t)-Y_L(0)|.
\end{align*}
Applying \eqref{eq:app-variation} with $s=0$ and using
$X_{L,t}\le K_S$, we obtain as $L\to\infty$ that
\begin{align*}
 \sup_{0\le t\le S}\int_{\R^N\setminus B_L}u(x,t)^q\,\dx
 &\le M_o-Y_L(0)
   +\boldsymbol\gamma S^{\frac1p}k^{-\mu}K_S^\mu
   +\boldsymbol\gamma Sk^{-\theta}K_S^\theta
 \longrightarrow0.
\end{align*}
Here $Y_L(0)\to M_o$ by monotone convergence, whereas the
remaining terms vanish because $k=\log L\to\infty$,
$\mu,\theta>0$, and $K_S$ is independent of $L$.
Thus, a single sufficiently large ball contains all but an
arbitrarily small amount of the mass, uniformly for $t\in[0,S]$.

This uniform control allows us to pass from the local time trace
to global $L^1$ continuity. Let $t_j\to t$ in $[0,S]$. For every
fixed $L$,
\begin{align*}
 \|u(\cdot,t_j)^q-u(\cdot,t)^q\|_{L^1(\R^N)}
 &\le
 \|u(\cdot,t_j)^q-u(\cdot,t)^q\|_{L^1(B_L)}\\
 &\quad+\int_{\R^N\setminus B_L}u(x,t_j)^q\,\dx
       +\int_{\R^N\setminus B_L}u(x,t)^q\,\dx.
\end{align*}
The first term tends to zero by the local trace assumption.
Consequently,
\[
 \limsup_{j\to\infty}
 \|u(\cdot,t_j)^q-u(\cdot,t)^q\|_{L^1(\R^N)}
 \le
 2\sup_{0\le\tau\le S}
 \int_{\R^N\setminus B_L}u(x,\tau)^q\,\dx.
\]
Letting $L\to\infty$ proves
$u^q\in C([0,S];L^1(\R^N))$. Since $S<T$ was arbitrary,
this proves the asserted global $L^1$ continuity and completes
the proof.

\subsection{The strict range: ordinary cutoffs}%\label{app:strict-mass}
The retention proof also covers the supercritical range for mass
estimates. Let $p>1$. In the notation of Proposition~\ref{lem:mass},
assume, in place of the critical restrictions,
\begin{equation}\label{eq:app-strict}
 Q\ge1,\qquad Q>p-1,\qquad
 \lambda_Q:=pQ-N(Q+1-p)>0.
\end{equation}
For $Q=1$ this means $\frac{2N}{N+1}<p<2$; for $1<p<N$ and $Q>p-1$
it means $Q<\frac{N(p-1)}{N-p}$. Here ``supercritical'' refers to the
mass scaling, so the admissible time exponent lies below its
critical upper threshold. The calculation below also allows
$p\ge N$, for which $\lambda_Q>0$ whenever $Q>p-1$.

To see the modification  in the proof of Proposition~\ref{lem:mass}, let $\chi_R(x)=\chi(x/R)$, where
$0\le\chi\le1$ is a smooth radial nonincreasing cutoff, equal to
one in $B_1$ and zero outside $B_2$. Choose
\[
 0<\delta<\min\left\{1,p-1,\frac{Q}{p-1}-1\right\},\qquad
 \ell>\frac{pQ}{Q+1-p}.
\]
Use $\chi_R^\ell$ to swap out the logarithmic function $\psi^N$ in the definition of $Y_R(t)$, and
write $$Y_R(t):=\int_{\R^N} H(v(t))\chi_R^\ell\,\dx,\quad X_{R,t}:=\max_{0\le\tau\le t}Y_R(\tau).$$
Test the equation with
$v^{-\delta}\zeta_R$ where
$\zeta_R:=\chi_R^{\ell(1-\delta/Q)}$.
In the usage of the two H\"older estimates in the proof of Proposition~\ref{lem:mass} we
now use $|B_{2R}|\le C R^N$ so that \eqref{eq:direct-terminal} becomes
\begin{equation*}
\begin{aligned}
    \int_{B_{2R}\times \{t \}} v^{Q-\delta} \chi_R^{\ell (1-\frac{\delta}{Q})} \, \dx = \int_{B_{2R} \times \{t \} } (v^{Q}\chi_R^{\ell})^{1-\frac{\delta}{Q}} \, \dx \le \boldsymbol\gamma Y(t)^{1-\frac{\delta}{Q}} R^{N\frac{\delta}{Q}} \, ,
    \end{aligned}
\end{equation*}
whereas by $|D\chi_R|\le C/R$, putting $r_1=(p-1-\delta)/Q$, \eqref{eq:direct-cutoff-energy} becomes
\begin{equation*}
    \begin{aligned}
        \iint_{B_{2R} \times(s,t)} &v^{p-1-\delta} \frac{|D\chi_R^{\ell(1-\frac{\delta}{Q})}|^p}{\chi_R^{\ell(1-\frac{\delta}{Q})(p-1)}} \,\dx \d\tau\\
        &= \boldsymbol\gamma \iint_{B_{2R}\times(s,t)}v^{p-1-\delta} |D\chi_R|^p\chi_R^{\ell(1-\frac{\delta}{Q})-p} \, \dx \d\tau \\
        &\le  \boldsymbol\gamma \iint_{B_{2R}\times (s,t)} (v^Q \chi_R^{\ell})^{r_1} \frac{\chi_R^{\ell(1-\frac{\delta}{Q})-p -\ell r_1}}{R^p} \, \dx \d\tau \\
        &\le  \frac{\boldsymbol\gamma}{R^p} \int_s^t\bigg(\int_{B_{2R}} v^Q \chi_R^{\ell} \, \dx \biggl)^{r_1} (R^N )^{1-r_1} \,\d\tau\\
        &\le \boldsymbol\gamma (t-s) R^{N(1-r_1)-p} X_{R,t}^{r_1} \, ,
    \end{aligned}
\end{equation*}
where we also used $\ell(1-\frac{\delta}{Q})-p -\ell r_1>0$, $r_1<1$. The choice of $\ell$ ensures that the unused powers of $\chi_R$ are nonnegative.

Therefore, setting also
$r_2=(1+\delta)(p-1)/Q$, we obtain
\begin{align*}
 G_R&\le\boldsymbol\gamma R^{\frac{N\delta}{Q}}
                Y_R(t)^{1-\frac{\delta}{Q}}
       +\boldsymbol\gamma(t-s)R^{N(1-r_1)-p}X_{R,t}^{r_1},\\
 W_R&\le\boldsymbol\gamma(t-s)
                R^{N(1-r_2)-p}X_{R,t}^{r_2},
\end{align*}
where $G_R$ and $W_R$ are defined as in
\eqref{eq:app-energy} and \eqref{eq:app-W}, with these new weights. The same flux factorization therefore yields,
for supersolutions,
\begin{align*}%\label{eq:app-strict-retention}
 Y_R(s)\le Y_R(t)
 +\boldsymbol\gamma(t-s)^{\frac1p}
 R^{-\frac{\lambda_Q}{pQ}}X_{R,t}^{\mu_Q}+\boldsymbol\gamma(t-s)
 R^{-\frac{\lambda_Q}{Q}}X_{R,t}^{\theta_Q},
\end{align*}
where
\[
 \mu_Q=\frac{(p-1)(Q+1)}{pQ}<1,
 \qquad \theta_Q=\frac{p-1}{Q}<1.
\]
Given an initial seed in $B_1$, take the supremum over $s\le t$
and choose $R$ large enough to absorb both errors, exactly as in
Proposition~\ref{lem:mass}. This proves retention on a prescribed finite
time interval, provided the solution is defined on the enlarged
cylinder. For solutions, the left-hand difference can be replaced
by $|Y_R(t)-Y_R(s)|$. With $H(v)=v^Q$, the regularization and
bootstrap argument above then prove conservation under the same
Cauchy-solution assumptions, with $q=Q$ and
\eqref{eq:app-strict} in place of \eqref{eq:app-critical}.
At $\lambda_Q=0$ these spatial power gains disappear; this is
precisely where the logarithmic cutoff is needed in our argument.
The calculation does not cover $Q\le p-1$, where the present
negative-power factorization is unavailable; no claim of failure
of conservation in that range is intended.

\subsection{Relation to known conservation results}
For $q=1$, relation \eqref{eq:app-critical} gives
$p=\frac{2N}{N+1}$. For the prototype field, our theorem recovers
critical $p$-parabolic mass conservation in the above solution class.
V\'azquez \cite[Theorem~7.3]{Vazquez-mass} proves conservation for
nonnegative $L^1$ semigroup data, using approximation, spatial
reflection and control of the mass at infinity. When $p=2$,
$N>2$, the substitution $w=u^q$ gives the critical fast diffusion equation
$w_t=\Delta w^{\frac1q}$ with $\frac1q=\frac{N-2}N$; see \cite[Theorem~7.1]{Vazquez-mass}.
More generally, the prototype becomes
\[
 w_t=\Delta_p(w^m),\qquad w=u^q,\qquad m=\frac1q.
\]
Our critical relation is exactly $m(p-1)+\frac pN=1$.
The general doubly nonlinear framework and this critical line are
discussed in \cite[Section~10]{Vazquez-mass}; the present argument
gives a direct structural flux estimate on the portion $q\ge1$.

Fino, D\"uzg\"un and Vespri \cite[Theorem~1.1]{FDV} treat
$q=1$, $\frac{2N}{N+1}<p<2$, for general structural fields with additional
monotonicity and Lipschitz assumptions, and compactly supported finite
nonnegative measure data. Their proof combines integral Harnack and
local boundedness estimates with a far-field bound. The strict
condition makes $\lambda=N(p-2)+p$ positive. At equality, the
integral Harnack estimate remains valid, but its additive error no
longer decreases under spatial enlargement, and the smoothing
estimate used there does not apply. Our logarithmic cutoff makes
the absolute flux tend to zero at equality, using only
\eqref{eq:app-structure} and the stated solution regularity.
The solution classes differ: Theorem~\ref{thm:app-mass} does not
cover singular measure data or supply their existence theory.

The contribution here is thus a conservation argument for general
structural fields, obtained from the same estimate used in the local
regularity proof. We do not claim that conservation for the
constant-coefficient prototypes is new, nor that the stated class
exhausts all finite-enthalpy Cauchy solutions. In the whole-space
argument the sublinear estimate supplies a uniform bound and then
the flux vanishes as $L\to\infty$. In Proposition~\ref{lem:mass}, an
initial integral lower bound instead permits absorption of mass at one
fixed radius. This local conclusion applies to supersolutions and
provides the persistent measure needed for oscillation reduction;
it does not assert exact conservation for supersolutions.

\vspace{.8cm}

\noindent{\bf AI Disclosure.} The development of the manuscript is partly assisted by AI.
%\clearpage


\begin{thebibliography}{99}

\bibitem{Benilan-Crandall}
Ph.~B\'enilan and M.G.~Crandall, \textit{The continuous dependence on $\varphi$ of solutions of $u_t-\Delta\varphi(u)=0$}, Indiana Univ. Math. J. {\bf30} (1981), 161--177.

\bibitem{BDGLS-vaz}
V.~Bögelein, F.~Duzaar, Gianazza, N.~Liao and C.~Scheven,
\textit{Hölder Continuity of the Gradient of Solutions to Doubly Non-Linear Parabolic Equations}, arXiv:2305.08539.

\bibitem{BDGLS-cv}
V.~Bögelein, F.~Duzaar, Gianazza, N.~Liao and C.~Scheven,
\textit{Intrinsic Harnack estimates for singular doubly non-linear equations},
Calc. Var. Partial Differential Equations \textbf{65} (2026), no.~2, Paper No.~45, 58~pp.


\bibitem{BDL}
V.~Bögelein, F.~Duzaar and N.~Liao,
\textit{On the H\"older regularity of signed solutions to a doubly nonlinear equation},
J. Funct. Anal. \textbf{281} (2021), no.~9, 109173.

\bibitem{BDLS}
V.~Bögelein, F.~Duzaar, N.~Liao and L.~Schätzler,
\textit{On the H\"older regularity of signed solutions to a doubly nonlinear equation. Part II},
Rev. Mat. Iberoam. \textbf{39} (2023), no.~3, 1005--1037.

\bibitem{BHSS}
V.~Bögelein,  A.~Heran, L.~Schätzler and T.~Singer, \textit{Harnack's inequality for doubly nonlinear equations of slow diffusion type}, Calc. Var. Partial Differential Equations {\bf60} (2021), no.~6, Paper No.~215, 35~pp.

\bibitem{CH}
F.M.~Cassanello and E.~Henriques, \textit{Hölder regularity for a class of doubly nonlinear PDEs}, J. Evol. Equ. {\bf26} (2026), no. 1, Paper No.~23, 29~pp.

\bibitem{ChenDiBenedetto}
Y.Z.~Chen and E.~DiBenedetto,
\textit{H\"older estimates of solutions of singular parabolic equations with measurable coefficients},
Arch. Rational Mech. Anal. \textbf{118} (1992), no.~3, 257--271.

\bibitem{Chen-Zhou}
 Y.Z.~Chen and S.L.~Zhou. \textit{A note on three classes of nonlinear parabolic equations with measurable coefficients}, J. Partial Differ. Equ. {\bf8}  (1995), no.~4, 310--320.

\bibitem{CHSSY}
S.~Ciani, E.~Henriques, M.~Savchenko, I.~I. Skrypnik and Y.~Yevgenieva,
\textit{Regularity for doubly nonlinear equations in the mixed regime},
	arXiv:2602.09906.

\bibitem{DB-86}
E.~DiBenedetto, \textit{On the local behaviour of solutions of degenerate parabolic equations with measurable coefficients}, 
Ann. Scuola Norm. Sup. Pisa Cl. Sci. (4) \textbf{13} (1986), no.~3, 487--535. 

\bibitem{DiBenedetto}
E.~DiBenedetto,
\textit{Degenerate Parabolic Equations}, Universitext,
Springer-Verlag, New York, 1993.

\bibitem{DB-Fried}
 E.~DiBenedetto and A.~Friedman,  
 \textit{Hölder estimates for nonlinear degenerate parabolic systems}. J. Reine Angew. Math. 357 (1985), 1–22.



\bibitem{DGV}
E.~DiBenedetto, U.~Gianazza and V.~Vespri,
\textit{Harnack's Inequality for Degenerate and Singular Parabolic Equations},
Springer, New York, 2012.


\bibitem{FDV}
A.Z.~Fino, F.G.~D\"uzg\"un and V.~Vespri,
\textit{Conservation of the mass for solutions to a class of singular parabolic equations},
Kodai Math. J. {\bf37} (2014), no.~3, 519--531.

\bibitem{FSV}
S.~Fornaro, M.~Sosio and V.~Vespri, \textit{ Harnack type inequalities for some doubly nonlinear singular parabolic equations}, Discrete Contin. Dyn. Syst. {\bf35} (2015), no.~12, 5909--5926.

\bibitem{GJ}
U.~Gianazza and D.~Jesus, 
\textit{Boundary estimates for doubly nonlinear parabolic equations},
NoDEA Nonlinear Differential Equations Appl. {\bf32} (2025), no.~2, Paper No.~17, 42~pp.

\bibitem{GSV}
U.~Gianazza, M.~Surnachev and V.~Vespri, \textit{A new proof of the Hölder continuity of solutions to $p$-Laplace type parabolic equations}, Adv. Calc. Var. {\bf3} (2010), no.~3, 263--278.

\bibitem{Henriques-13} E.~Henriques and R.~Laleoglu, \textit{Local Hölder continuity for some doubly nonlinear parabolic equations in measure spaces}. Nonlinear Anal. {\bf79} (2013), 156--175.

\bibitem{Henriques-20} E.~Henriques, \textit{ Local Hölder regularity for a doubly singular PDE}, Commun. Contemp. Math. {\bf22} (2020), no.~3, 1850054, 30~pp.

\bibitem{Henriques-22}
E.~Henriques, \textit{
Expansion of positivity to a class of doubly nonlinear parabolic equations}, Electron. J. Qual. Theory Differ. Equ. {\bf2022} (2022), Paper No.~15, 24~pp. 

\bibitem{Henriques} E.~Henriques, \textit{Local Hölder continuity to a class of doubly singular nonlinear evolutionary equations}, J. Math. Anal. Appl. 518 (2023), no. 1, Paper No. 126676, 18 pp.

\bibitem{Ivanov-2}
A.V.~Ivanov, \textit{Hölder estimates for quasilinear doubly degenerate parabolic equations}. Zap. Nauchn. Sem. Leningrad. Otdel. Mat. Inst. Steklov. (LOMI) {\bf171} (1989), no. Kraev. Zadachi Mat. Fiz. i Smezh. Voprosy Teor. Funktsiĭ. 20, 70–105, 185;
translation in
\textit{J. Soviet Math.}, {\bf56} (1991), no. 2, 2320--2347

\bibitem{Ivanov}
A.V.~Ivanov, \textit{Hölder estimates for equations of fast diffusion type} (Russian), Algebra Anal. {\bf6} (1994), no.~4, 101--142; translation in St. Petersburg Math. J. {\bf6} (1995), no.~4 791--825. 

\bibitem{Urbano-1}
T.~Kuusi,   J.~Siljander and J.M.~Urbano, \textit{Local Hölder continuity for doubly nonlinear parabolic equations}, Indiana Univ. Math. J. {\bf61} (2012), no.~1, 399--430. 

\bibitem{Urbano-2}
T.~Kuusi,  R.~Laleoglu, J.~Siljander and J.M.~Urbano, \textit{Hölder continuity for Trudinger's equation in measure spaces}, Calc. Var. Partial Differential Equations {\bf45} (2012), no. 1-2, 193--229.

\bibitem{Liao-JDE}
N.~Liao, \textit{ A unified approach to the Hölder regularity of solutions to degenerate and singular parabolic equations},
J. Differential Equations {\bf268} (2020), no.~10, 5704--5750.

\bibitem{Liao-semicon}
N.~Liao, \textit{Regularity of weak supersolutions to elliptic and parabolic equations: lower semicontinuity and pointwise behavior}, J. Math. Pures Appl. (9) {\bf147} (2021), 179--204. 

\bibitem{LS}
N.~Liao and L.~Schätzler,
\textit{On the H\"older regularity of signed solutions to a doubly nonlinear equation. Part III},
Int. Math. Res. Not. IMRN \textbf{2022} (2022), no.~3, 2376--2400.





\bibitem{Misawa}
M.~Misawa,
\textit{Expansion of positivity for doubly nonlinear parabolic equations and its application},
Calc. Var. Partial Differential Equations {\bf62} (2023), no.~9, Paper No.~265, 48~pp.

\bibitem{Por-Ves}
M.M.~Porzio and V.~Vespri, \textit{Hölder estimates for local solutions of some doubly nonlinear degenerate parabolic equations},
J. Differential Equations {\bf103} (1993), no.~1, 146--178.

\bibitem{Skrypnik}
I.I.~Skrypnik,
\textit{On the H\"older continuity of signed solutions to doubly nonlinear parabolic equations in the mixed degenerate/singular cases},
arXiv:2602.14800. 

\bibitem{Urb-08} J.M. Urbano, 
``The method of intrinsic scaling",
Lecture Notes in Math., 1930, Springer-Verlag, Berlin, 2008.

\bibitem{Vazquez-mass}
J.L.~V\'azquez,
\textit{A survey on mass conservation, self-similarity and related topics in nonlinear diffusion},
arXiv:2311.18357v2.

\bibitem{Vespri}
V.~Vespri, \textit{On the local behaviour of solutions of a certain class of doubly nonlinear parabolic equations}, Manuscripta Math. {\bf75} (1992), no.~1, 65--80.

\bibitem{VV}
V.~Vespri and M.~Vestberg, \textit{ An extensive study of the regularity of solutions to doubly singular equations}, Adv. Calc. Var. {\bf15} (2022), no.~3, 435--473.

\bibitem{Zhou-1}
S.L.~Zhou,  \textit{Parabolic Q-minima and their application}, J. Partial Differential Equations {\bf7} (1994), no.~4, 289--322.

\end{thebibliography}
\end{document}